\documentclass[11pt]{amsart}
\usepackage{lmodern}
\usepackage[T1]{fontenc}
\usepackage{amssymb,mathtools,microtype}
\usepackage{mathrsfs}
\usepackage[margin=1.05in]{geometry}
\usepackage[noadjust]{cite}

\usepackage[hidelinks]{hyperref}
\hypersetup{pdftitle={An individual bound towards Ramanujan},
  pdfauthor={Yujiao Jiang and Zihao Wang}}
\numberwithin{equation}{section}
\newtheorem{theorem}{Theorem}[section]
\newtheorem{lemma}[theorem]{Lemma}

\newtheorem{proposition}[theorem]{Proposition}
\newcommand{\GL}{\mathrm{GL}}
\newcommand{\A}{\mathbb A}
\newcommand{\eps}{\varepsilon}
\newcommand{\Q}{\mathbb Q}
\newcommand{\R}{\mathbb R}
\newcommand{\GR}{\Gamma_{\mathbb R}}
\newcommand{\C}{\mathbb{C}}
\newcommand{\GC}{\Gamma_{\mathbb{C}}}
\title[An individual bound towards Ramanujan]{An individual bound towards the Ramanujan conjecture}

\author{Yujiao Jiang}
\address{School of Mathematics and Statistics, Shandong University,
  Weihai, Shandong 264209, People's Republic of China}
\email{yujiaoj@sdu.edu.cn}

\author{Zihao Wang}
\address{School of Mathematics and Statistics, Shandong University,
  Weihai, Shandong 264209, People's Republic of China}
\email{wangzihao36@outlook.com}

\date{December 2026}
\begin{document}
\begin{abstract}
	Assuming Artin holomorphy over $\mathbb Q$, we obtain
	the bound $1/2-1/m^2$ towards the generalized Ramanujan
	conjecture at every place for unitary cuspidal automorphic
	representations of $\mathrm{GL}_m$ over $\mathbb Q$
	with $m\ge5$.
	We deduce this from the entireness of twisted adjoint
	$L$-functions for $m\ge2$ under a suitable ramification
	hypothesis on the twisting character.
	Our proof combines a geometric expansion of the
	Jacquet--Zagier trace integral in terms of Artin
	$L$-functions with spectral separation by Hecke
	operators and a local nonvanishing argument.
\end{abstract}
\maketitle

\section{Introduction}

Let $\pi$ be a unitary cuspidal automorphic representation of
$\GL_m(\A_{\Q})$ with $m\ge2$. The standard $L$-function of $\pi$ is given
for $\Re s>1$ by the absolutely convergent Euler product
\[
L(s,\pi)=\prod_p L_p(s,\pi)
=\prod_p\prod_{j=1}^m\bigl(1-\alpha_{j,\pi}(p)p^{-s}\bigr)^{-1},
\]
and its archimedean factor takes the form
\[
L_\infty(s,\pi)=\prod_{j=1}^m\GR\bigl(s+\mu_{j,\pi}(\infty)\bigr),
\]
where $\GR(s)=\pi^{-s/2}\Gamma(s/2)$ and
$\alpha_{j,\pi}(p),\mu_{j,\pi}(\infty)\in\mathbb C$ are the local
parameters of $\pi$. At each prime $p$ where $\pi$ is
unramified, the Satake parameters
$\alpha_{1,\pi}(p),\ldots,\alpha_{m,\pi}(p)$ are all nonzero, whereas at
ramified primes some of the $\alpha_{j,\pi}(p)$ may vanish. The generalized
Ramanujan conjecture asserts that
\[
|\alpha_{j,\pi}(p)|\le 1,\qquad \Re\mu_{j,\pi}(\infty)\ge 0
\]
for every prime $p$ and every $1\le j\le m$. By unitarity of $\pi$, this implies
$|\alpha_{j,\pi}(p)|=1$ for all $j$ whenever $\pi$ is unramified at $p$.

When $m=2$ and $\pi$ corresponds to a holomorphic cusp form, the conjecture
was proved by Deligne \cite{Del74}. In
general it remains open, and one seeks bounds of the form
\begin{equation}\label{eq:theta-form}
	|\alpha_{j,\pi}(p)|\le p^{\theta_{m}},\qquad \Re\mu_{j,\pi}(\infty)\ge -\theta_{m}
\end{equation}
valid for all primes $p$ and all $1\le j\le m$, with $0\le \theta_{m}\leq 1/2$.
Jacquet and Shalika \cite{JS1,JS90} proved the strict inequalities
$|\alpha_{j,\pi}(p)|<p^{1/2}$ and $\Re\mu_{j,\pi}(\infty)>-1/2$. Luo, Rudnick, and Sarnak \cite{LRS95} subsequently established
\eqref{eq:theta-form} with
\[
\theta_{m}= \frac12-\frac1{m^2+1}
\]
at all places where $\pi$ is unramified, and M\"uller and Speh \cite{MS}
extended this bound to the ramified places (see also \cite{BB,LRS} over
arbitrary number fields). While this bound has been improved for
$2\le m\le4$ to $\theta_2=7/64$, $\theta_3=5/14$, and $\theta_4=9/22$ \cite{KS,BB}, for $m\ge5$ the exponent $\theta_m=1/2-1/(m^2+1)$ has
remained the best known.

In this paper we improve this bound for all $m\ge5$, conditionally on
Artin holomorphy over $\Q$, by establishing the entireness of suitable
character twists of the adjoint $L$-function of $\pi$.

\begin{theorem}\label{thm:bound}
	Assuming Artin holomorphy over $\Q$ as stated below, for every unitary cuspidal automorphic representation $\pi$ of	$\GL_m(\A_{\Q})$ with $m\ge5$, we have
\[
	\theta_{m}= \frac12-\frac1{m^2}.
\]
\end{theorem}

By \emph{Artin holomorphy over $\Q$} we mean that for every
finite Galois extension $E/\Q$ and every nontrivial irreducible
complex representation $\rho$ of $\operatorname{Gal}(E/\Q)$,
the finite Artin $L$-function $L(s,\rho)$ extends to an entire
function on $\C$.

Let $\widetilde\pi$ denote the contragredient of $\pi$.
For a primitive Dirichlet character $\chi$, regarded also as
a Hecke character of $\Q$, define the completed twisted
adjoint $L$-function of $\pi$ by
\begin{equation}\label{eq:adj}
	\mathcal D_\chi(s)
	=\frac{\Lambda(s,(\pi\otimes\chi)\times\widetilde\pi)}
	{\Lambda(s,\chi)}.
\end{equation}
Here $\Lambda(s,\cdot)=L_\infty(s,\cdot)L(s,\cdot)$ denotes the completed $L$-function.

We deduce Theorem~\ref{thm:bound} from the following result.

\begin{theorem}\label{thm:twists}
	Let $m\ge2$, and let $\chi$ be a primitive Dirichlet character
	ramified at a prime where $\pi$ is unramified. Assuming Artin
	holomorphy over $\Q$, the function $\mathcal D_\chi(s)$ is
	entire.
\end{theorem}

The ramification hypothesis in Theorem~\ref{thm:twists}
has two roles in our argument.
First, it ensures that $\pi\otimes\chi$ is not a norm
twist of $\pi$, so that the numerator in
\eqref{eq:adj} is entire.
The assertion of the theorem is therefore that every
zero of $\Lambda(s,\chi)$ is a zero of the numerator
with at least the same multiplicity.
Second, the ramification of $\chi$ at a place where
$\pi$ is unramified enables us to eliminate the
nongeneric terms in the mirabolic unfolding of the
trace integral.

For $m=2$, the holomorphy of the adjoint $L$-function follows
from the work of Shimura \cite{Shi} and Gelbart and Jacquet
\cite{GJ}. Jacquet and Zagier \cite{JZ} gave another proof
using a trace integral. Yang \cite[Theorem~A]{Yang21}
established the holomorphy of twisted adjoint $L$-functions
for $m\le4$, apart from the poles arising from nontrivial
self-twists. In arbitrary rank, he developed a coarse
Jacquet--Zagier trace formula \cite{Yang} relating adjoint
$L$-functions to Dedekind zeta functions and their twists.

Alp\"oge and an anonymous collaborator, with Claude, have
released a Lean proof of Artin holomorphy \cite{Artin}.
Sutherland \cite{Check} reports independent verification
of the formal proof. We have stated our results conditionally
to make the arithmetic input explicit.

In a companion work in preparation, we establish
the bound in Theorem~\ref{thm:bound} for $m=5$
without assuming Artin holomorphy, by exploiting
known automorphy results for Artin representations
with Galois group $S_5$.

\subsection*{Relation to concurrent work}
While finalizing this manuscript, we became aware of the closely
related work of Axiom Math (with Jesse Thorner as lead investigator)
\cite{Axiom2026}, which independently obtains the same bound over
$\mathbb{Q}$ and establishes more general results over number fields.
Although both approaches use the Jacquet--Zagier trace integral,
regular semisimple elements paired with cyclic rows, and Artin
holomorphy, they differ substantially in the treatment of the
spectral side. Whereas \cite{Axiom2026} invokes the spectral
multiplier theorem of Beuzart-Plessis, Liu, Zhang, and Zhu to
isolate the target cuspidal representation, we exploit the
ramification of the twisting character to eliminate parabolic
constant terms in the inductive mirabolic unfolding, establish
normal convergence of the resulting generic spectral expansion,
and subsequently isolate the target representation by a limiting
argument using Hecke operators. On the geometric side, our
compactly supported test functions, together with an additional
nonzero-trace condition, ensure that only finitely many conjugacy
classes modulo scalars contribute. Thus, our approach avoids the
use of the spectral multiplier theorem and the normal convergence
problem for an infinite geometric expansion, at the expense of a
restriction on the twisting character which suffices for our
application to the Ramanujan conjecture.

\subsection*{Method of proof}

To deduce Theorem~\ref{thm:bound} from
Theorem~\ref{thm:twists}, we adapt an argument of Duke
and Iwaniec \cite{DI}, following the exposition of
Blomer and Brumley \cite[\S1.2]{BB}.
It suffices to consider primitive even characters $\chi$
of sufficiently large prime conductor $q$.
The key observation is that division by $\Lambda(s,\chi)$
reduces the power of the Gauss sum in the Rankin--Selberg
functional equation from $m^2$ to $m^2-1$.

Averaging over $\chi$ and then over $q$, and applying
Deligne's bound for hyper-Kloosterman sums, we obtain
an estimate for the coefficients of
\[
\frac{L(s,\pi\times\widetilde\pi)}{\zeta(s)}.
\]
Together with Mellin inversion, this estimate yields
the holomorphy of $L_v(s,\pi\times\widetilde\pi)$ in
\[
\Re s>1-\frac{2}{m^2}
\]
at every place $v$ of $\Q$. The desired bound for the
real inducing exponents then follows from
\cite[Lemma~3.1]{MS}.
This argument, given in Section~\ref{sec:first-reduction}
after the preliminaries in Section~\ref{sec:prelim},
applies to all $m\ge2$.

The proof of Theorem~\ref{thm:twists} is based on the
trace integral of Jacquet and Zagier \cite{JZ}
(see also \cite{Yang}).
For suitably chosen test data, we obtain a finite
geometric expansion of the form
\[
\frac{J(s;h)}{\Lambda(s,\chi)}
=
\sum_{\gamma\in\mathcal C}
H_\gamma(s)
\Lambda(s,\chi\otimes\rho_{E_\gamma}^{0}),
\]
where the coefficients $H_\gamma(s)$ are holomorphic
in the critical strip and the $\rho_{E_\gamma}^{0}$
are finite-dimensional Artin representations.
Artin holomorphy therefore implies that the quotient
on the left-hand side is holomorphic in the
critical strip.

On the spectral side, we establish a normally convergent
expansion of the form
\[
J(s;h)
=
\int_{\mathscr X^S}
\lambda_\tau(h)Z_\tau(s)\,d\mu_\tau,
\]
where $h$ varies over a spherical Hecke algebra.
By constructing a sequence of approximate spectral
projectors, we transfer the vanishing of $J(s;h)$
at each zero of $\Lambda(s,\chi)$, including its
multiplicity, to the individual contribution $Z_\pi(s)$.
The latter is expressed as a product of
$\Lambda(s,(\pi\otimes\chi)\times\widetilde\pi)$
and normalized local Rankin--Selberg integrals.
It remains to choose the local test data so that
these normalized integrals do not vanish at the
point under consideration.

A central difficulty is to impose suitable support
conditions on the geometric side while retaining a
nonzero contribution from $\pi$ on the spectral side.
The factorization asserted in \cite[Lemma~4]{Fl},
with one factor of elliptic support, is invalid,
as noted in \cite[p.~202]{Fl2}
(see also \cite[p.~865]{Yang}).

Two distinct finite primes play complementary roles
in our construction. At the ramified twisting prime
$q$, we impose local conditions that simplify the
spectral unfolding. At an auxiliary unramified prime
$\ell$, we impose support conditions that simplify
the geometric expansion.

\subsection*{Organization of the paper}
The paper is organized as follows.
Section~\ref{sec:prelim} collects the notation and
preliminary results.
In Section~\ref{sec:first-reduction}, we deduce
Theorem~\ref{thm:bound} from Theorem~\ref{thm:twists}.
Section~\ref{sec:second-reduction} reduces the proof
of Theorem~\ref{thm:twists} to three ingredients:
geometric divisibility, local nonvanishing, and
normal convergence of the spectral expansion.
These are established in Sections~\ref{sec:geom},
\ref{sec:local}, and \ref{sec:spec}, respectively.

\subsection*{AI disclosure}
ChatGPT was used in the exploratory research and in the
preparation of this manuscript. The manuscript contains
a combination of human-written and AI-generated text.
The manuscript  has been carefully checked and
understood by the authors, who take full responsibility
for its contents.

\section{Preliminaries}\label{sec:prelim}

\subsection{Notation and measures}
\label{subsec:notation-measures}

Let $\mathbb A=\mathbb A_{\mathbb Q}$ be the ring of
adeles of $\mathbb Q$. For each place $v$ of $\mathbb Q$,
let $|\cdot|_v$ denote the normalized absolute value
on $\mathbb Q_v$, so that $|p|_p=p^{-1}$ at a finite
prime $p$. For $t\in\mathbb A^\times$, write
\[
|t|=\prod_v|t_v|_v.
\]
We denote by $\mathcal S(\mathbb Q_v^r)$ and
$\mathcal S(\mathbb A^r)$ the corresponding
Schwartz--Bruhat spaces.

Let $G=\GL_m$, and let $Z$, $T$, and $N$ denote
its centre, the diagonal torus, and the upper triangular
maximal unipotent subgroup, respectively.
Thus $B=TN$ is the standard Borel subgroup.
For each place $v$, write
\[
G_v=G(\mathbb Q_v),\qquad
Z_v=Z(\mathbb Q_v),\qquad
N_v=N(\mathbb Q_v).
\]
We take the standard maximal compact subgroups
\[
K_p=\GL_m(\mathbb Z_p),\qquad
K_\infty=\mathrm O(m),\qquad
K=\prod_v K_v.
\]

Write $\vec e=(0,\ldots,0,1)$ and let
\[
P^0=\{g\in G:\vec e g=\vec e\}
\]
be the mirabolic subgroup of $G$.
Then $P=ZP^0$ is the standard maximal parabolic
subgroup of type $(m-1,1)$.
More generally, for $1\leq j<m$, let $U_j$ denote
the unipotent radical of the standard maximal
parabolic subgroup of type $(j,m-j)$.

Let $\psi=\bigotimes_v\psi_v$ be the standard
nontrivial additive character of
$\mathbb Q\backslash\mathbb A$, with
$\psi_\infty(t)=e^{-2\pi it}$ and $\psi_p$ of
conductor $\mathbb Z_p$ at every finite prime $p$.
We take the corresponding self-dual additive Haar measures.
The standard generic character of $N(\mathbb A)$ is
given by
\[
\psi_N(n)=\psi\left(\sum_{j=1}^{m-1}n_{j,j+1}\right),
\]
and we write $\psi_{N,v}$ for its local component.
For $\Phi\in\mathcal S(\mathbb A^r)$, its Fourier
transform is defined by
\[
\widehat\Phi(y)
=
\int_{\mathbb A^r}\Phi(x)\psi(xy^t)\,dx,
\]
where $x$ and $y$ are regarded as row vectors.

At every finite prime $p$, we normalize the Haar
measures so that
\[
\operatorname{vol}(K_p)
=
\operatorname{vol}(Z_p\cap K_p)
=
\operatorname{vol}(N(\mathbb Z_p))
=1.
\]
In particular, the corresponding quotient measures satisfy
\[
\operatorname{vol}(Z_p\backslash Z_pK_p)
=
\operatorname{vol}(N_p\backslash N_pK_p)
=1.
\]
We equip each $K_v$, and hence $K$, with probability
Haar measure.

The multiplicative Haar measure $d^\times t$ on
$\mathbb Q_v^\times$ is normalized by
$\operatorname{vol}(\mathbb Z_p^\times)=1$ at finite
primes and by $d^\times t=dt/|t|$ at the real place.
We identify $Z_v$ with $\mathbb Q_v^\times$ via
$t\mapsto tI_m$ and equip it with the corresponding
multiplicative Haar measure.
On $T(\mathbb Q_v)$ we take the product of the
multiplicative Haar measures on its diagonal entries.
The Haar measure on $G_v$ is normalized according
to the Iwasawa integration formula
\[
\int_{G_v}H(g)\,dg
=
\int_{N_v}\int_{T(\mathbb Q_v)}\int_{K_v}
H(ntk)\delta_B(t)^{-1}\,dk\,dt\,dn,
\]
where, for $t=\operatorname{diag}(t_1,\ldots,t_m)$,
\[
\delta_B(t)=
\prod_{1\leq i<j\leq m}|t_i/t_j|_v.
\]

For a unipotent subgroup $U$ defined over $\mathbb Q$,
we write
\[
[U]=U(\mathbb Q)\backslash U(\mathbb A)
\]
and normalize the Haar measure on $U(\mathbb A)$
so that $[U]$ has volume one.
For the standard unipotent subgroups, these measures
are given by the products of the self-dual additive
measures in the matrix coordinates.
All quotient measures are taken compatibly with
the Haar measures on the corresponding groups,
and discrete rational subgroups are equipped with
counting measures.

For a unitary central character $\omega_v$, we write
\[
C_c^\infty(Z_v\backslash G_v,\omega_v^{-1})
\]
for the space of smooth functions on $G_v$ that are
compactly supported modulo $Z_v$ and satisfy
\[
f(zg)=\omega_v(z)^{-1}f(g).
\]
For two such functions $f$ and $h$, put
\[
(f*h)(g)
=
\int_{Z_v\backslash G_v}
f(x)h(x^{-1}g)\,dx,
\qquad
f^*(g)=\overline{f(g^{-1})}.
\]
We use $\star$ for convolution on $G_v$ itself,
as well as for convolution of compactly supported
measures on $G_v$.

If $\pi_v$ is a unitary representation with central
character $\omega_v$, we write
\[
\pi_v(f)
=
\int_{Z_v\backslash G_v}f(g)\pi_v(g)\,dg.
\]
With these conventions, we have
\[
\pi_v(f*h)=\pi_v(f)\pi_v(h),
\qquad
\pi_v(f^*)=\pi_v(f)^*.
\]
The analogous conventions apply to adelic test
functions and automorphic representations.

\subsection{Rankin--Selberg \texorpdfstring{$L$}{L}-functions}
\label{subsec:rs-theory}

Let $\pi$ be as in Section~1. Its Rankin--Selberg
$L$-function is given by
\[
L(s,\pi\times\widetilde\pi)
=\prod_pL_p(s,\pi_p\times\widetilde\pi_p),\qquad \Re s>1,
\]
where both the Euler product and the Dirichlet series converge
absolutely. At an unramified prime $p$, the local factor is
\[
L_p(s,\pi_p\times\widetilde\pi_p)=
\prod_{i,j=1}^m
\bigl(1-\alpha_{i,\pi}(p)\overline{\alpha_{j,\pi}(p)}p^{-s}\bigr)^{-1}.
\]
At every prime $p$, the local factor
$L_p(s,\pi_p\times\widetilde\pi_p)$ is the reciprocal of a
polynomial in $p^{-s}$ of degree at most $m^2$ and constant term $1$. The archimedean factor is
a product of shifted $\GR$- and
$\GC$-functions, where $\GC(s)=2(2\pi)^{-s}\Gamma(s)$.
For these facts and the analytic properties below, see
\cite{JS1,JPSS,MW,BTZ} and \cite[\S2.1]{LRS95}.

For $\Re s>1$, write
\[
L(s,\pi\times\widetilde\pi)
=\sum_{n\ge1}\frac{\lambda_{\pi\times\widetilde\pi}(n)}{n^s},
\qquad
\frac{L(s,\pi\times\widetilde\pi)}{\zeta(s)}
=\sum_{n\ge1}\frac{\lambda_\pi^{\mathrm{ad}}(n)}{n^s}.
\]
The coefficients $\lambda_{\pi\times\widetilde\pi}(n)$ are
nonnegative, and
\[
\lambda_\pi^{\mathrm{ad}}(n)
=\sum_{d\mid n}\mu(d)\,
\lambda_{\pi\times\widetilde\pi}(n/d).
\]
In particular, the absolute convergence of the Rankin--Selberg
series implies that, for every $\eps>0$,
\begin{equation}\label{eq:adjoint-absolute-convergence}
	\sum_{n\ge1}
	\frac{|\lambda_\pi^{\mathrm{ad}}(n)|}{n^{1+\eps}}
	\ll_{\pi,\eps}1.
\end{equation}
Moreover, we set
\[
\gamma_\pi^{\mathrm{ad}}(s)
=\frac{L_\infty(s,\pi\times\widetilde\pi)}
{\Gamma_{\mathbb R}(s)}.
\]
The bound for the local inducing exponents
\cite[Proposition~3.3]{MS}, together with the description of
the archimedean Rankin--Selberg factor, shows that
$L_\infty(s,\pi\times\widetilde\pi)$ is holomorphic for
$\Re s\ge1$. Hence $\gamma_\pi^{\mathrm{ad}}(s)$ is holomorphic in the same region.

\subsection{Twisted Rankin--Selberg \texorpdfstring{$L$}{L}-functions}
\label{subsec:twisted-adjoint}

In this subsection and Section~\ref{sec:first-reduction},
let $q>3$ be a prime at which $\pi$ is unramified
and let $\mathcal X_q$ denote the set of nonprincipal
even Dirichlet characters modulo $q$.
Every $\chi\in\mathcal X_q$ is primitive.

Let $\chi\in\mathcal X_q$, and identify $\chi$ with the
corresponding Hecke character of $\mathbb Q$, normalized by
$\chi_p(p)=\chi(p)$ for $p\ne q$. The twisted
Rankin--Selberg $L$-function is
\[
L\bigl(s,(\pi\otimes\chi)\times\widetilde\pi\bigr)
=\prod_p
L_p\bigl(s,(\pi_p\otimes\chi_p)\times\widetilde\pi_p\bigr),
\qquad \Re s>1.
\]

We use the calculations in
\cite[Lemma~2.1 and (2.10)--(2.11)]{LRS95}. Although
\cite{LRS95} assumes that $\pi_\infty$ is spherical, its
finite-place arguments apply here, and the evenness of $\chi$
ensures that the archimedean $L$- and $\epsilon$-factors are
unchanged under twisting.

The twist multiplies the $n$th Dirichlet coefficient of
$L(s,\pi\times\widetilde\pi)$ by $\chi(n)$. Moreover,
$\chi_\infty=1$ and $L_\infty(s,\chi)=\Gamma_{\mathbb R}(s)$.
Thus \eqref{eq:adj} becomes
\begin{equation}\label{eq:adjoint-twist-series}
	\mathcal D_\chi(s)
	=\gamma_\pi^{\mathrm{ad}}(s)
	\sum_{n\ge1}
	\frac{\lambda_\pi^{\mathrm{ad}}(n)\chi(n)}{n^s},
	\qquad \Re s>1.
\end{equation}

Let $q_{\pi\times\widetilde\pi}$ and $\epsilon_\pi$ be the
arithmetic conductor and root number of
$L(s,\pi\times\widetilde\pi)$, and put
\[
\tau(\chi)=\sum_{a\bmod q}\chi(a)e^{2\pi ia/q}.
\]
Since $\pi_q$ is unramified, $q\nmid q_{\pi\times\widetilde\pi}$.
The functional equations of the twisted Rankin--Selberg
$L$-function and $\Lambda(s,\chi)$ give
\begin{equation}\label{eq:adjoint-functional-equation}
	\mathcal D_\chi(s)
	=\epsilon_\pi\chi(q_{\pi\times\widetilde\pi})
	q_{\pi\times\widetilde\pi}^{1/2-s}
	\bigl(q^{-s}\tau(\chi)\bigr)^{m^2-1}
	\mathcal D_{\overline\chi}(1-s).
\end{equation}

Since $\pi_q$ is unramified and $\chi_q$ is ramified,
$\pi\otimes\chi$ is not a norm twist of $\pi$. By the
analytic theory of Rankin--Selberg and Dirichlet $L$-functions,
both $\Lambda(s,(\pi\otimes\chi)\times\widetilde\pi)$ and
$\Lambda(s,\chi)$ are entire of order at most one. If
$\mathcal D_\chi$ is entire, the Hadamard factorizations of
the numerator and denominator show that it is also of order
at most one.

\section{Deduction of Theorem~\ref{thm:bound} from Theorem~\ref{thm:twists}}\label{sec:first-reduction}

The deduction rests on the following assertion about the
local Rankin--Selberg factors, valid for all $m\ge2$.

\begin{proposition}\label{prop:first-reduction}
Suppose that $\mathcal D_\chi(s)$ is entire for every
sufficiently large prime $q$ and every $\chi\in\mathcal X_q$.
Then for every place $v$ of $\Q$, the local factor
$L_v(s,\pi\times\widetilde\pi)$ is holomorphic in the half-plane
\[
\Re s>1-\frac{2}{m^2}.
\]
\end{proposition}

Assume Artin holomorphy over $\mathbb Q$. For every
sufficiently large prime $q$, the representation $\pi_q$
is unramified. Since every $\chi\in\mathcal X_q$ is primitive
and ramified at $q$, Theorem~\ref{thm:twists} shows that
$\mathcal D_\chi$ is entire. Thus the hypothesis of
Proposition~\ref{prop:first-reduction} is satisfied.

For each place $v$, the representation $\pi_v$ is unitary
and generic. By \cite[Lemma~3.1]{MS}, the local factor
$L_v(s,\pi\times\widetilde\pi)$ has a pole at twice the
largest absolute value of the real Langlands inducing
exponents of $\pi_v$. Proposition~\ref{prop:first-reduction}
therefore bounds the absolute value of each such exponent by
$1/2-1/m^2$.

The standard local factors of tempered representations are
holomorphic for $\Re s>0$, and a real twist by $t$ replaces
$s$ by $s+t$. By multiplicativity, $L_v(s,\pi)$ is therefore
holomorphic for
\[
\Re s>\frac12-\frac1{m^2}.
\]
The form of the standard local factors in Section~1 now gives
\eqref{eq:theta-form} with $\theta_m=1/2-1/m^2$. This proves
Theorem~\ref{thm:bound}.

\subsection{Proof of Proposition~\ref{prop:first-reduction}}

We adapt an argument of Duke and Iwaniec \cite{DI} in the
form presented by Blomer and Brumley \cite[\S1.2]{BB}. Let
$q_\pi$ be the arithmetic conductor of $\pi$. Fix
$q_0>\max\{3,q_\pi\}$ sufficiently large that
$\mathcal D_\chi$ is entire for every prime $q\ge q_0$ and
every $\chi\in\mathcal X_q$. Throughout the proof, implied
constants may depend on $\pi$ and $q_0$.

For $y>0$, set
\begin{equation}\label{eq:adjoint-weight}
	W(y)=\frac{1}{2\pi i}\int_{(2)}
	\gamma_\pi^{\mathrm{ad}}(s)e^{s^2}y^{-s}\,ds.
\end{equation}
The holomorphy of $\gamma_\pi^{\mathrm{ad}}(s)$ for
$\Re s\ge1$ and Stirling's formula permit us to shift the
contour to $\Re s=A$ for any $A\ge1$. Hence
\begin{equation}\label{eq:adjoint-weight-decay}
		|W(y)|
		\le \frac{e^{A^2}y^{-A}}{2\pi}
		\int_{-\infty}^{\infty}
		|\gamma_\pi^{\mathrm{ad}}(A+it)|e^{-t^2}\,dt \ll_{A} y^{-A}.
\end{equation}

For $\eps>0$, we claim that
\begin{equation}\label{eq:adjoint-coefficient-bound}
	\lambda_\pi^{\mathrm{ad}}(r)
	W\left(\frac{r}{X}\right)
	\ll_\eps X^{1-\frac{2}{m^2}+\eps}
	\qquad(X\ge2,\ 1\le r\le2X,\ r\in\mathbb N).
\end{equation}
The cases $r=p^j$ and $r=1$ will yield the asserted
holomorphy at finite places and at infinity, respectively.

Let $X$ and $r$ be as in
\eqref{eq:adjoint-coefficient-bound}, and let $q\ge q_0$
be a prime with $q\nmid r$. Put
\begin{equation}\label{eq:adjoint-primal-average}
	S_q(r,X)=\frac{2}{q-1}\sum_{\chi\in\mathcal X_q}
	\overline{\chi}(r)
	\sum_{n\ge1}\lambda_\pi^{\mathrm{ad}}(n)\chi(n)
	W\left(\frac{n}{X}\right).
\end{equation}
By \eqref{eq:adjoint-twist-series} and
\eqref{eq:adjoint-weight}, we have
\[
S_q(r,X)=\frac{2}{q-1}\sum_{\chi\in\mathcal X_q}
\overline{\chi}(r)\,
\frac{1}{2\pi i}\int_{(1+\eps)}
\mathcal D_\chi(s)e^{s^2}X^s\,ds.
\]

By the assumption in Proposition~\ref{prop:first-reduction}
and the discussion in Section~\ref{subsec:twisted-adjoint},
each $\mathcal D_\chi$ is entire of order at most one.
For each fixed $q$ and $\chi$, the growth bound for
$\mathcal D_\chi$, together with the factor $e^{s^2}$, permits
us to shift the contour to $\Re s=-\eps$. Applying \eqref{eq:adjoint-functional-equation} and
\eqref{eq:adjoint-twist-series}, we obtain
\[
S_q(r,X)
=\frac{\epsilon_\pi}{2\pi i}\int_{(-\eps)}
q_{\pi\times\widetilde\pi}^{\frac12-s}q^{-(m^2-1)s}
\gamma_\pi^{\mathrm{ad}}(1-s)e^{s^2}X^s
\sum_{\substack{n\ge1\\(n,q)=1}}
\frac{\lambda_\pi^{\mathrm{ad}}(n)}{n^{1-s}}\,
\mathcal K_q(rnq_{\pi\times\widetilde\pi}^{-1})\,ds,
\]
where $q_{\pi\times\widetilde\pi}^{-1}$ is taken modulo $q$
and
\[
\mathcal K_q(a)
=\frac{2}{q-1}\sum_{\chi\in\mathcal X_q}
\tau(\chi)^{m^2-1}\overline{\chi}(a),
\qquad a\in(\mathbb Z/q\mathbb Z)^\times.
\]

By Deligne's bound for hyper-Kloosterman sums (see \cite[(5)]{DI} or \cite[(3.18)]{LRS95})
\[
\mathcal K_q(a)\ll_m q^{\frac{m^2-2}{2}}
\]
uniformly in $a$. It follows that
\begin{equation}\label{eq:adjoint-character-average-bound}
	S_q(r,X)\ll_\eps q^{\frac{m^2-2}{2}+(m^2-1)\eps}X^{-\eps}.
\end{equation}

We now average over primes. Since $q\nmid r$ and $q>3$,
the residue classes $r$ and $-r$ are distinct modulo $q$.
By orthogonality, we get from \eqref{eq:adjoint-primal-average} that
\begin{equation}\label{eq:adjoint-orthogonality}
	\begin{aligned}
		\lambda_\pi^{\mathrm{ad}}(r)W\left(\frac{r}{X}\right)
		=S_q(r,X)
		-\sum_{\substack{n\ge1,\ n\ne r\\n\equiv\pm r(\mathrm{mod}\,q)}}
		\lambda_\pi^{\mathrm{ad}}(n)W\left(\frac{n}{X}\right)
		+\frac{2}{q-1}
		\sum_{\substack{n\ge1\\(n,q)=1}}
		\lambda_\pi^{\mathrm{ad}}(n)W\left(\frac{n}{X}\right).
	\end{aligned}
\end{equation}
By \eqref{eq:adjoint-character-average-bound},
\eqref{eq:adjoint-weight-decay}, and
\eqref{eq:adjoint-absolute-convergence}, we obtain
\begin{align*}
	\lambda_\pi^{\mathrm{ad}}(r)
	W\left(\frac{r}{X}\right)
	\ll_\eps
	q^{\frac{m^2-2}{2}+(m^2-1)\eps}X^{-\eps}
	+\frac{X^{1+\eps}}{q}+\sum_{\substack{n\ge1,\ n\ne r\\
			n\equiv\pm r\,(\mathrm{mod}\,q)}}
	\left|\lambda_\pi^{\mathrm{ad}}(n)
	W\left(\frac{n}{X}\right)\right|.
\end{align*}

For sufficiently large $X$, set
\[
Q=X^{\frac{2}{m^2}},
\qquad
\mathcal Q=\{q\text{ prime}:Q<q\le2Q,\ q\nmid r\}.
\]
Since $r\le2X$, the prime number theorem gives
$|\mathcal Q|\asymp Q/\log Q$ uniformly in $r$. Moreover,
for $n\ne r$, the congruence
$n\equiv\pm r\,(\mathrm{mod}\,q)$ implies $q\mid n^2-r^2$.
Averaging over $q\in\mathcal Q$ and using
\eqref{eq:adjoint-absolute-convergence} and
\eqref{eq:adjoint-weight-decay}, we obtain
\[
\lambda_\pi^{\mathrm{ad}}(r)
W\left(\frac{r}{X}\right)
\ll_\eps X^\eps
\left(Q^{\frac{m^2-2}{2}}+\frac{X}{Q}\right)
\ll X^{1-\frac{2}{m^2}+\eps}.
\]
This proves \eqref{eq:adjoint-coefficient-bound}.

We now deduce the asserted holomorphy from
\eqref{eq:adjoint-coefficient-bound}.  We first consider the archimedean place. By Mellin inversion,
\begin{equation}\label{eq:adjoint-mellin}
	\gamma_\pi^{\mathrm{ad}}(s)e^{s^2}
	=\int_0^\infty W(y)y^{s-1}\,dy,
	\qquad \Re s>1.
\end{equation}
Taking $r=1$ and $X=1/y$ in
\eqref{eq:adjoint-coefficient-bound} and using
$\lambda_\pi^{\mathrm{ad}}(1)=1$, we obtain
\[
W(y)\ll_\eps y^{-1+\frac{2}{m^2}-\eps}
\qquad \left(0<y\le\frac12\right).
\]
This estimate, together with \eqref{eq:adjoint-weight-decay},
shows that the Mellin integral converges locally uniformly
for $\Re s>1-2/m^2$. Multiplication by
$\Gamma_{\mathbb R}(s)e^{-s^2}$ thus gives a holomorphic
continuation of $L_\infty(s,\pi\times\widetilde\pi)$ to
this half-plane.

We next consider the finite places. Since
$\gamma_\pi^{\mathrm{ad}}(2)\ne0$, it follows from
\eqref{eq:adjoint-mellin} that $W\not\equiv0$. By Stirling's formula, the integral in
\eqref{eq:adjoint-weight} defines a holomorphic function
of $y$ for $\Re y>0$. By the identity theorem, we may
therefore fix $y_0\in(0,1]$ with $W(y_0)\ne0$.

For any prime $p$ and integer $j\ge1$, taking $r=p^j$ and
$X=p^j/y_0$ in \eqref{eq:adjoint-coefficient-bound} yields
\[
\lambda_\pi^{\mathrm{ad}}(p^j)
\ll_\eps p^{j\left(1-\frac{2}{m^2}+\eps\right)}.
\]
By the Euler product,
\[
(1-p^{-s})L_p(s,\pi\times\widetilde\pi)
=\sum_{j\ge0}\frac{\lambda_\pi^{\mathrm{ad}}(p^j)}{p^{js}},
\qquad \Re s>1.
\]
The series on the right converges locally uniformly for
$\Re s>1-2/m^2$. Since $1-p^{-s}$ does not vanish in this
half-plane, the asserted holomorphy follows.
\qed

\section{Second reduction: Jacquet--Zagier trace formula}\label{sec:second-reduction}

By Proposition~\ref{prop:first-reduction}, it remains to prove
the holomorphy of the completed twisted adjoint quotients. We
now reduce this question to a divisibility property of a trace
integral of Jacquet--Zagier type \cite{JZ}. The spectral side
of the integral contains the Rankin--Selberg $L$-function of
interest, whereas the geometric side can be expressed in terms
of $L$-functions attached to number fields. The purpose of this
section is to make precise how a holomorphy statement on the
geometric side can be transferred to an individual cuspidal
representation on the spectral side.

Fix a unitary cuspidal automorphic representation $\pi$ of
$G(\mathbb A_{\mathbb Q})$, where $G=\mathrm{GL}_m$ and
$m\geq 2$. We abbreviate $\mathbb A=\mathbb A_{\mathbb Q}$. Let $\omega$ be its central character. Let $\chi$
be a primitive Dirichlet character, regarded also as a unitary
idele class character of $\mathbb Q$, and suppose that there
is a finite prime $q$ at which $\pi$ is unramified and
$\chi$ is ramified. For the application in Section~3 it
would suffice to consider nonprincipal even characters of
sufficiently large prime conductor.

Write
\[
\Lambda_\pi(s,\chi)=
\Lambda(s,(\pi\otimes\chi)\times\widetilde\pi)
\]
for simplicity. Since $\pi_q$ is spherical
and $\chi_q$ is ramified, $\pi\otimes\chi$ cannot be
a norm twist of $\pi$. Thus
$\Lambda_\pi(s,\chi)$ is entire. 
Let $\rho$ be a zero of $\Lambda(s,\chi)$ and put
$k=\operatorname{ord}_{s=\rho}\Lambda(s,\chi)$. The
character $\chi$ is nonprincipal, and its completed
$L$-function has all its zeros in the critical strip.
Consequently, the desired assertion that
\[
\mathcal D_\chi(s)=\frac{\Lambda_\pi(s,\chi)}{\Lambda(s,\chi)}
\]
is entire amounts to proving
\begin{equation}\label{eq:second-zero-inclusion}
	\operatorname{ord}_{s=\rho}\Lambda_\pi(s,\chi)\geq k
\end{equation}
for every such zero $\rho$. Thus we must transfer vanishing,
including its multiplicity, from a Dirichlet $L$-function
to the Rankin--Selberg $L$-function of $\pi$.

\subsection{The Jacquet--Zagier trace integral}

Let $Z$ and $N$ denote the centre and the upper triangular
maximal unipotent subgroup of $G$, respectively. Write
$\vec{e}=(0,\ldots,0,1)$. Let $P^0$ be the mirabolic subgroup fixing the row $\vec e$,
and let $P=ZP^0$ be the standard maximal parabolic
subgroup of type $(m-1,1)$. That is,
\[
P^0=\{g\in G:\vec{e} g=\vec{e}\},\qquad P=ZP^0.
\]
For a smooth function $f$ on
$G(\mathbb A)$, compactly supported modulo $Z(\mathbb A)$
and satisfying $f(zg)=\omega(z)^{-1}f(g)$, the usual
automorphic kernel is
\begin{equation}\label{eq:second-kernel}
	K_f(x,y)=
	\sum_{\gamma\in Z(\mathbb Q)\backslash G(\mathbb Q)}
	f(x^{-1}\gamma y).
\end{equation}
For $\Phi\in\mathcal S(\mathbb A^m)$,  define the Godement section
\begin{equation}\label{eq:second-section-F}
	F_s(x;\Phi,\chi)=
	\chi(\det x)|\det x|^s
	\int_{\mathbb A^\times}
	\Phi(t \vec{e} x)\chi(t)^m|t|^{ms}\,d^\times t,
\end{equation}
when $\Re(s)$ is large. This function is invariant
under the action of $Z(\mathbb A)N(\mathbb A)P^0(\mathbb Q)$ on the left. The
associated Eisenstein series is
\[
E_s(x;\Phi,\chi)=
\sum_{\delta\in P(\mathbb Q)\backslash G(\mathbb Q)}
F_s(\delta x;\Phi,\chi).
\]

The trace integral we wish to study is, formally,
\begin{equation}\label{eq:second-jz-formal}
	\int_{Z(\mathbb A)G(\mathbb Q)\backslash G(\mathbb A)}
	K_f(x,x)E_s(x;\Phi,\chi)\,dx.
\end{equation}
To define it in a form compatible with the spectral unfolding,
we use the ramification of $\chi$ at $q$. Let
$K_q=\mathrm{GL}_m(\mathbb Z_q)$  with probability Haar measure and
write
\[
(\mathcal B_q H)(x)=\int_{K_q}H(xk)\,dk.
\]
We define the trace integral, with the compact integration
performed first, by
\begin{equation}\label{eq:second-trace-integral}
	J(s;f,\Phi)=
	\int_{Z(\mathbb A)P^0(\mathbb Q)\backslash G(\mathbb A)}
	\mathcal B_q\bigl(K_f(x,x)F_s(x;\Phi,\chi)\bigr)\,dx.
\end{equation}
Initially this is an integral in a sufficiently far right
half-plane. For the test functions considered below, both
its convergence in the indicated order and its relation
to \eqref{eq:second-jz-formal} will be established in the
subsequent spectral and geometric expansions. We do not
assume an absolutely convergent unregularized trace identity.

\subsection{Choice of test functions}\label{subsec:choice of test functions}

Fix a finite set of places $S$ containing the infinite place,
the prime $q$, all the places at which $\pi$ or $\chi$ is
ramified, and an auxiliary prime $\ell\neq q$ at which both
$\pi$ and $\chi$ are unramified. We assume that $\ell$ is
sufficiently large.
For every finite place $v$, put
\[
G_v=\GL_m(\mathbb Q_v),\qquad
Z_v=Z(G_v),\qquad
K_v=\GL_m(\mathbb Z_v).
\]
Normalize the Haar measure on $Z_v\backslash G_v$
so that
\[
\operatorname{vol}(Z_v\backslash Z_vK_v)=1.
\]
Whenever $\omega_v$ is unramified, in particular for $v=q$
and for every finite $v\notin S$, put
\[
e_v(g)=
\begin{cases}
	\omega_v(z)^{-1},
	& \text{if } g=zk,\quad z\in Z_v,\ k\in K_v,\\
	0,  & \text{otherwise}.
\end{cases}
\]
Then $e_v$ is the self-adjoint identity of the spherical Hecke
algebra with central transformation $\omega_v^{-1}$.
At the infinite place, put $G_\infty=\GL_m(\mathbb R)$,
$Z_\infty=Z(G_\infty)$ and $K_\infty=\mathrm O(m)$.

For the test function, let
\[
f=\bigotimes_v f_v
\]
be a decomposable test function, where each $f_v$ is smooth,
compactly supported modulo the centre, and satisfies
\[
f_v(zg)=\omega_v(z)^{-1}f_v(g).
\]
We impose the following local conditions.

\begin{itemize}
	\item For $v\notin S$, the function $f_v$ is
	bi-$K_v$-invariant, where
	$K_v=\GL_m(\mathbb Z_v)$.
	At almost all such places, $f_v=e_v$.
	
	\item At $q$, we require $f_q$ to be right $K_q$-invariant,
	but not necessarily left-$K_q$-invariant. Equivalently,
	$f_q$ is a finite linear combination of left translates
	of $e_q$.
	
	\item At $\ell$, put
	\[
	K_\ell(1)=1+\ell M_m(\mathbb Z_\ell).
	\]
	Let $f_\ell^\circ$ be a smooth function supported on $yK_\ell(1)$ in $K_\ell$, where $y$'s reduction
	$\bar y$ in $\GL_m(\mathbb F_\ell)$ is regular
	semisimple and has nonzero trace. We take
	\[
	f_\ell(g)=
	\int_{Z(\mathbb Q_\ell)}
	f_\ell^\circ(zg)\omega_\ell(z)\,d^\times z.
	\]
	
	\item At the infinite place, we require $f_\infty$
	to be both left and right $K_\infty$-finite.
\end{itemize}

For the Schwartz function $\Phi$, let
\[
\Phi=\bigotimes_v\Phi_v
\in\mathcal S(\mathbb A^m).
\]
We impose the following local conditions.

\begin{itemize}
	\item For $v\notin S$, take
	\[
	\Phi_v=\mathbf 1_{\mathbb Z_v^m}.
	\]
	
	\item At $\ell$, let $y$ be the matrix chosen in the
	definition of $f_\ell^\circ$. We require $\Phi_\ell$
	to be supported on the set of rows
	$\vec{w}\in\mathbb Z_\ell^m$ whose reduction $\overline{\vec{w}}$
	is cyclic for $\bar y$.
	In other words, the rows
	\[
	\overline{\vec{w}},\ \overline{\vec{w}}\bar y,\ \ldots,\
	\overline{\vec{w}}\bar y^{m-1}
	\]
	are linearly independent over $\mathbb F_\ell$.
	
	\item At the infinite place, we take $\Phi_\infty$ to be
	of the form
	\[
	\Phi_\infty(w)=P(w)e^{-\pi\|w\|^2},
	\qquad w\in\mathbb R^m,
	\]
	where $P\in\mathbb C[X_1,\ldots,X_m]$ is a polynomial
	and $\|\cdot\|$ denotes the standard Euclidean norm.
\end{itemize}

Finally, to establish the absolute convergence of the spectral
expansion, we impose an additional condition on
$f_S=\bigotimes_{v\in S}f_v$.
We require $f_S$ to be a finite linear combination of convolutions
\[
h_{1,S}*h_{2,S}^*,
\qquad
h_{i,S}=\bigotimes_{v\in S}h_{i,v},
\qquad i=1,2,
\]
where
\[
h_{i,v}\in C_c^\infty(Z_v\backslash G_v,\omega_v^{-1}).
\]
Here convolution is taken over
$\prod_{v\in S}(Z_v\backslash G_v)$, and the involution is
defined by $h^*(g)=\overline{h(g^{-1})}$.
In each summand, we require $h_{2,q}=e_q$ and $h_{1,q}$ to be
a left translate of $e_q$. At the infinite place, both
$h_{1,\infty}$ and $h_{2,\infty}$ must be bi-$K_\infty$-finite.
The support condition on $f_\ell$ is not imposed on $h_{2,\ell}$.

We shall refer to the pairs $(f,\Phi)$ satisfying these
conditions as admissible test data. Finite linear
combinations of such pairs will also be allowed.

\subsection{Spectral expansion and isolation of a cuspidal contribution}
\label{subsec:second-spectral}

Let $L^2_\omega$ denote the Hilbert space of automorphic
functions with central character $\omega$, square-integrable
modulo the centre. The test function $f$ defines an operator
\[
R(f)\varphi(x)
=
\int_{Z(\mathbb A)\backslash G(\mathbb A)}
f(g)\varphi(xg)\,dg
\]
on $L^2_\omega$, whose integral kernel is precisely
$K_f(x,y)$.
By the Langlands spectral decomposition, we have the
orthogonal decomposition
\[
L^2_\omega
=
L^2_{\mathrm{cusp},\omega}
\oplus L^2_{\mathrm{res},\omega}
\oplus L^2_{\mathrm{cont},\omega},
\]
where the three summands denote the cuspidal, residual,
and continuous spectra, respectively. Correspondingly,
the automorphic kernel admits the spectral decomposition
\begin{equation}\label{eq:kernel-spectral-decomposition}
	K_f(x,y)
	=
	K_{f,\mathrm{cusp}}(x,y)
	+K_{f,\mathrm{res}}(x,y)
	+K_{f,\mathrm{cont}}(x,y).
\end{equation}
For the general spectral decomposition of automorphic
forms, we refer to \cite{MW2}.

More explicitly, the cuspidal contribution is given by
\begin{equation}\label{eq:cuspidal-kernel}
	K_{f,\mathrm{cusp}}(x,y)
	=
	\sum_{\varpi}
	\sum_{\varphi\in\mathcal B_\varpi}
	(\varpi(f)\varphi)(x)
	\overline{\varphi(y)},
\end{equation}
where $\varpi$ runs over cuspidal automorphic
representations with central character $\omega$, and
$\mathcal B_\varpi$ is an orthonormal basis consisting
of smooth $K$-finite vectors.

The continuous contribution is expressed in terms of
Eisenstein series associated with proper parabolic
subgroups. For a proper standard parabolic subgroup
$Q=M_QN_Q$, let $\sigma$ be a representation occurring
in the discrete automorphic spectrum of $M_Q$, and let
$I_Q(\sigma,\lambda)$ denote the corresponding normalized
parabolically induced representation, with
$\lambda\in i\mathfrak a_Q^{G,*}$.
With the usual Plancherel normalization, the continuous
kernel takes the form
\begin{equation}\label{eq:continuous-kernel}
	\begin{split}
		K_{f,\mathrm{cont}}(x,y)
		={}&
		\sum_{(Q,\sigma)}
		\int_{i\mathfrak a_Q^{G,*}}
		\sum_{\varphi\in\mathcal B_{Q,\sigma}}
		E_Q\bigl(x,I_Q(\sigma,\lambda)(f)\varphi,\lambda\bigr)
		\\
		&\qquad\qquad\qquad\times
		\overline{E_Q(y,\varphi,\lambda)}
		\,d\nu_{Q,\sigma}(\lambda).
	\end{split}
\end{equation}
Here $\mathcal B_{Q,\sigma}$ is a fixed orthonormal
basis in the compact realization of the induced
representation, independent of $\lambda$, and
$d\nu_{Q,\sigma}(\lambda)$ denotes the corresponding
Plancherel measure.

The convergence of the spectral expansion of the kernel
for smooth test functions is a standard consequence of
the Plancherel formula and convolution factorization.
In particular, the continuous kernel expansion is
absolutely convergent, with the spectral terms grouped
as above, and is locally bounded; see
\cite[Part II, Lemma 2, p.~263]{Arthur79}
and \cite[\S6B, (6-7)]{Yang}.

The spectral decomposition of the kernel alone does
not, however, justify integrating the individual
spectral terms over the noncompact automorphic quotient.
For this purpose, we first unfold the trace integral
along the mirabolic subgroups, using the ramification
of $\chi$ at $q$ and the one-sided spherical condition
on $f_q$.

After passing to the generic Whittaker coefficients,
the residual spectrum and the parabolic inductions
from nongeneric discrete data make no contribution.
The remaining spectral data consist of cuspidal
representations and unitary parabolic inductions
from cuspidal representations of Levi subgroups.

Following the spectral separation argument of
Flicker \cite[pp.~239--240]{Fl},
we allow the spherical components of the test function
outside $S$ to vary, while keeping $f_S$ and $\Phi$ fixed.
Let
\[
\mathcal H^S
= \bigotimes_{v\notin S}' \mathcal H_v
\]
be the restricted tensor product of the spherical Hecke
algebras with respect to their identity elements $e_v$.
For $h\in\mathcal H^S$, we let
$f_h=f_S\otimes h$ to be admissible. When $h=e^S:=\bigotimes_{v\notin S}e_v$, the corresponding $f_h$ is denoted by $f_0$. Moreover, we define $$J(s;h)=J(s;f_h,\Phi).$$
The purpose of this variation is to isolate the contribution
of the prescribed cuspidal representation $\pi$ on the
spectral side by means of its unramified Hecke eigenvalues.

Recall that the spectral decomposition of the automorphic
kernel takes the form
\[
K_{f_h}(x,y)
=
K_{f_h,\mathrm{disc}}(x,y)
+
K_{f_h,\mathrm{cont}}(x,y).
\]
The discrete contribution is given by
\begin{equation}\label{eq:discrete-kernel-hecke}
	K_{f_h,\mathrm{disc}}(x,y)
	=
	\sum_{\tau\in\mathcal D_\omega}
	\sum_{\varphi\in\mathcal B_\tau}
	(\tau(f_h)\varphi)(x)
	\overline{\varphi(y)},
\end{equation}
where $\mathcal D_\omega$ denotes the discrete automorphic
spectrum with central character $\omega$, including both
the cuspidal and residual spectra, and $\mathcal B_\tau$
is an orthonormal basis of the space of $\tau$.
Similarly, the continuous contribution is given by
\begin{equation}\label{eq:continuous-kernel-hecke}
	\begin{aligned}
		K_{f_h,\mathrm{cont}}(x,y)
		={}&
		\sum_{(Q,\sigma)}
		\int_{i\mathfrak a_Q^{G,*}}
		\sum_{\varphi\in\mathcal B_{Q,\sigma}}
		E_Q\bigl(
		x,I_Q(\sigma,\lambda)(f_h)\varphi,\lambda
		\bigr)
		\\
		&\qquad\qquad\qquad\times
		\overline{E_Q(y,\varphi,\lambda)}
		\,d\nu_{Q,\sigma}(\lambda).
	\end{aligned}
\end{equation}
Here the summation runs over the proper parabolic spectral
data, with the Plancherel normalization described above.

Since the components of $f_h$ outside $S$ are
bi-$K_v$-invariant, the corresponding convolution
operators factor through the orthogonal projection
onto the $K^S$-fixed subspace.
Write $\tau=\tau_S\otimes\tau^S$. If $\tau$ is
unramified outside $S$, then
\[
\tau^{K^S}
\simeq
\tau_S\otimes(\tau^S)^{K^S},
\qquad
\dim(\tau^S)^{K^S}=1.
\]
Consequently, the action of $h\in\mathcal H^S$
on $\tau^{K^S}$ is given by multiplication by
a scalar, denoted by $\lambda_\tau(h)$. In particular, $\lambda_\tau(e^S)=1$.

It follows that, for every $\varphi\in\tau^{K^S}$,
\begin{equation}\label{eq:hecke-action-discrete}
	\tau(f_h)\varphi
	=
	\lambda_\tau(h)\tau(f_0)\varphi.
\end{equation}
The same argument applies to the continuous spectrum, 
\begin{equation}\label{eq:hecke-action-continuous}
	I_Q(\sigma,\lambda)(f_h)\varphi
	=
	\lambda_{Q,\sigma,\lambda}(h)
	I_Q(\sigma,\lambda)(f_0)\varphi.
\end{equation}
Thus  the spectral expansion of the trace integral to be
established is then of the form
\begin{equation}\label{eq:second-spectral-expansion}
	J(s;h)
	=
	\int_{\mathscr X^S}
	\lambda_\tau(h)Z_\tau(s)\,d\mu_\tau.
\end{equation}
Here $\mathscr X^S$ denotes the generic automorphic
spectral data with central character $\omega$ which
are unramified outside $S$. We use $\tau$ to denote
either a cuspidal automorphic representation or a
proper induced spectral datum $(Q,\sigma,\lambda)$.
We equip $\mathscr X^S$ with the automorphic
Plancherel measure $d\mu_\tau$, which is the counting
measure on the cuspidal spectrum and incorporates
the appropriate Plancherel measures and Weyl-group
factors on the continuous spectrum.
We choose the orthonormal bases to be adapted to the
finite-dimensional subspaces determined by the compact
types of $f_0$, so that the basis sums below are finite.
For the continuous spectrum, we make this choice in the
compact realization of the induced representation.

For $\tau$ in the discrete spectrum, define
\begin{equation}\label{eq:discrete-spectral-Z}
	\begin{aligned}
		Z_\tau(s)
		={}&\int_{Z(\mathbb A)P^0(\mathbb Q)
			\backslash G(\mathbb A)}
		\int_{K_q}
		\sum_{\varphi\in\mathcal B_\tau^S}
		(\tau(f_0)\varphi)(xk)
		\overline{\varphi(xk)} F_s(xk)\,dk\,dx.
	\end{aligned}
\end{equation}
Similarly, when $\tau=I_Q(\sigma,\lambda)$ belongs to
the continuous spectrum, define
\begin{equation}\label{eq:continuous-spectral-Z-sum}
	\begin{aligned}
		Z_\tau(s)
		={}&\int_{Z(\mathbb A)P^0(\mathbb Q)
			\backslash G(\mathbb A)}
		\int_{K_q}
		\sum_{\varphi\in\mathcal B_{Q,\sigma}^S}
		E_Q\bigl(xk,I_Q(\sigma,\lambda)(f_0)
		\varphi,\lambda\bigr)\\
		&\qquad\qquad\times
		\overline{E_Q(xk,\varphi,\lambda)}
		F_s(xk)\,dk\,dx.
	\end{aligned}
\end{equation}
Here $\mathcal B_\tau^S$ and $\mathcal B_{Q,\sigma}^S$
are orthonormal bases consisting of $K^S$-fixed vectors.
The convergence of these integrals for almost every
spectral datum $\tau$ and for $\Re(s)$ sufficiently large
will be established in Section~\ref{sec:spec}.

The spectral input consists of the following assertions, to
be proved in the next section:
\begin{lemma}[Spectral expansion and convergence]
	\label{lem:spectral-expansion-convergence}
	For the local data fixed above and every $h\in\mathcal H^S$,
	the non-generic spectral terms make no contribution
	to $J(s;h)$. Moreover, when $\Re(s)$ is sufficiently large, we have the absolutely convergent expansion
	\begin{equation}\label{eq:spectral-expansion-J}
		J(s;h)
		=
		\int_{\mathscr X^S}
		\lambda_\tau(h)Z_\tau(s)\,d\mu_\tau.
	\end{equation}
	For almost every $\tau\in\mathscr X^S$, the function
	$Z_\tau(s)$ admits a holomorphic continuation to the
	critical strip.
	Furthermore, the spectral expansion
	\eqref{eq:spectral-expansion-J} gives a holomorphic
	continuation of $J(s;h)$ to the
	critical strip and is normally
	convergent there, in the sense that, for every compact
	subset $\mathcal C$ in the
	critical strip,
	\begin{equation}\label{eq:spectral-normal-convergence}
		\int_{\mathscr X^S}
		\sup_{s\in\mathcal C}|Z_\tau(s)|\,d\mu_\tau
		<\infty.
	\end{equation}
\end{lemma}

The second ingredient concerns the separation of the
prescribed cuspidal representation $\pi$ from the
remaining automorphic spectrum. 
Denote by $\mathscr X^S_{\mathrm{cont}}$ the subset of
$\mathscr X^S$ corresponding to the proper induced
spectrum. Since $\pi$ is unramified outside $S$, it
determines a character
\[
\lambda_\pi:\mathcal H^S\longrightarrow\mathbb C.
\]

\begin{lemma}[Separation of the Hecke character]\label{lem:hecke-character-separation}
	We have $\{\tau\in\mathscr{X}^S_{\mathrm{cont}}:\lambda_\tau=\lambda_\pi\}
	=\emptyset$, and $\{\tau\in\mathscr{X}^S:\lambda_\tau=\lambda_\pi\}=\{\pi\}$.
\end{lemma}

\begin{proof}
	Suppose $\tau\in\mathscr{X}^S$ satisfies $\lambda_\tau=\lambda_\pi$, and write
	$\tau$ as an isobaric induction from unitary twists
	$\sigma_1|\det|^{it_1},\ldots,\sigma_r|\det|^{it_r}$ ($r\ge1$, $t_j\in\R$) of
	unitary cuspidal representations $\sigma_j$ of $\GL_{m_j}(\A)$ with
	$m_1+\cdots+m_r=m$ (where $r=1$ when $\tau$ is cuspidal and $r\ge2$, $m_1<m$
	when $\tau\in\mathscr{X}^S_{\mathrm{cont}}$). Equality of Satake parameters at
	every $v\notin S$ gives the partial Rankin--Selberg identity for $\Re s>1$:
	\[
	L^S\bigl(s,\pi\times(\widetilde{\sigma}_1|\det|^{-it_1})\bigr)
	=\prod_{j=1}^r L^S\bigl(s+i(t_j-t_1),\sigma_j\times\widetilde{\sigma}_1\bigr).
	\]
	By the exponent bound $\theta_v<1/2$ on $\GL_{m_j}$ and $\GL_m$
	\cite[Proposition~3.3]{MS}, all local factors at $v\in S$ on both sides are
	holomorphic and nonvanishing on $\Re s=1$. On the right-hand side, the $j=1$
	factor $L^S(s,\sigma_1\times\widetilde{\sigma}_1)$ has a simple pole at $s=1$,
	while for $j\ge2$ the factors $L^S(s+i(t_j-t_1),\sigma_j\times\widetilde{\sigma}_1)$
	do not vanish at $s=1$ \cite[Theorem~5.3]{JS1}; thus the right-hand side has a
	pole at $s=1$. On the left-hand side,
	$\Lambda(s,\pi\times(\widetilde{\sigma}_1|\det|^{-it_1}))$ has a pole at $s=1$
	if and only if $m_1=m$ and $\pi\simeq\sigma_1|\det|^{it_1}$ \cite{JPSS,JS1}.
	Hence $r=1$ (forcing $\{\tau\in\mathscr{X}^S_{\mathrm{cont}}:
	\lambda_\tau=\lambda_\pi\}=\emptyset$) and $\tau\simeq\pi$, which yields
	$\tau=\pi$ by multiplicity one for $\GL_m(\A)$ \cite{JS1}.
\end{proof}

The following spectral separation argument goes back to
Flicker--Kazhdan \cite{FK} and
Flicker \cite{Fl}.
For completeness, we give an explicit construction
of the approximate spectral projector using the
spherical Hecke algebra $\mathcal H^S$.
It allows us to pass from the vanishing
of the trace integral for all $h\in\mathcal H^S$ to the
vanishing of the individual spectral contribution
$Z_\pi(s)$.

\begin{lemma}[Spectral separation]
	\label{lem:second-separation}
	Assume Lemmas \ref{lem:spectral-expansion-convergence}
	and \ref{lem:hecke-character-separation}.
	Let $\rho$ lie in the   critical strip and let
	$k\geq 1$ be an integer. If
	\[
	\operatorname{ord}_{s=\rho}J(s;h)\geq k
	\qquad
	\text{for every } h\in\mathcal H^S,
	\]
	then
	\[
	\operatorname{ord}_{s=\rho}Z_\pi(s)\geq k.
	\]
\end{lemma}

\begin{proof}
	Choose a countable spanning set $(h_j)_{j\geq 1}$
	of $\mathcal H^S$, normalized so that
	$\|h_j\|_1\leq 1$, where the norm is taken modulo
	the centre. Since the representations occurring
	in the spectral expansion are unitary, we have
	\[
	|\lambda_\tau(h_j)|\leq 1
	\]
	for every $\tau\in\mathscr X^S$.
	
	Let $b^*$ denote the involution on $\mathcal H^S$
	given by
	\[
	b^*(g)=\overline{b(g^{-1})}.
	\]
	Put
	\[
	b_j=h_j-\lambda_\pi(h_j)e^S.
	\]
	For each integer $R\geq 1$, define
	\[
	H_R
	=
	\prod_{j=1}^{R}
	\left(e^S-\frac14 b_j^*  b_j\right)^R
	\in\mathcal H^S,
	\]
	where all products and powers are taken with
	respect to convolution.

	Since $\lambda_\tau$ is a character of the
	spherical Hecke algebra respecting the involution,
	we have
	\[
	\lambda_\tau(H_R)
	=
	\prod_{j=1}^{R}
	\left(
	1-\frac14
	|\lambda_\tau(h_j)-\lambda_\pi(h_j)|^2
	\right)^R.
	\]
	In particular,
	\[
	0\leq\lambda_\tau(H_R)\leq 1.
	\]
	Moreover,
	\[
	\lim_{R\to\infty}\lambda_\tau(H_R)
	=
	\begin{cases}
		1, & \text{if }\lambda_\tau=\lambda_\pi,\\
		0, & \text{otherwise}.
	\end{cases}
	\]
	Indeed, if $\lambda_\tau=\lambda_\pi$, then every
	factor in the above product equals one. Otherwise,
	since $(h_j)_{j\geq 1}$ spans $\mathcal H^S$, there
	exists an index $j_0$ such that
	\[
	\lambda_\tau(h_{j_0})
	\neq
	\lambda_\pi(h_{j_0}).
	\]
	The corresponding factor is strictly smaller than
	one and occurs in the product for every $R\geq j_0$.
	Since all the factors lie in $[0,1]$, for every
	$R\geq j_0$ we have
	\[
	0\leq\lambda_\tau(H_R)
	\leq
	\left(
	1-\frac14
	|\lambda_\tau(h_{j_0})
	-\lambda_\pi(h_{j_0})|^2
	\right)^R
	\longrightarrow 0
	\]
	as $R\to\infty$.
	
	By Lemma \ref{lem:spectral-expansion-convergence},
	we may differentiate the spectral expansion
	\eqref{eq:second-spectral-expansion} by terms. Thus, for every integer $0\leq i<k$,
	the assumed vanishing gives
	\[
	0
	=
	J^{(i)}(\rho;H_R)
	=
	\int_{\mathscr X^S}
	\lambda_\tau(H_R)
	Z_\tau^{(i)}(\rho)\,d\mu_\tau.
	\]
	The normal convergence of the spectral expansion,
	together with Cauchy's integral formula, implies
	that
	\[
	\int_{\mathscr X^S}
	|Z_\tau^{(i)}(\rho)|\,d\mu_\tau
	<\infty.
	\]
	Since $|\lambda_\tau(H_R)|\leq 1$, the dominated
	convergence theorem yields
	\[
	0
	=
	\int_{\{\tau\in\mathscr X^S:
		\lambda_\tau=\lambda_\pi\}}
	Z_\tau^{(i)}(\rho)\,d\mu_\tau.
	\]
	By Lemma \ref{lem:hecke-character-separation},
	the domain of integration coincides with
	$\{\pi\}$ up to a set of spectral measure zero.
	Since the restriction of the measure to the
	cuspidal spectrum is the counting measure, we obtain
	\[
	Z_\pi^{(i)}(\rho)=0
	\qquad (0\leq i<k).
	\]
	Consequently,
	\[
	\operatorname{ord}_{s=\rho}Z_\pi(s)\geq k,
	\]
	as desired.
\end{proof}

The point of Lemma~\ref{lem:second-separation} is that
vanishing of a single unweighted trace integral would not
suffice. Vanishing for the whole spherical Hecke algebra,
together with normal convergence, is what allows one to
pass from a statement about the spectrum as a whole to a
statement about an individual representation.

\subsection{The Rankin--Selberg factor and local nonvanishing}
\label{subsec:rankin-selberg-factor}

We now relate the individual cuspidal contribution
$Z_\pi(s)$ to the Rankin--Selberg $L$-function
$\Lambda_\pi(s,\chi)$.

Recall that $f_0=f_S\otimes e^S$ and that
$\mathcal B_\pi^S$ is an orthonormal basis of
$\pi^{K^S}$. By \eqref{eq:discrete-spectral-Z},
we have
\[
\begin{aligned}
	Z_\pi(s)
	={}
	\sum_{\varphi\in\mathcal B_\pi^S}
	\int_{Z(\mathbb A)P^0(\mathbb Q)
		\backslash G(\mathbb A)}
	\int_{K_q}
	(\pi(f_0)\varphi)(xk)
	\overline{\varphi(xk)}
	F_s(xk)\,dk\,dx.
\end{aligned}
\]
Since $\pi$ is cuspidal, the above integral is
absolutely convergent for $\Re(s)$ sufficiently large.
By the right invariance of the quotient measure and
the normalization $\operatorname{vol}(K_q)=1$,
the compact average may be removed by a change of
variables. Hence
\begin{equation}\label{eq:cuspidal-period}
	\begin{aligned}
		Z_\pi(s)
		={}&
		\sum_{\varphi\in\mathcal B_\pi^S}
		\int_{Z(\mathbb A)P^0(\mathbb Q)
			\backslash G(\mathbb A)}
		(\pi(f_0)\varphi)(x)
		\overline{\varphi(x)}
		F_s(x)\,dx.
	\end{aligned}
\end{equation}

Let $\psi_N$ be the standard non-degenerate character
of $N(\mathbb A)$, trivial on $N(\mathbb Q)$.
For a cusp form $\varphi\in\pi$, write
\[
W_\varphi(g)
=
\int_{N(\mathbb Q)\backslash N(\mathbb A)}
\varphi(ng)\overline{\psi_N(n)}\,dn
\]
for its global Whittaker function.
By the cuspidal Whittaker expansion,
\[
\varphi(g)
=
\sum_{\gamma\in N(\mathbb Q)\backslash P^0(\mathbb Q)}
W_\varphi(\gamma g).
\]
Then the standard unfolding method gives
\[
\begin{aligned}
	Z_\pi(s)
	={}&
	\sum_{\varphi\in\mathcal B_\pi^S}
	\int_{Z(\mathbb A)N(\mathbb Q)
		\backslash G(\mathbb A)}
	(\pi(f_0)\varphi)(x)
	\overline{W_\varphi(x)}
	F_s(x)\,dx.
\end{aligned}
\]
Since $F_s$ is invariant under left translation by
$N(\mathbb A)$, integration over
$N(\mathbb Q)\backslash N(\mathbb A)$ gives
\[
\begin{aligned}
	Z_\pi(s)
	={}&
	\sum_{\varphi\in\mathcal B_\pi^S}
	\int_{Z(\mathbb A)N(\mathbb A)
		\backslash G(\mathbb A)}
	W_{\pi(f_0)\varphi}(x)
	\overline{W_\varphi(x)}
	F_s(x)\,dx.
\end{aligned}
\]

Finally, inserting the definition of the Godement
section $F_s$ and absorbing the integration over
$\mathbb A^\times$ into the integration over the
centre, we arrive at
\begin{equation}\label{eq:global-rankin-selberg-period}
	\begin{aligned}
		Z_\pi(s)
		={}&
		\sum_{\varphi\in\mathcal B_\pi^S}
		\int_{N(\mathbb A)\backslash G(\mathbb A)}
		W_{\pi(f_0)\varphi}(g)
		\overline{W_\varphi(g)}
		\\
		&\qquad\qquad\times
		\Phi(\vec e g)
		\chi(\det g)|\det g|^s\,dg.
	\end{aligned}
\end{equation}
Here the measures are chosen compatibly with the
preceding quotient integrations.

Choose an orthonormal basis of $\pi^{K^S}$ compatible
with the restricted tensor product decomposition
$\pi=\bigotimes_v'\pi_v$.
By the uniqueness of Whittaker models, the global
Whittaker functional factors, up to a nonzero scalar,
into local Whittaker functionals.
Since the local operators $\pi_v(f_v)$ are of finite
rank, the sum in (38) factors into local sums of the
usual Rankin--Selberg integrals
(cf. \cite[pp.~240--241]{Fl} and \cite{JPSS}).
Explicitly, we have
\[
Z_\pi(s)
=
c_\pi\prod_v\mathcal Z_v(s;f_v,\Phi_v),
\]
where $c_\pi$ is a nonzero constant depending only on
$\pi$ and the chosen normalizations and 
\begin{equation}\label{eq:second-local-zeta}
	\begin{aligned}
		\mathcal Z_v(s;f_v,\Phi_v)
		={}&
		\sum_{w\in\mathcal B_v}
		\int_{N(\mathbb Q_v)\backslash G(\mathbb Q_v)}
		W_{\pi_v(f_v)w}(g)
		\overline{W_w(g)}
		\\
		&\qquad\qquad\times
		\Phi_v(\vec e g)
		\chi_v(\det g)|\det g|_v^s\,dg
	\end{aligned}
\end{equation}

For $v\notin S$, the standard unramified computation gives
\[
\mathcal Z_v(s;f_v,\Phi_v)
=
L(s,(\pi_v\otimes\chi_v)\times\widetilde{\pi}_v).
\]
Consequently,
\begin{equation}\label{eq:second-local-factorization}
	Z_\pi(s)
	=
	c_\pi\Lambda_\pi(s,\chi)
	\prod_{v\in S} B_v(s;f_v,\Phi_v),
\end{equation}
where 
\begin{equation}\label{eq:second-normalized-local}
	B_v(s;f_v,\Phi_v)
	=
	\frac{\mathcal Z_v(s;f_v,\Phi_v)}
	{L_v(s,(\pi_v\otimes\chi_v)\times\widetilde\pi_v)}.
\end{equation}
is the normalized local Rankin--Selberg integral. 
The identity holds initially for $\Re(s)$ sufficiently
large and extends by meromorphic continuation.

In order to deduce the vanishing of
$\Lambda_\pi(s,\chi)$ from that of $Z_\pi(s)$,
we need to ensure that none of the normalized
local integrals vanishes at the point under
consideration.

\begin{lemma}[Local nonvanishing]
	\label{lem:local-nonvanishing}
	Let $\rho$ lie in the  critical strip.
	There exist decomposable admissible test data
	$(f_0,\Phi)$, with
	\[
	f_0=f_S\otimes e^S,
	\]
	such that, for every $v\in S$,
	$B_v(s;f_v,\Phi_v)$ is holomorphic in a
	neighborhood of $\rho$ and satisfies
	\[
	B_v(\rho;f_v,\Phi_v)\neq 0.
	\]
\end{lemma}

The proof of Lemma~\ref{lem:local-nonvanishing}
will be given in Section~\ref{sec:local}.
At places where the test data are unrestricted,
the assertion is a consequence of the local
Rankin--Selberg theory \cite{JPSS,Jac}.
At the places $q$ and $\ell$, however, it must
be established subject to the additional local
conditions imposed above.
In particular, at $q$ the test function must
remain right $K_q$-invariant, while at $\ell$
the nonvanishing must be achieved without losing
the support conditions required for the geometric
expansion.

For the data furnished by
Lemma~\ref{lem:local-nonvanishing},
\eqref{eq:second-local-factorization} implies
\begin{equation}\label{eq:second-orders-equal}
	\operatorname{ord}_{s=\rho}Z_\pi(s)
	=
	\operatorname{ord}_{s=\rho}\Lambda_\pi(s,\chi).
\end{equation}
Thus the individual spectral contribution
$Z_\pi(s)$ transfers its order of vanishing
to the Rankin--Selberg $L$-function, provided
that the local data are suitably chosen.

\subsection{Completion of the reduction}

By the preceding discussion, it remains to establish
the required divisibility of the trace integral on
the geometric side. This is precisely where our
holomorphy assumption enters our argument.

In Section~\ref{sec:geom}, we shall express the
geometric side in the form
\begin{equation}
	\frac{J(s;h)}{\Lambda(s,\chi)}
	=
	\sum_E A_E(s;f_h,\Phi)
	\Lambda(s,\chi\otimes\rho_E^0),
\end{equation}
where the sum is finite and the coefficients
$A_E(s;f_h,\Phi)$ are holomorphic in the critical strip.
This expansion, together with Artin holomorphy,
will yield the following lemma.

\begin{lemma}[Geometric divisibility]
	\label{lem:geometric-divisibility}
	Assume Artin holomorphy. For every admissible choice
	of test data $(f_0,\Phi)$ and every $h\in\mathcal H^S$,
	the quotient
	\[
	\frac{J(s;h)}{\Lambda(s,\chi)}
	\]
	admits a holomorphic continuation to the critical
	strip $0<\Re(s)<1$.
\end{lemma}

The proof of Lemma~\ref{lem:geometric-divisibility}
is deferred to Section~\ref{sec:geom}.
Combining this geometric input with spectral separation
and local nonvanishing, we obtain the following
proposition.

\begin{proposition}\label{prop:second-reduction}
	Assume Lemmas~\ref{lem:spectral-expansion-convergence},
	\ref{lem:hecke-character-separation},
	\ref{lem:local-nonvanishing}
	and \ref{lem:geometric-divisibility}.
	Then the quotient
	\[
	\frac{\Lambda_\pi(s,\chi)}{\Lambda(s,\chi)}
	\]
	is entire.
\end{proposition}

\begin{proof}
	Let $\rho$ be a zero of $\Lambda(s,\chi)$ of order $k$.
	Choose the test data $(f_0,\Phi)$ according to
	Lemma~\ref{lem:local-nonvanishing}, and keep
	$f_S$ and $\Phi$ fixed as $h$ varies over $\mathcal H^S$.
	
	By Lemma \ref{lem:geometric-divisibility},
	we have
	\[
	\operatorname{ord}_{s=\rho}J(s;f_h)\geq k
	\qquad\text{for every }h\in\mathcal H^S.
	\]
	Lemma~\ref{lem:second-separation} therefore gives
	\[
	\operatorname{ord}_{s=\rho}Z_\pi(s)\geq k.
	\]
	By \eqref{eq:second-orders-equal}, we conclude that
	\[
	\operatorname{ord}_{s=\rho}\Lambda_\pi(s,\chi)
	=
	\operatorname{ord}_{s=\rho}Z_\pi(s)
	\geq k.
	\]
	Since $\rho$ was an arbitrary zero of
	$\Lambda(s,\chi)$, this proves
	\eqref{eq:second-zero-inclusion} and hence the
	desired entireness.
\end{proof}

It remains to establish the inputs of
Proposition~\ref{prop:second-reduction}.
In Section~\ref{sec:geom}, we prove
Lemma~\ref{lem:geometric-divisibility}
by analyzing the geometric side of the trace formula.
In Section~\ref{sec:spec}, we establish
Lemmas~\ref{lem:spectral-expansion-convergence}
and \ref{lem:hecke-character-separation}
by studying the spectral expansion.
Finally, Section~\ref{sec:local} is devoted to
the proof of Lemma~\ref{lem:local-nonvanishing}.
Together with Proposition~\ref{prop:first-reduction},
these results yield the asserted bound towards the
generalized Ramanujan conjecture.

\section{The geometric side}\label{sec:geom}

The purpose of this section is to prove
Lemma~\ref{lem:geometric-divisibility}.
Our treatment of the geometric side follows the method
of Flicker \cite[Section~2]{Fl}, with the difference that
we allow non-elliptic regular semisimple conjugacy
classes. The support conditions imposed at $\ell$
will enable us to treat all the contributing classes
uniformly.

We emphasize that the classification of the contributing
orbits uses only the local support conditions and is
independent of any convergence assertion. The subsequent
unfolding of the nonnegative majorant is justified by
Tonelli's theorem.

\subsection{The contributing orbits}

Fix $h\in\mathcal H^S$ and write $f=f_h$ for simplicity.
Inserting the definitions of the automorphic kernel
$K_f$ and the Eisenstein series $E_s$ into
\eqref{eq:second-jz-formal}, we obtain formally
\begin{equation}\label{eq:geom-formal-expansion}
	\begin{aligned}
		J(s;h)
		={}&
		\int_{Z(\mathbb A)G(\mathbb Q)\backslash G(\mathbb A)}
		\sum_{\gamma\in Z(\mathbb Q)\backslash G(\mathbb Q)}
		\sum_{\delta\in P(\mathbb Q)\backslash G(\mathbb Q)}
		\\
		&\quad\times f(x^{-1}\gamma x)
		\chi(\det x)|\det x|^s
	\times
		\int_{\mathbb A^\times}
		\Phi(t\vec e\delta x)
		\chi(t)^m|t|^{ms}\,d^\times t\,dx.
	\end{aligned}
\end{equation}

Recall that the quotient
$P(\mathbb Q)\backslash G(\mathbb Q)$ can be
identified with the projective space
$\mathbb P^{m-1}(\mathbb Q)$ via the bijection
\[
\begin{aligned}
	P(\mathbb Q)\backslash G(\mathbb Q)
	&\longrightarrow \mathbb P^{m-1}(\mathbb Q),\\
	P(\mathbb Q)\delta
	&\longmapsto [\vec e\delta].
\end{aligned}
\]
Thus the geometric summation in
\eqref{eq:geom-formal-expansion} is naturally indexed
by pairs consisting of matrix $\gamma\in Z(\mathbb Q)\backslash G(\mathbb Q)$
 and a rational row line $[\vec r]$.
  The diagonal action of $G(\mathbb Q)$ on these pairs
is given by
\[
(\gamma,[\vec r])\cdot g
=
(g^{-1}\gamma g,[\vec r g]).
\]

As in the usual treatment of the geometric side of
the trace formula, later  we will organize the summation over
$\gamma$ according to rational conjugacy classes
modulo the centre.
For a pair $(\gamma,[\vec r])$, let
\[
H_{\gamma,[\vec r]}
=
\left\{
g\in G(\mathbb Q):
g^{-1}\gamma g\in Z(\mathbb Q)\gamma,\quad
[\vec r g]=[\vec r]
\right\}
\]
denote its stabilizer.
The corresponding orbit is thus parametrized by
$H_{\gamma,[\vec r]}\backslash G(\mathbb Q)$.
The unfolding of the summation over this orbit
leads to an integral over
\[
Z(\mathbb A)H_{\gamma,[\vec r]}
\backslash G(\mathbb A).
\]
The structure of these orbital integrals therefore
depends on the stabilizers of the contributing pairs.
Our choice of local data at $\ell$ is designed to
simplify these stabilizers.

We first examine the restrictions imposed on these
pairs by the local data at $\ell$  in Section \ref{subsec:choice of test functions}.
Recall  that $f_\ell^\circ$ is supported on a single
coset $yK_\ell(1)$, where the reduction $\bar y$ is
regular semisimple and has nonzero trace.
If a pair $(\gamma,[\vec r])$ makes a nonzero contribution,
then for some $a\in\mathbb Q_\ell^\times$ we have
\[
ax_\ell^{-1}\gamma x_\ell\in yK_\ell(1).
\]
It follows that $\gamma$ is also regular semisimple and
has nonzero trace.
Moreover, the support condition on $\Phi_\ell$
implies that, whenever the corresponding integrand
is nonzero, the rows
\[
(t_\ell\vec r x_\ell)
(ax_\ell^{-1}\gamma x_\ell)^i
=
t_\ell a^i\vec r\gamma^i x_\ell,
\qquad 0\leq i<m,
\]
have linearly independent reductions modulo $\ell$.
Consequently,
\begin{equation}\label{eq:geom-cyclicity}
	\det
	\begin{pmatrix}
		\vec r\\
		\vec r\gamma\\
		\vdots\\
		\vec r\gamma^{m-1}
	\end{pmatrix}
	\neq 0.
\end{equation}
A row vector $\vec r$ satisfying
\eqref{eq:geom-cyclicity} is called a cyclic row
for $\gamma$.
Since cyclicity is invariant under multiplication
by nonzero scalars, we may also speak of a cyclic
row line $[\vec r]$.

We next show that only finitely many rational
conjugacy classes modulo of $\gamma$ the center can contribute
to \eqref{eq:geom-formal-expansion}.
Write the characteristic polynomial of $\gamma$ as
\[
\det(XI_m-\gamma)
=
X^m+c_1(\gamma)X^{m-1}+\cdots+c_m(\gamma).
\]
For $1\leq i\leq m$, consider the continuous maps
\[
R_i:Z(\mathbb A)\backslash G(\mathbb A)
\longrightarrow\mathbb A,
\qquad
g\longmapsto
\frac{c_i(g)^m}{c_m(g)^i}.
\]
These maps are well-defined since
$c_i(ag)=a^ic_i(g)$ for every $a\in\mathbb A^\times$.
Moreover, they are invariant under conjugation.
Since the support of $f$ is compact modulo the center,
the quantities
\[
R_i(\gamma)=R_i(x^{-1}\gamma x)
\]
lie in fixed compact subsets of $\mathbb A$
whenever $f(x^{-1}\gamma x)\neq0$.
As $\mathbb Q$ is a closed discrete subgroup of
$\mathbb A$, these rational quantities can take
only finitely many values.

By the preceding analysis, we have
$c_1(\gamma)=-\operatorname{tr}(\gamma)\neq0$. So we consider the normalized representative
\[
\gamma^\natural=c_1(\gamma)^{-1}\gamma.
\]
The coefficients of its characteristic polynomial
take only finitely many values, since
\[
c_i(\gamma^\natural)^m
=
\frac{R_i(\gamma)}{R_1(\gamma)^i}.
\]
As a regular semisimple matrix is determined up to
rational conjugacy by its characteristic polynomial,
only finitely many rational conjugacy classes modulo
scalars can contribute to
\eqref{eq:geom-formal-expansion}.

For each of these classes, choose a representative
$\gamma$ and put
\[
E_\gamma=\mathbb Q[\gamma].
\]
Since $\gamma$ is regular semisimple, its minimal
polynomial coincides with its characteristic
polynomial $P_\gamma(X)$, and hence
\[
E_\gamma\simeq\mathbb Q[X]/(P_\gamma(X)).
\]
In particular, $E_\gamma$ is an \'etale
$\mathbb Q$-algebra of dimension $m$ and decomposes as
\[
E_\gamma\simeq\prod_{i=1}^{a_\gamma}E_i,
\qquad
\sum_{i=1}^{a_\gamma}[E_i:\mathbb Q]=m,
\]
where the $E_i$ are number fields.
Let $T_\gamma$ denote the centralizer
of $\gamma$ in $G$, which is a   maximal torus
defined over $\mathbb Q$.
Since the centralizer of $\gamma$ in
$M_m(\mathbb Q)$ is precisely $E_\gamma$, we have
\[
T_\gamma(R)
= (E_\gamma\otimes_{\mathbb Q}R)^\times
\]
for every commutative $\mathbb Q$-algebra $R$.
In particular,
\[
T_\gamma(\mathbb Q)
\simeq\prod_{i=1}^{a_\gamma}E_i^\times,
\qquad
T_\gamma(\mathbb A)
\simeq\prod_{i=1}^{a_\gamma}
\mathbb A_{E_i}^\times.
\]

Fix a cyclic row $\vec r_0$ for $\gamma$. The map
\[
E_\gamma\longrightarrow\mathbb Q^m,
\qquad x\longmapsto\vec r_0x,
\]
is an isomorphism of $\mathbb Q$-vector spaces,
under which the cyclic rows for $\gamma$ correspond
precisely to the invertible elements of $E_\gamma$.
In particular, $T_\gamma(\mathbb Q)$ acts simply
transitively on the set of cyclic rows for $\gamma$,
and transitively on the set of cyclic row lines
for $\gamma$, with the stabilizer of any such line
given by $Z(\mathbb Q)$. Indeed,
Writing $\vec r=\vec r_0t$ with $t\in E_\gamma$,
we have
\[
\begin{pmatrix}
	\vec r\\
	\vec r\gamma\\
	\vdots\\
	\vec r\gamma^{m-1}
\end{pmatrix}
=
\begin{pmatrix}
	\vec r_0\\
	\vec r_0\gamma\\
	\vdots\\
	\vec r_0\gamma^{m-1}
\end{pmatrix}t,
\]
since $t$ commutes with $\gamma$.
As $\vec r_0$ is cyclic for $\gamma$, it follows
that $\vec r$ is cyclic if and only if
$t\in E_\gamma^\times$.
Consequently, $T_\gamma(\mathbb Q)=E_\gamma^\times$
acts simply transitively on the set of cyclic
rows for $\gamma$.

Recall that $G(\mathbb Q)$ acts on the pairs
$(\gamma,[\vec r])$ by
\[
(\gamma,[\vec r])\cdot g
=
(g^{-1}\gamma g,[\vec r g]).
\]
It follows that, for each contributing rational
conjugacy class $\mathfrak c$ modulo scalars,
the pairs $(\gamma,[\vec r])$ with
$\gamma\in\mathfrak c$ and $\vec r$ cyclic for $\gamma$
form a single $G(\mathbb Q)$-orbit.
Moreover, suppose  that $g$ is a stabilizer of the pair $(\gamma,[\vec r])$.
Then there exists $a\in\mathbb Q^\times$ such that
\[
g^{-1}\gamma g=a\gamma.
\]
Taking traces, we obtain
\[
\operatorname{tr}(\gamma)
=a\operatorname{tr}(\gamma).
\]
Since $\operatorname{tr}(\gamma)\neq0$, we have
$a=1$. Consequently, $g\in T_\gamma(\mathbb Q)$.
By the cyclicity of $\vec r$, the stabilizer
of the line $[\vec r]$ in $T_\gamma(\mathbb Q)$
is precisely $Z(\mathbb Q)$. Therefore, the stabilizer of each such pair is $Z(\mathbb Q)$.

\subsection{Toric unfolding and convergence}

Let $\mathcal C$ be a finite set of representatives
for the contributing rational conjugacy classes
modulo scalars obtained in the preceding subsection.
Conjugating each representative if necessary, we
may assume that $\vec e$ is cyclic for every
$\gamma\in\mathcal C$.

We first establish absolute convergence.
For $\sigma>1$, consider the nonnegative integral
\begin{equation}\label{eq:geom-majorant}
	\begin{aligned}
		M(\sigma)
		={}&
		\int_{Z(\mathbb A)G(\mathbb Q)\backslash G(\mathbb A)}
		\sum_{\gamma\in Z(\mathbb Q)\backslash G(\mathbb Q)}
		\sum_{\delta\in P(\mathbb Q)\backslash G(\mathbb Q)}
		|f(x^{-1}\gamma x)|\,|\det x|^\sigma
		\int_{\mathbb A^\times}
		|\Phi(t\vec e\delta x)|\,|t|^{m\sigma}
		\,d^\times t\,dx.
	\end{aligned}
\end{equation}
All interchanges of summation and integration
in the calculation of $M(\sigma)$ are justified
by Tonelli's theorem, with both sides of the
resulting identities allowed to take the value
$+\infty$.

For a pair $(\gamma,[\vec r])$, write
\[
\begin{aligned}
	A_\sigma(\gamma,[\vec r];x)
	={}&
	|f(x^{-1}\gamma x)|\,|\det x|^\sigma
	\int_{\mathbb A^\times}
	|\Phi(t\vec r x)|\,|t|^{m\sigma}
	\,d^\times t.
\end{aligned}
\]
So 
$$M(\sigma)=	\int_{Z(\mathbb A)G(\mathbb Q)\backslash G(\mathbb A)}
\sum_{\gamma\in Z(\mathbb Q)\backslash G(\mathbb Q)}
\sum_{[\vec r]\in\mathbb P^{m-1}(\mathbb Q)}
A_\sigma(\gamma,[\vec r];x)dx.$$
Recall that the action of $g\in G(\mathbb Q)$ on these pairs is given by
\[
(\gamma,[\vec r])\cdot g
=
(g^{-1}\gamma g,[\vec r g]).
\]
By the product formula, this action is compatible
with left translation in the integration variable:
\[
A_\sigma(g^{-1}\gamma g,[\vec r g];x)
=
A_\sigma(\gamma,[\vec r];gx).
\]
By the orbit classification in the preceding
subsection, the contributing pairs form finitely
many $G(\mathbb Q)$-orbits, represented by
$(\gamma,[\vec e])$ with $\gamma\in\mathcal C$.
Since the stabilizer of each such pair is
$Z(\mathbb Q)$, we may reorganize the double
summation in \eqref{eq:geom-majorant} as
\[
\begin{aligned}
	\sum_{\gamma\in Z(\mathbb Q)\backslash G(\mathbb Q)}
	\sum_{[\vec r]\in\mathbb P^{m-1}(\mathbb Q)}
	A_\sigma(\gamma,[\vec r];x)
&=
	\sum_{\gamma\in\mathcal C}
	\sum_{g\in Z(\mathbb Q)\backslash G(\mathbb Q)}
	A_\sigma(g^{-1}\gamma g,[\vec e g];x)
\\&=
	\sum_{\gamma\in\mathcal C}
	\sum_{g\in Z(\mathbb Q)\backslash G(\mathbb Q)}
	A_\sigma(\gamma,[\vec e];gx).
\end{aligned}
\]
Substituting this identity into \eqref{eq:geom-majorant} and applying Tonelli's theorem and the unfolding method, we obtain
\begin{equation}\label{eq:geom-unfolding-majorant}
\begin{aligned}
	M(\sigma)
	={}&
	\sum_{\gamma\in\mathcal C}
	\int_{Z(\mathbb A)G(\mathbb Q)\backslash G(\mathbb A)}
	\sum_{g\in Z(\mathbb Q)\backslash G(\mathbb Q)}
	A_\sigma(\gamma,[\vec e];gx)\,dx
	\\
	={}&
	\sum_{\gamma\in\mathcal C}
	\int_{Z(\mathbb A)\backslash G(\mathbb A)}
	A_\sigma(\gamma,[\vec e];x)\,dx \\
	=&\sum_{\gamma\in\mathcal C}
	\int_{Z(\mathbb A)\backslash G(\mathbb A)}
	|f(x^{-1}\gamma x)|\,|\det x|^\sigma
	\int_{\mathbb A^\times}
	|\Phi(t\vec e x)|\,|t|^{m\sigma}
	\,d^\times t\,dx\\
	=&\sum_{\gamma\in\mathcal C}
	\int_{G(\mathbb A)}
	|f(x^{-1}\gamma x)|\,
	|\Phi(\vec e x)|\,|\det x|^\sigma\,dx.
\end{aligned}
\end{equation}

For each $\gamma\in\mathcal C$, recall that  $T_\gamma$ is the centralizer
of $\gamma$ in $G$, and
\[
E_\gamma=\mathbb Q[\gamma]
\simeq\prod_{i=1}^{a_\gamma}E_i.
\]
Since $f(x^{-1}\gamma x)$ is invariant under
left translation by $T_\gamma(\mathbb A)$,
the corresponding integral in
\eqref{eq:geom-unfolding-majorant} can be written as
\begin{equation}\label{eq:geom-toric-majorant}
	\begin{aligned}
		\int_{T_\gamma(\mathbb A)\backslash G(\mathbb A)}
		|f(x^{-1}\gamma x)|\,|\det x|^\sigma
		\int_{T_\gamma(\mathbb A)}
		|\Phi(\vec e t x)|\,|\det t|^\sigma
		\,dt\,dx.
	\end{aligned}
\end{equation}

We claim that the function
$x\mapsto f(x^{-1}\gamma x)$ has compact support
on $T_\gamma(\mathbb A)\backslash G(\mathbb A)$.
To see this, first consider a single place $v$.
Since the support of $f_v$ is compact modulo the
center and $\det(x_v^{-1}\gamma x_v)=\det\gamma$,
the contributing conjugates of $\gamma$ lie
in a compact subset of $G(\mathbb Q_v)$.
As $\gamma$ is regular semisimple, its conjugacy
orbit is closed, and the orbit map induces
a homeomorphism from
$T_\gamma(\mathbb Q_v)\backslash G(\mathbb Q_v)$
onto that orbit.
Thus the claimed compactness holds locally.

To deduce compactness on the adelic quotient,
it remains to show that, for almost all finite
primes $p$, the support of
$x_p\mapsto f_p(x_p^{-1}\gamma x_p)$
is contained in the image of $K_p$ in
$T_\gamma(\mathbb Q_p)\backslash G(\mathbb Q_p)$.

Recall that $f=f_h=f_S\otimes h$, where
$h\in\mathcal H^S$.
Since the local component of $h$ coincides
with the identity element $e_p$ at almost all
finite primes $p$, thus
\[
\operatorname{supp}(f_p)
\subseteq Z(\mathbb Q_p)K_p
\]
at almost all finite primes.
Moreover, since $\gamma\in G(\mathbb Q)$, we have
$\gamma\in K_p$ at almost all finite primes.
Recall that $E_\gamma=\mathbb Q[\gamma]$, and let
$\mathcal O_{\gamma,p}$ denote the maximal order in
$E_\gamma\otimes_{\mathbb Q}\mathbb Q_p$.
Since $\gamma$ is regular semisimple, we have
$\operatorname{disc}(P_\gamma)\neq0$.
Thus, for almost all finite primes $p$, we have
\[
\gamma\in K_p,
\qquad
\operatorname{disc}(P_\gamma)\in\mathbb Z_p^\times.
\]
For such primes, we have $\mathbb Z_p[\gamma]=\mathcal O_{\gamma,p}$.
Finally, since $\vec e$ and $\gamma$ are rational and $\vec{e}$ is cyclic for $\gamma$, it follows that
\[
\vec e\,\mathcal O_{\gamma,p}
=
\mathbb Z_p^m
\]
for almost all finite primes $p$.

Let $S'$ be a finite set of places containing $S$
and all the places at which any of the preceding
properties fails.
For $p\notin S'$, suppose that
\[
f_p(x_p^{-1}\gamma x_p)\neq0.
\]
By the support condition, we may write
\[
x_p^{-1}\gamma x_p=z_pk_p,
\qquad
z_p\in\mathbb Q_p^\times,\quad k_p\in K_p.
\]
Taking determinants gives
\[
\det\gamma=z_p^m\det k_p.
\]
Since both $\det\gamma$ and $\det k_p$ belong to
$\mathbb Z_p^\times$, we have
$z_p\in\mathbb Z_p^\times$.
Consequently,
\[
x_p^{-1}\gamma x_p\in K_p.
\]
Consider the lattice
\[
L_p=\mathbb Z_p^m x_p^{-1}.
\]
The preceding property implies that
\[
L_p\gamma
=
\mathbb Z_p^m
(x_p^{-1}\gamma x_p)x_p^{-1}
=
L_p.
\]
Thus $L_p$ is stable under
$\mathbb Z_p[\gamma]=\mathcal O_{\gamma,p}$.

Under the isomorphism
\[
E_\gamma\otimes_{\mathbb Q}\mathbb Q_p
\longrightarrow\mathbb Q_p^m,
\qquad t\longmapsto\vec e t,
\]
the lattice $L_p$ therefore corresponds to a
fractional ideal of $\mathcal O_{\gamma,p}$.
Since
\[
\mathcal O_{\gamma,p}
\simeq
\prod_{i=1}^{a_\gamma}
\prod_{w\mid p}\mathcal O_{E_{i,w}}
\]
is a finite product of discrete valuation rings,
every such fractional ideal is principal.
Hence there exists
\[
t_p\in
(E_\gamma\otimes_{\mathbb Q}\mathbb Q_p)^\times
=T_\gamma(\mathbb Q_p)
\]
such that
\[
L_p
=
\vec e\,\mathcal O_{\gamma,p}t_p
=
\mathbb Z_p^m t_p.
\]
It follows that
\[
\mathbb Z_p^m t_px_p=\mathbb Z_p^m,
\]
and therefore $t_px_p\in K_p$.
We have thus shown that, for every $p\notin S'$,
\[
f_p(x_p^{-1}\gamma x_p)\neq0
\quad\Longrightarrow\quad
x_p\in T_\gamma(\mathbb Q_p)K_p.
\]

At almost all finite places we already have
$x_p\in K_p$, so that the corresponding
$t_p\in T_\gamma(\mathbb Q_p)$ may be chosen
to be the identity. Hence the local choices
$(t_v)_v$ indeed define an element of
$T_\gamma(\mathbb A)$.
Combining this with the local compactness at
the places in $S'$, we conclude, by Tychonoff's
theorem and the restricted product topology of
$G(\mathbb A)$, that the support of
$x\mapsto f(x^{-1}\gamma x)$ on
$T_\gamma(\mathbb A)\backslash G(\mathbb A)$
admits representatives in a compact subset
$D_\gamma$ of $G(\mathbb A)$.

Under the identification
\[
T_\gamma(\mathbb A)
\simeq
\prod_{i=1}^{a_\gamma}\mathbb A_{E_i}^{\times},
\]
the inner integral in \eqref{eq:geom-toric-majorant}
is a Tate integral over the étale algebra $E_\gamma$.
Since $\vec e$ is cyclic for $\gamma$ and
$x$ ranges over the compact set $D_\gamma$,
the functions $t\mapsto|\Phi(\vec e t x)|$
admit a common Schwartz--Bruhat majorant on
$E_\gamma\otimes_{\mathbb Q}\mathbb A$.
Consequently, the inner integral converges
absolutely and uniformly for $x\in D_\gamma$
when $\sigma>1$.
As the outer integral is over a compact subset
of $T_\gamma(\mathbb A)\backslash G(\mathbb A)$
and $\mathcal C$ is finite, we conclude that
$M(\sigma)<\infty$ for every $\sigma>1$.
This completes the proof of absolute convergence.

\subsection{Artin formalism and geometric divisibility}

We now relate the orbital integrals obtained in the
preceding subsection to Hecke and Artin $L$-functions.
By linearity, it suffices to consider decomposable
test data.

By the absolute convergence established above,
the compact averaging operator in
\eqref{eq:second-trace-integral} may be removed,
and the unfolding of the original trace integral
is justified for $\Re(s)>1$.
Repeating the unfolding process as in \eqref{eq:geom-unfolding-majorant} and \eqref{eq:geom-toric-majorant}
without taking absolute values, we obtain
\begin{equation}\label{eq:geom-expansion}
	J(s;h)=\sum_{\gamma\in\mathcal C}I_\gamma(s),
\end{equation}
where
\begin{equation}\label{eq:geom-orbital-integral}
	\begin{aligned}
		I_\gamma(s)
		={}&
		\int_{T_\gamma(\mathbb A)\backslash G(\mathbb A)}
		f(x^{-1}\gamma x)
		\chi(\det x)|\det x|^s
		\int_{T_\gamma(\mathbb A)}
		\Phi(\vec e t x)
		\chi(\det t)|\det t|^s
		\,dt\,dx.
	\end{aligned}
\end{equation}

Recall that
\[
E_\gamma=\mathbb Q[\gamma]
\simeq\prod_{i=1}^{a_\gamma}E_i,
\]
and that
\[
E_\gamma\otimes_{\mathbb Q}\mathbb A
\simeq
\prod_{i=1}^{a_\gamma}\mathbb A_{E_i},
\qquad
T_\gamma(\mathbb A)
\simeq
\prod_{i=1}^{a_\gamma}\mathbb A_{E_i}^\times.
\]
Under these identifications, the determinant map
corresponds to the product of the norm maps, namely
\[
\det t
=
\prod_{i=1}^{a_\gamma}
N_{E_i/\mathbb Q}(t_i),
\qquad
t=(t_1,\ldots,t_{a_\gamma}).
\]
In particular,
$
|\det t|
=
\prod_{i=1}^{a_\gamma}
|t_i|_{\mathbb A_{E_i}}.
$

For each $i$, put
\[
\chi_i=\chi\circ N_{E_i/\mathbb Q},
\]
regarded as a unitary id\`ele class character
of $E_i$.
We denote its completed Hecke $L$-function by
$\Lambda_{E_i}(s,\chi_i)$.
For fixed $x\in G(\mathbb A)$, write
\[
\Phi_x(t)=\Phi(\vec e t x)
\in\mathcal S(E_\gamma\otimes_{\mathbb Q}\mathbb A).
\]
Then the inner integral in
\eqref{eq:geom-orbital-integral} is the zeta integral
\[
Z_\gamma(s,x)
:=
\int_{\prod_i\mathbb A_{E_i}^\times}
\Phi_x(t)
\prod_{i=1}^{a_\gamma}
\chi_i(t_i)|t_i|_{\mathbb A_{E_i}}^s
\,d^\times t.
\]
Here we normalize the multiplicative Haar measures
at the finite places so that the groups of local
units have volume one, with the corresponding
quotient measure in \eqref{eq:geom-orbital-integral}.

We claim that
\begin{equation}\label{eq:geom-tate-normalized}
	Z_\gamma(s,x)
	=
	B_\gamma(s,x)
	\prod_{i=1}^{a_\gamma}
	\Lambda_{E_i}(s,\chi_i),
\end{equation}
where $B_\gamma(s,x)$ is holomorphic in
$\Re(s)>0$, locally uniformly for $x$ in
compact subsets of $G(\mathbb A)$.

To prove this, choose a compact set
$D_\gamma\subset G(\mathbb A)$ containing
representatives for the support of
$x\mapsto f(x^{-1}\gamma x)$ on
$T_\gamma(\mathbb A)\backslash G(\mathbb A)$,
as constructed in the preceding subsection.
By the compactness of $D_\gamma$, after enlarging
the finite set $S'$ if necessary, we may assume that
\[
x_p\in K_p,\qquad
\Phi_p=\mathbf 1_{\mathbb Z_p^m},\qquad
\vec e\,\mathcal O_{\gamma,p}=\mathbb Z_p^m
\]
for all $p\notin S'$ and all $x\in D_\gamma$.

For every place $v$ of $\mathbb Q$, we have
the identification
\[
E_\gamma\otimes_{\mathbb Q}\mathbb Q_v
\simeq
\prod_{i=1}^{a_\gamma}
\prod_{w\mid v}E_{i,w},
\]
under which
\[
T_\gamma(\mathbb Q_v)
\simeq
\prod_{i=1}^{a_\gamma}
\prod_{w\mid v}E_{i,w}^{\times}.
\]
Denote the corresponding local zeta integral by
\[
Z_{\gamma,v}(s,x_v)
=
\int_{T_\gamma(\mathbb Q_v)}
\Phi_v(\vec e t_vx_v)
\chi_v(\det t_v)|\det t_v|_v^s\,dt_v.
\]

For $p\notin S'$, the above properties imply that
\[
\Phi_p(\vec e t_px_p)
=
\mathbf 1_{\mathcal O_{\gamma,p}}(t_p)
=
\prod_{i=1}^{a_\gamma}
\prod_{w\mid p}
\mathbf 1_{\mathcal O_{E_{i,w}}}(t_{i,w}).
\]
Moreover, the characters $\chi_{i,w}$ are unramified
at all places above such primes $p$.
By the standard unramified computation of local
zeta integrals, we therefore obtain
\[
Z_{\gamma,p}(s,x_p)
=
\prod_{i=1}^{a_\gamma}
\prod_{w\mid p}L_w(s,\chi_{i,w}).
\]
For $v\in S'$, the compactness of $D_\gamma$
implies, as in the preceding subsection, that the
Schwartz--Bruhat functions
\[
t_v\longmapsto\Phi_v(\vec e t_vx_v),
\qquad x\in D_\gamma,
\]
admit a common majorant which factors over the
local fields $E_{i,w}$.
Since the characters $\chi_{i,w}$ are unitary,
the absolute convergence of local zeta integrals
implies that $Z_{\gamma,v}(s,x_v)$ converges
absolutely and locally uniformly in $\Re(s)>0$,
uniformly for $x\in D_\gamma$.
In particular, it is holomorphic in this half-plane.

We now define the normalized local integrals by
\[
B_{\gamma,v}(s,x_v)
=
\frac{Z_{\gamma,v}(s,x_v)}
{\displaystyle
	\prod_{i=1}^{a_\gamma}
	\prod_{w\mid v}L_w(s,\chi_{i,w})}.
\]
Since the local $L$-factors in the denominator
are holomorphic and nonvanishing in $\Re(s)>0$,
the normalized integrals $B_{\gamma,v}(s,x_v)$
are holomorphic and locally uniformly bounded
in this half-plane, uniformly for $x\in D_\gamma$.
Furthermore, by the unramified computation above,
\[
B_{\gamma,p}(s,x_p)=1
\qquad(p\notin S',\ x\in D_\gamma).
\]
Consequently, the Euler product
\[
Z_\gamma(s,x)=\prod_v Z_{\gamma,v}(s,x_v),
\qquad \Re(s)>1,
\]
gives
\[
Z_\gamma(s,x)
=
B_\gamma(s,x)
\prod_{i=1}^{a_\gamma}
\Lambda_{E_i}(s,\chi_i),
\]
where
\[
B_\gamma(s,x)
=
\prod_{v\in S'}B_{\gamma,v}(s,x_v),
\qquad x\in D_\gamma.
\]
As a finite product, $B_\gamma(s,x)$ is
holomorphic in $\Re(s)>0$ and locally uniformly
bounded in $s$, uniformly for $x\in D_\gamma$.
This proves \eqref{eq:geom-tate-normalized}.

Substituting \eqref{eq:geom-tate-normalized}
into \eqref{eq:geom-orbital-integral}, we obtain
\begin{equation}\label{eq:geom-hecke-expansion}
	J(s;h)
	=
	\sum_{\gamma\in\mathcal C}
	H_\gamma(s)
	\prod_{i=1}^{a_\gamma}
	\Lambda_{E_i}(s,\chi_i),
\end{equation}
where
\[
H_\gamma(s)
=
\int_{T_\gamma(\mathbb A)\backslash G(\mathbb A)}
f(x^{-1}\gamma x)
\chi(\det x)|\det x|^s
B_\gamma(s,x)\,dx.
\]
The integrand is well-defined on the quotient.
Since the integral defining $H_\gamma(s)$
is supported on a compact subset of
$T_\gamma(\mathbb A)\backslash G(\mathbb A)$,
and its integrand is holomorphic and locally
uniformly bounded in $\Re(s)>0$,
we conclude that $H_\gamma(s)$ is holomorphic
in this half-plane.

Fix $\gamma\in\mathcal C$, and put
\[
K=\mathbb Q(\zeta_{N_\chi}),
\]
where $N_\chi$ is the conductor of $\chi$.
Choose a finite Galois extension $F/\mathbb Q$
containing $K$ and all the fields $E_i$, and write
\[
\Gamma=\operatorname{Gal}(F/\mathbb Q),
\qquad
\Gamma_i=\operatorname{Gal}(F/E_i),
\qquad
G_K=\operatorname{Gal}(K/\mathbb Q).
\]
Through the canonical isomorphism
\[
G_K\simeq
(\mathbb Z/N_\chi\mathbb Z)^\times,
\]
the Dirichlet character $\chi$ defines a
one-dimensional representation
$\chi_K$ of $G_K$. Let $\widetilde\chi$
be the one-dimensional representation of $\Gamma$
obtained by composing $\chi_K$ with the natural
projection $\Gamma\twoheadrightarrow G_K.$
Since $\widetilde\chi$ is one-dimensional,
it factors through $\Gamma^{\mathrm{ab}}$.

For any number field $M$, write
\[
C_M=M^\times\backslash\mathbb A_M^\times
\]
for its id\`ele class group.
Recall that
\[
\chi_i=\chi\circ N_{E_i/\mathbb Q}
\]
is an id\`ele class character of $E_i$.
By the transitivity of norm maps, we have
\[
N_{E_i/\mathbb Q}\circ N_{F/E_i}
=
N_{F/\mathbb Q}
=
N_{K/\mathbb Q}\circ N_{F/K}.
\]
Consequently,
\[
N_{F/\mathbb Q}(C_F)
\subseteq N_{K/\mathbb Q}(C_K)
\subseteq\ker(\chi),
\]
which implies that
\[
N_{F/E_i}(C_F)\subseteq\ker(\chi_i).
\]

Write
$
j_i:\Gamma_i^{\mathrm{ab}}
\longrightarrow\Gamma^{\mathrm{ab}}
$
to be the homomorphism induced by the inclusion $\Gamma_i\hookrightarrow\Gamma$.
By the functoriality of global Artin reciprocity
with respect to norm maps and restriction maps
\cite[Ch.~IV, Proposition~6.4;
Ch.~VI, Theorem~5.5]{Neu},
we obtain the following commutative diagram:
\[
\begin{array}{ccccc}
	\displaystyle\frac{C_{E_i}}{N_{F/E_i}(C_F)}
	&\xrightarrow{\  N_{E_i/\mathbb Q}\ }&
	\displaystyle\frac{C_{\mathbb Q}}{N_{F/\mathbb Q}(C_F)}
	&\xrightarrow{\ \operatorname{pr}\ }&
	\displaystyle\frac{C_{\mathbb Q}}{N_{K/\mathbb Q}(C_K)}
	\\[14pt]
	\downarrow\scriptstyle{\operatorname{rec}_{F/E_i}}
	&&
	\downarrow\scriptstyle{\operatorname{rec}_{F/\mathbb Q}}
	&&
	\downarrow\scriptstyle{\operatorname{rec}_{K/\mathbb Q}}
	\\[10pt]
	\Gamma_i^{\mathrm{ab}}
	&\xrightarrow{\ j_i\ }&
	\Gamma^{\mathrm{ab}}
	&\xrightarrow{\ \operatorname{pr}_K\ }&
	G_K.
\end{array}
\]
Here all three vertical maps are the corresponding reciprocity maps, which are isomorphisms.
From this we can see that $\tilde{\chi}|_{\Gamma_i}\circ\operatorname{rec}_{E_i}=\chi\circ N_{E_i/\mathbb Q}$.
Thus by the local-global compatibility of Artin reciprocity,
the Hecke and Artin $L$-factors associated with
$\chi_i$ and $\widetilde\chi|_{\Gamma_i}$ agree
at every place of $E_i$, including the archimedean
places. Artin induction and the projection formula
therefore give
\[
	\Lambda_{E_i}(s,\chi_i)
=
	\Lambda_{E_i}(s,\widetilde\chi|_{\Gamma_i})
	=
	\Lambda\left(
	s,\operatorname{Ind}_{\Gamma_i}^{\Gamma}
	(\widetilde\chi|_{\Gamma_i})
	\right)
=
	\Lambda\left(
	s,\widetilde\chi\otimes
	\operatorname{Ind}_{\Gamma_i}^{\Gamma}
	\mathbf 1
	\right).
\]

Define the  representation
\[
\rho_{E_\gamma}
=
\bigoplus_{i=1}^{a_\gamma}
\operatorname{Ind}_{\Gamma_i}^{\Gamma}\mathbf1,
\]
whose dimension is
\[
\dim\rho_{E_\gamma}
=
\sum_{i=1}^{a_\gamma}[E_i:\mathbb Q]
=m.
\]
Since each summand contains the trivial
representation, $\rho_{E_\gamma}$ contains
at least one trivial summand.
We may therefore write
\[
\rho_{E_\gamma}
\simeq\mathbf1\oplus\rho_{E_\gamma}^0,
\]
where $\rho_{E_\gamma}^0$ is a representation
of dimension $m-1$.
Then we obtain
\begin{equation}\label{eq:artin}
	\frac{
		\displaystyle\prod_{i=1}^{a_\gamma}
		L_{E_i}(s,\chi_i)
	}{L(s,\chi)}
	=
	L(s,\widetilde\chi\otimes\rho_{E_\gamma}^0),
\end{equation}
and
\begin{equation}\label{eq:geom-completed-artin}
	\frac{
		\displaystyle\prod_{i=1}^{a_\gamma}
		\Lambda_{E_i}(s,\chi_i)
	}{\Lambda(s,\chi)}
	=
	\Lambda(s,\widetilde\chi\otimes\rho_{E_\gamma}^0).
\end{equation}

Dividing \eqref{eq:geom-hecke-expansion} by
$\Lambda(s,\chi)$ and applying
\eqref{eq:geom-completed-artin}, we conclude that
\begin{equation}\label{eq:geom-artin-expansion}
	\frac{J(s;h)}{\Lambda(s,\chi)}
	=
	\sum_{\gamma\in\mathcal C}
	H_\gamma(s)
	\Lambda(s,\widetilde\chi\otimes\rho_{E_\gamma}^0).
\end{equation}
Assume Artin holomorphy over $\mathbb Q$.
Every nontrivial irreducible constituent of
$\widetilde\chi\otimes\rho_{E_\gamma}^0$
has an entire finite Artin $L$-function.
Any trivial constituent contributes a factor
$\zeta(s)$, which is holomorphic in the 
critical strip.
Moreover, all the associated archimedean
Gamma factors are holomorphic in this strip.
Since each $H_\gamma(s)$ is holomorphic in
$\Re(s)>0$ and $\mathcal C$ is finite,
\eqref{eq:geom-artin-expansion} shows that
\[
\frac{J(s;h)}{\Lambda(s,\chi)}
\]
admits a holomorphic continuation to
$0<\Re(s)<1$.
This proves Lemma~\ref{lem:geometric-divisibility}.

\section{The spectral side: local nonvanishing}
\label{sec:local}

In this section, we prove Lemma~\ref{lem:local-nonvanishing}
by constructing admissible local test data for which the
normalized local Rankin--Selberg integrals do not vanish at
a prescribed point $\rho$ with $0<\Re(\rho)<1$.

We begin by defining the local periods.
For each place $v$ of $\mathbb Q$, realize $\pi_v$ in
its Whittaker model $\mathcal W(\pi_v,\psi_{N,v})$,
where $\psi_{N,v}$ is the local component of the
standard generic character of $N(\mathbb A)$.
Fix an invariant Hermitian inner product on $\pi_v$,
and denote by $W_w$ the Whittaker function associated
with a smooth vector $w\in\pi_v$.
For $w_1,w_2\in\pi_v$ and
$\Phi_v\in\mathcal S(\mathbb Q_v^m)$, define the local
Rankin--Selberg integral
\begin{equation}
	\label{eq:local-rs-integral}
	\Psi_v(s;w_1,w_2,\Phi_v)
	=
	\int_{N(\mathbb Q_v)\backslash G(\mathbb Q_v)}
	W_{w_1}(g)\overline{W_{w_2}(g)}
	\Phi_v(\vec e g)
	\chi_v(\det g)|\det g|_v^s\,dg,
\end{equation}
initially for $\Re(s)$ sufficiently large, with respect
to the quotient Haar measure on
$N(\mathbb Q_v)\backslash G(\mathbb Q_v)$.

Let
\[
f_v\in C_c^\infty
\bigl(Z_v\backslash G_v,\omega_v^{-1}\bigr),
\]
with $f_v$ bi-$K_\infty$-finite when $v=\infty$.
Thus the operator $\pi_v(f_v)$
has finite rank.
Choose an orthonormal basis $\mathscr B_v$ of a
finite dimensional smooth subspace of $\pi_v$
containing the ranges of both $\pi_v(f_v)$ and
$\pi_v(f_v)^*$. We define the local period by
\begin{equation}
	\label{eq:local-period}
	Z_v(s;f_v,\Phi_v)
	=
	\sum_{w\in\mathscr B_v}
	\Psi_v(s;\pi_v(f_v)w,w,\Phi_v).
\end{equation}
The resulting expression is independent of the
choice of the finite-dimensional subspace and its
orthonormal basis.
We further define the normalized local period
\begin{equation}
	\label{eq:normalized-local-period}
	B_v(s;f_v,\Phi_v)
	=
	\frac{Z_v(s;f_v,\Phi_v)}
	{L_v(s,(\pi_v\otimes\chi_v)\times\widetilde\pi_v)}.
\end{equation}
By the local Rankin--Selberg theory, the normalized
local period extends to an entire function of $s$.

At every unramified finite place of $\pi$, we normalize
the Whittaker model so that the unit spherical vector
$w_v^0\in\pi_v^{K_v}$ satisfies
\[
W_{w_v^0}(1)=1.
\]
With the normalization
\[
\operatorname{vol}
\bigl(N(\mathbb Q_v)\backslash N(\mathbb Q_v)K_v\bigr)
=1,
\]
the standard unramified Rankin--Selberg calculation gives
\[
Z_v(s;e_v,\mathbf 1_{\mathbb Z_v^m})
=
L_v(s,(\pi_v\otimes\chi_v)\times\widetilde\pi_v),
\qquad v\notin S.
\]
In particular,
\[
B_v(s;e_v,\mathbf 1_{\mathbb Z_v^m})=1,
\qquad v\notin S.
\]
It therefore suffices to construct nonvanishing local
data at the places in $S$.
We treat separately the unconstrained places
$v\in S\setminus\{q,\ell\}$, the ramified twisting
prime $q$, and the auxiliary prime $\ell$.

\subsection{General places}
\label{subsec:local-unconstrained}

We prove Lemma~\ref{lem:local-nonvanishing} for
$v\in S\setminus\{q,\ell\}$. At these places we may choose both
Whittaker vectors in \eqref{eq:local-rs-integral}. To realize the
resulting integral as a local period, we construct a test function
which acts by a prescribed rank-one operator and admits the
convolution factorization required in
Subsection~\ref{subsec:choice of test functions}.

We retain $*$ for convolution modulo the centre. Thus, for
$f,h\in C_c^\infty(Z_v\backslash G_v,\omega_v^{-1})$,
\[
(f*h)(g)=\int_{Z_v\backslash G_v} f(x)h(x^{-1}g)\,d x,
\qquad h^*(g)=\overline{h(g^{-1})}.
\]
The integrand is well defined on $Z_v\backslash G_v$ since the two
central character factors cancel under $x\mapsto zx$.
In the proof below we also use convolution on $G_v$ itself,
denoted by $\star$. For $a,b\in C_c^\infty(G_v)$ we write
\[
(a\star b)(g)=\int_{G_v}a(x)b(x^{-1}g)\,dx.
\]
We use the same symbol $\star$ for convolution of compactly
supported measures on $G_v$, identifying $a$ with $a(x)\,dx$.

\begin{lemma}[Realization of rank-one operators]
	\label{lem:local-unconstrained}
	Let $w_1,w_2$ be smooth vectors in $\pi_v$, assumed to be
	$K_\infty$-finite if $v=\infty$. There exist
	\[
	h_{1,v},h_{2,v}\in C_c^\infty(Z_v\backslash G_v,\omega_v^{-1})
	\]
	such that
	\begin{equation}\label{eq:local-rank-one-factorization}
		\pi_v(h_{1,v}*h_{2,v}^*)w=\langle w,w_2\rangle w_1
		\qquad(w\in\pi_v).
	\end{equation}
	At $v=\infty$ both factors may be chosen bi-$K_\infty$-finite.
\end{lemma}

\begin{proof}
	Write $T_vw=\langle w,w_2\rangle w_1$. We first construct the
	operators on $G_v$ and then impose the central transformation
	by integration over $Z_v$. To distinguish the two actions, put
	\[
	\pi_v^G(a)=\int_{G_v}a(g)\pi_v(g)\,dg,
	\qquad
	\pi_v(h)=\int_{Z_v\backslash G_v}h(g)\pi_v(g)\,d g.
	\]
	For a compactly supported measure $\mu$ on $G_v$ we likewise
	write $\pi_v^G(\mu)=\int_{G_v}\pi_v(g)\,d\mu(g)$.
	
We first choose a finite-dimensional subspace
$V_v$ of $\pi_v$ containing both $w_1$ and $w_2$,
together with a compactly supported convolution
idempotent $\mu_v$ whose action is the orthogonal
projection onto $V_v$.
At finite places, this follows from the smoothness
and admissibility of $\pi_v$, by taking $V_v$ to
be the space of invariants under a sufficiently
small compact open subgroup. At the archimedean
place, this follows from admissibility and the
$K_\infty$-finiteness of $w_1$ and $w_2$, by
taking $V_v$ to be a finite sum of
$K_\infty$-isotypic subspaces and using the
corresponding character idempotent on $K_\infty$.
In either case, by the orthogonality relations 	for compact groups, the operator
\[
P_v=\pi_v(\mu_v)
\]
is the orthogonal projection onto $V_v$.

	Consider the convolution algebra
	\[
	\mathcal A_v=\mu_v\star C_c^\infty(G_v)\star\mu_v.
	\]
	For $b\in C_c^\infty(G_v)$ we have
	\[
	\pi_v^G(\mu_v\star b\star\mu_v)=P_v\pi_v^G(b)P_v.
	\]
	Thus every element of $\mathcal A_v$ preserves $V_v$ and
	annihilates $V_v^\perp$. 
	To see that $\mathcal A_v$ acts
	irreducibly on $V_v$, fix $0\ne u\in V_v$.
Using smooth approximate identities
on $G_v$, it follows that the linear subspace
\[
\{\pi_v(b)u:b\in C_c^\infty(G_v)\}
\]
is dense in the Hilbert space of $\pi_v$.
Applying the  projection $P_v$,
and using $P_vu=u$, we obtain that
\[
\begin{aligned}
	\{P_v\pi_v(b)u:b\in C_c^\infty(G_v)\}
	&=
	\{\pi_v(\mu_v*b*\mu_v)u:
	b\in C_c^\infty(G_v)\}\\
	&=
	\{\pi_v(a)u:a\in\mathcal A_v\}
\end{aligned}
\]
is dense in $V_v$.
Since $V_v$ is finite-dimensional, this
linear subspace is closed and hence
coincides with $V_v$.
	
	It follows from Burnside's theorem that
\[
\pi_v(\mathcal A_v)|_{V_v}
=
\operatorname{End}_{\mathbb C}(V_v).
\]
Consequently, there exist
$a_{1,v},a_{2,v}\in\mathcal A_v$ such that
\[
\pi_v(a_{1,v})|_{V_v}=T_v|_{V_v},
\qquad
\pi_v(a_{2,v})|_{V_v}=\operatorname{Id}_{V_v}.
\]
Since these operators annihilate $V_v^\perp$,
we obtain
\[
\pi_v(a_{1,v})=T_v,
\qquad
\pi_v(a_{2,v})=P_v.
\]

	We now pass to convolution modulo the centre. For $i=1,2$, put
	\[
	h_{i,v}(g)=\int_{Z_v}a_{i,v}(zg)\omega_v(z)\,d^\times z.
	\]
	These functions are smooth and compactly supported modulo $Z_v$,
	and a change of variables gives
	$h_{i,v}(z_0g)=\omega_v(z_0)^{-1}h_{i,v}(g)$ for $z_0\in Z_v$.
	At infinity, convolution on both sides by $\mu_\infty$ makes
	$a_{i,\infty}$ bi-$K_\infty$-finite, a property preserved by
	integration over the centre. With compatible Haar measures,
	$\pi_v(zg)=\omega_v(z)\pi_v(g)$ gives
	\[
	\begin{aligned}
		\pi_v(h_{i,v})
		&=\int_{Z_v\backslash G_v}\int_{Z_v}
		a_{i,v}(zg)\omega_v(z)\pi_v(g)\,d^\times z\,d\dot g\\
		&=\int_{Z_v\backslash G_v}\int_{Z_v}
		a_{i,v}(zg)\pi_v(zg)\,d^\times z\,d\dot g\\
		&=\int_{G_v}a_{i,v}(g)\pi_v(g)\,dg\\
		&=\pi_v^G(a_{i,v}).
	\end{aligned}
	\]
	Thus $\pi_v(h_{1,v})=T_v$ and $\pi_v(h_{2,v})=P_v$.
	Setting
\[
f_{0,v}=h_{1,v}*h_{2,v}^*,
\]
and using the unitarity of $\pi_v$, we find
\[
\begin{aligned}
	\pi_v(f_{0,v})
	=
	\pi_v(h_{1,v})\pi_v(h_{2,v})^*=
	T_vP_v=
	T_v.
\end{aligned}
\]
This proves the Lemma.
\end{proof}

\begin{proof}[Proof of Lemma~\ref{lem:local-nonvanishing} for
	$v\in S\setminus\{q,\ell\}$] 
	Fix $\rho$ in the critical strip. Since $\pi_v$ is unitary,
	$\overline{W_{w_2}}$ ranges over the Whittaker model of
	$\widetilde\pi_v$ for $\overline{\psi}_{N,v}$, while
	$g\mapsto\chi_v(\det g)W_{w_1}(g)$ ranges over that of
	$\pi_v\otimes\chi_v$ for $\psi_{N,v}$.
	
	By the local Rankin--Selberg theory
\cite[Theorem~2.7(ii)]{JPSS} at finite places
and \cite[Theorem~2.7(ii)]{Jac} at the
archimedean place, the entire functions
\[
\frac{\Psi_v(s;w_1,w_2,\Phi_v)}
{L_v(s,(\pi_v\otimes\chi_v)\times\widetilde\pi_v)}
\]
have no common zero as the local data vary.
At the archimedean place, one may restrict
to $K_\infty$-finite vectors and Schwartz
functions of the form $P(\vec{w})e^{-\pi\|\vec{w}\|^2}$.
Consequently, there exist smooth vectors
$w_1,w_2\in\pi_v$ and a Schwartz function
$\Phi_v$, satisfying the above restrictions
when $v=\infty$, such that
\begin{equation}
	\label{eq:local-rs-nonvanishing}
	\left.
	\frac{\Psi_v(s;w_1,w_2,\Phi_v)}
	{L_v(s,(\pi_v\otimes\chi_v)\times\widetilde\pi_v)}
	\right|_{s=\rho}
	\neq 0.
\end{equation}

	Finally, choose the orthonormal basis
$\mathscr B_v$ in \eqref{eq:local-period}
to contain $w_2$ and take $f_{0,v}=h_{1,v}*h_{2,v}^*$ in Lemma \ref{lem:local-unconstrained}. Since
\[
\pi_v(f_{0,v})w
=
\langle w,w_2\rangle w_1,
\]
all the summands in \eqref{eq:local-period}
vanish except the one corresponding to
$w=w_2$. Hence
\[
Z_v(s;f_{0,v},\Phi_v)
=
\Psi_v(s;w_1,w_2,\Phi_v).
\]
By \eqref{eq:normalized-local-period}
and \eqref{eq:local-rs-nonvanishing}, we conclude
that $B_v(s;f_{0,v},\Phi_v)$ is holomorphic at $\rho$ and
\[
B_v(\rho;f_{0,v},\Phi_v)\neq 0,
\]
as required.

After rescaling $w_2$, we may assume that
$\|w_2\|=1$.	
	Here the quotient is evaluated by holomorphic continuation.
	 Apply
	Lemma~\ref{lem:local-unconstrained} and put
	$f_{0,v}=h_{1,v}*h_{2,v}^*$. In \eqref{eq:local-period} choose
	an orthonormal basis containing $w_2$. By
	\eqref{eq:local-rank-one-factorization} only the term indexed by
	$w_2$ survives, giving
	\[
	Z_v(s;f_{0,v},\Phi_v)=\Psi_v(s;w_1,w_2,\Phi_v).
	\]
	Thus $B_v(s;f_{0,v},\Phi_v)$ is holomorphic at $\rho$ and
	$B_v(\rho;f_{0,v},\Phi_v)\ne 0$, as required.
\end{proof}

\subsection{The ramified twisting prime}
\label{subsec:local-nonvanishing-q}

We prove Lemma~\ref{lem:local-nonvanishing} at $q$, where
$\pi_q$ is unramified and $\chi_q$ is ramified.
Unlike the places considered in the preceding subsection,
the admissibility conditions in
\hyperref[subsec:choice of test functions]
{Subsection~\ref*{subsec:choice of test functions}}
require $f_q$ to be right $K_q$-invariant.
Indeed, let $v_0=w_q^0$
be the unit spherical vector, with $W_{v_0}(I_m)=1$, and let
$e_q$ be the spherical idempotent at $q$ with central character
$\omega_q^{-1}$. For $g\in G(\mathbb Q_q)$, write
$(L_g e_q)(x)=e_q(g^{-1}x)$. Since $\pi_q(e_q)$ is the orthogonal
projection onto $\mathbb C v_0$, by definition we have
\[
\pi_q(L_g e_q)w=\langle w,v_0\rangle\,\pi_q(g)v_0.
\]
Thus, for any finite sum $v=\sum_j a_j\pi_q(g_j)v_0$, the function
$f_{0,q}=\sum_j a_j L_{g_j}e_q$ satisfies
\[
f_{0,q}=f_{0,q}*e_q^*,
\qquad
Z_q(s;f_{0,q},\Phi_q)=\Psi_q(s;v,v_0,\Phi_q).
\]
The second identity follows from \eqref{eq:local-period} by
choosing an orthonormal basis containing $v_0$.
We shall construct $f_{0,q}$ as a finite linear
combination of such left translates.

One can now use the test-vector theorem of Kim
\cite[Theorem~2.1.1]{KimRS}, also stated in
\cite[Theorem~3.9]{HumphriesGJ}, for the pair
$(\pi_q\otimes\chi_q,\widetilde\pi_q)$.
For completeness, we give a direct construction
by successive column averages.

We fix some notations.
For $d\geq 1$ put $K_q(d)=I_m+q^d M_m(\mathbb Z_q)$.
For $1\leq r\leq m$, identify $\GL_r(\mathbb Q_q)$ with the
upper-left block subgroup of $G(\mathbb Q_q)$, and write
$P_r^0$ and $N_r$ for its mirabolic and upper unitriangular
subgroups, respectively. Thus $P_m^0=P^0(\mathbb Q_q)$ and
$N_m=N(\mathbb Q_q)$. Write $\vec e_r$ for the row vector of dimension $r$, so that $\vec e_m=\vec e$. We use
\[
\psi_{N,q}(n)=\psi_q\Bigl(\sum_{i=1}^{m-1}n_{i,i+1}\Bigr),
\]
where $\psi_q$ is a standard additive character on $\mathbb Q_q$ has conductor $\mathbb Z_q$.

\begin{lemma}[Mirabolic support]
	\label{lem:q-mirabolic-support}
	Let $\tau$ be a smooth generic representation of $G(\mathbb Q_q)$
	with a fixed Whittaker functional for $\psi_{N,q}$.
	Let $c\geq 1$ be an integer and let $v_1\in\tau$ satisfy
	$W_{v_1}(I_m)=1$. For each $1\leq r\leq m$ there is a vector
	$v_r$ in the span of the translates of $v_1$ such that
	$W_{v_r}(I_m)=1$ and
	\[
	\operatorname{supp}\bigl(W_{v_r}|_{P_r^0}\bigr)
	\subseteq N_r(P_r^0\cap K_q(c)).
	\]
	More precisely, if $p\in P_r^0$ and $W_{v_r}(p)\ne 0$, then
	\[
	p=nk,\qquad n\in N_r,\quad k\in P_r^0\cap K_q(c),
	\qquad W_{v_r}(p)=\psi_{N,q}(n).
	\]
\end{lemma}

\begin{proof}
	We prove this by induction.
	We use Fourier inversion along the successive column subgroups,
	as in the theory of Kirillov models \cite{GK}.
	For $r=1$ the assertion follows from $P_1^0=N_1=\{I_m\}$.
	Suppose that $v_{r-1}$ has been constructed. By smoothness,
	choose $b_r\geq c$ such that $K_q(b_r)$ fixes $v_{r-1}$.
	For a column $\vec{z}^{\,\mathsf t}=(z_1,\ldots,z_{r-1})^{\mathsf t}$ put
	\[
	u_r(\vec{z}^{\,\mathsf t})=I_m+\sum_{i=1}^{r-1}z_i E_{i,r},
	\]
	where $E_{i,r}$ is the $(i,r)$ matrix unit. Define
	\begin{equation}\label{eq:q-column-average}
		v_r=\int_{q^{-b_r}\mathbb Z_q^{r-1}}
		\overline{\psi_q(z_{r-1})}\,
		\tau(u_r(\vec{z}^{\,\mathsf t}))v_{r-1}\,d\vec{z}^{\,\mathsf t},
	\end{equation}
	with probability Haar measure on $q^{-b_r}\mathbb Z_q^{r-1}$.
Since $u_r$ is abelian 	and $v_{r-1}$ is fixed by $K_q(b_r)$,
the integral in \eqref{eq:q-column-average}
reduces to a finite sum over
\[
\left(
q^{-b_r}\mathbb Z_q/q^{b_r}\mathbb Z_q
\right)^{r-1}.
\]
In particular, each $v_r$ is a finite linear
combination of translates of $v_0$.
	
	Write $p=\left(\begin{smallmatrix}g&\vec{y}^{\,\mathsf t}\\0&1\end{smallmatrix}\right)
	\in P_r^0$, where $g\in\GL_{r-1}(\mathbb Q_q)$.
	The identity $p u_r(\vec{z}^{\,\mathsf t})=u_r(g\vec{z}^{\,\mathsf t})p$ and Whittaker equivariance give
	\[
	\begin{aligned}
		W_{v_r}(p)
		&= W_{v_{r-1}}(p)
		\int_{q^{-b_r}\mathbb Z_q^{r-1}}
		\psi_q\bigl((\vec e_{r-1}g-\vec e_{r-1})\vec{z}^{\,\mathsf t}\bigr)\,d\vec{z}^{\,\mathsf t}\\
		&= W_{v_{r-1}}(p)\,
		\mathbf 1_{\{\vec e_{r-1}g-\vec e_{r-1}
			\in q^{b_r}\mathbb Z_q^{r-1}\}},
	\end{aligned}
	\]
	by character orthogonality. In particular, $W_{v_r}(I_m)=1$.
	
	If $W_{v_r}(p)\ne 0$, then
$
	\vec e_{r-1}g
	\equiv\vec e_{r-1}\pmod{q^{b_r}}.
$.
Let $k_1$ be the matrix 
	\[
	k_1\in I_{r-1}+q^{b_r}M_{r-1}(\mathbb Z_q)
	\]
	whose last row is $\vec e_{r-1}g$.
	Then $k_1\equiv I_{r-1}\pmod{q^{b_r}}$ and
	$p'=gk_1^{-1}\in P_{r-1}^0$. 
Since $\operatorname{diag}(k_1,I_{m-r+1})$
belongs to $K_q(b_r)$, it fixes $v_{r-1}$.
Simple computation gives
\[
p=\begin{pmatrix}
	g&\vec{y}^{\,\mathsf t}\\
	0&1
\end{pmatrix}=
\begin{pmatrix}
	I_{r-1}&\vec{y}^{\,\mathsf t}\\
	0&1
\end{pmatrix}
\begin{pmatrix}
	p'&0\\
	0&1
\end{pmatrix}
\begin{pmatrix}
	k_1&0\\
	0&1
\end{pmatrix},
\]
hence we can obtain
\[
W_{v_r}(p)
=
W_{v_{r-1}}(p)
=
\psi_q(y_{r-1})W_{v_{r-1}}(p').
\]	

By the induction hypothesis, we may write
\[
p'=n'k',
\qquad
n'\in N_{r-1},\quad
k'\in P_{r-1}^0\cap K_q(c),
\]
such that $W_{v_{r-1}}(p')=\psi_{N,q}(n').$ Therefore $p=nk,$
where
\[
n=
\begin{pmatrix}
	I_{r-1}&\vec{y}^{\,\mathsf t}\\
	0&1
\end{pmatrix}
\begin{pmatrix}
	n'&0\\
	0&1
\end{pmatrix}
\in N_r,\qquad
k=
\begin{pmatrix}
	k'k_1&0\\
	0&1
\end{pmatrix}
\in P_r^0\cap K_q(c).
\]
Moreover,
\[
W_{v_r}(p)
=
\psi_q(y_{r-1})\psi_{N,q}(n')
=
\psi_{N,q}(n).
\]
This completes the induction.
\end{proof}

\begin{proof}[Proof of Lemma~\ref{lem:local-nonvanishing} at $q$]
	Apply Lemma~\ref{lem:q-mirabolic-support} with $\tau=\pi_q$,
	$v_1=v_0$ and $c=a(\chi_q)$. Take $v=v_m$ in the construction
	of $f_{0,q}$ above. 
Choose $b\geq c$ sufficiently large such that
$v_m$ is fixed by $K_q(b)$, and take
\[
\Phi_q
=
\mathbf 1_{\vec e+q^b\mathbb Z_q^m}.
\]
For every $g\in G_q$ such that
$\Phi_q(\vec e g)\neq 0$, we have
$
\vec e g\equiv\vec e\pmod{q^b}.
$
As above, choose $k_b\in K_q(b)$ whose last row
is $\vec e g$, then
\[
g=pk_b,
\qquad p\in P_m^0.
\]
Since $v_m$ is fixed by $K_q(b)$, we have $W_{v_m}(g)=W_{v_m}(p).$

If $W_{v_m}(g)=W_{v_m}(p)$ is nonzero, the lemma gives $p=nk'$ with
$k'\in P_m^0\cap K_q(c)$. Consequently
\[
g=nk,\qquad n\in N(\mathbb Q_q),\qquad k=k'k_b\in K_q(c),
\qquad W_{v_m}(g)=W_{v_0}(g)=\psi_{N,q}(n),
\]
where the equality for $v_0$ follows from its $K_q$-invariance.
Since $\det g=\det k\in 1+q^c\mathbb Z_q$, the factor
$\chi_q(\det g)|\det g|_q^s$ is also one.
It follows that
\[
W_{v_m}(g)\overline{W_{v_0}(g)}=1.
\]
Furthermore, since $\det g=\det k\in 1+q^c\mathbb Z_q$ and $c=a(\chi_q)$,
we have
\[
\chi_q(\det g)|\det g|_q^s=1.
\]
Note that in this case $\Phi_q(\vec e g)=1$, thus the integrand in \eqref{eq:local-rs-integral}
is identically one wherever it is nonzero, and its
support in $N(\mathbb Q_q)\backslash G(\mathbb Q_q)$
is contained in
\[
N(\mathbb Q_q)\backslash N(\mathbb Q_q)K_q(c).
\]
The integrand is therefore the characteristic function of a set
$\Omega\subset N(\mathbb Q_q)\backslash G(\mathbb Q_q)$ independent
of $s$. It follows that
\[
N(\mathbb Q_q)\backslash N(\mathbb Q_q)K_q(b)
\ \subseteq\ \Omega\ \subseteq\
N(\mathbb Q_q)\backslash N(\mathbb Q_q)K_q(c).
\]
Since the quotient map is continuous and open, we have
	$0<\operatorname{vol}(\Omega)<\infty$.
	
	Finally, if $\mu_1,\ldots,\mu_m$ are the unramified characters
	in the local parameter of $\pi_q$, then
	\[
	L_q(s,(\pi_q\otimes\chi_q)\times\widetilde\pi_q)
	=\prod_{i,j=1}^m L_q(s,\chi_q\mu_i\mu_j^{-1})=1,
	\]
	since each $\chi_q\mu_i\mu_j^{-1}$ is ramified.
	By \eqref{eq:normalized-local-period} we obtain
	\[
	B_q(s;f_{0,q},\Phi_q)=Z_q(s;f_{0,q},\Phi_q)
	=\operatorname{vol}(\Omega)>0
	\qquad(s\in\mathbb C).
	\]
	This proves the assertion at $q$ for every $\rho$ in the critical strip.
\end{proof}

\subsection{The auxiliary prime}
\label{subsec:local-nonvanishing-ell}

We now prove Lemma~\ref{lem:local-nonvanishing} at the auxiliary
prime $\ell$. Both $\pi_\ell$ and $\chi_\ell$ are unramified,
but the choice of local data is subject to the support conditions
in Subsection~\ref{subsec:choice of test functions}. We shall
show that imposing these conditions does not introduce a common
zero of the normalized local periods in $\Re(s)>0$.

For brevity, put
\[
K=K_\ell,\qquad K_1=K_\ell(1),\qquad
H=K/K_1\simeq\GL_m(\mathbb F_\ell).
\]
We give $Z_\ell\cap K$ and $K$ volume one,
compatibly with the quotient Haar measure on
$Z_\ell\backslash G_\ell$ fixed in
Subsection~\ref{subsec:choice of test functions}.
For $a\in C_c^\infty(G_\ell)$, put
\[
a^Z(g)=
\int_{Z_\ell}a(zg)\omega_\ell(z)\,d^\times z.
\]
As in the proof of Lemma~\ref{lem:local-unconstrained},
we have $a^Z\in C_c^\infty(Z_\ell\backslash G_\ell,
\omega_\ell^{-1})$ and
\[
\pi_\ell(a^Z)=\pi_\ell^G(a).
\]

For $\Phi\in\mathcal S(\mathbb Q_\ell^m)$,
recall that by
\eqref{eq:normalized-local-period}
\[
B_s(a,\Phi)
=
B_\ell(s;a^Z,\Phi)
=
\frac{Z_\ell(s;a^Z,\Phi)}
{L_\ell(s,(\pi_\ell\otimes\chi_\ell)
	\times\widetilde\pi_\ell)}.
\]
More explicitly, by \eqref{eq:local-period},
\[
\begin{aligned}
	B_s(a,\Phi)
	={}&
	\frac{1}
	{L_\ell(s,(\pi_\ell\otimes\chi_\ell)
		\times\widetilde\pi_\ell)}\times
	\int_{N(\mathbb Q_\ell)\backslash G(\mathbb Q_\ell)}
	\sum_{w\in\mathscr B_\ell}
	W_{\pi_\ell^G(a)w}(g)\overline{W_w(g)}
	\Phi(\vec e g)\chi_\ell(\det g)
	|\det g|_\ell^s\,dg,
\end{aligned}
\]
where $\mathscr B_\ell$ is chosen as in
\eqref{eq:local-period}.
The integral representation holds initially for
$\Re(s)$ sufficiently large, and $B_s(a,\Phi)$
extends to an entire function of $s$.
In particular, since $(\mathbf 1_K)^Z=e_\ell$, the standard
unramified Rankin--Selberg calculation gives
\begin{equation}\label{eq:ell-spherical-period}
	B_s(\mathbf 1_K,\Phi_0)=1,
	\qquad \Phi_0=\mathbf 1_{\mathbb Z_\ell^m}.
\end{equation}

For a partition $\lambda=(d_1,\ldots,d_k)$ of $m$, choose
a regular semisimple conjugacy class $C_\lambda$ in $\GL_m(\mathbb F_\ell)$ with
nonzero trace and with characteristic polynomial having
distinct monic irreducible factors of degrees $d_1,\ldots,d_k$.
Such a class exists for all sufficiently large $\ell$.
Indeed, there are sufficiently many distinct irreducible polynomials
of each required degree over $\mathbb F_\ell$. Starting with
a matrix having the resulting squarefree characteristic polynomial,
we may add a scalar matrix to ensure invertibility and nonzero
trace, without changing the factor degrees. This excludes at
most $m+1$ scalars when $\ell>m+1$.

Write $\widetilde C_\lambda$ for the inverse image of $C_\lambda$
in $K$, and put
\[
a_\lambda
=\frac{\mathbf 1_{\widetilde C_\lambda}}
{\operatorname{vol}(\widetilde C_\lambda)}.
\]
Define a function on $K\times\mathbb Z_\ell^m$, extended by
zero outside this set, by
\begin{equation}\label{eq:ell-cyclic-test}
	\Psi_\lambda(y,\vec{w})
	=a_\lambda(y)\,
	\mathbf 1_{\{\overline{\vec{w}}\text{ is cyclic for }\bar y\}}.
\end{equation}
Thus, taking one representative $y$ of each coset in
$\widetilde C_\lambda/K_1$, we have the finite decomposition
\begin{equation}\label{eq:ell-coset-decomposition}
	\Psi_\lambda=\sum_y a_y\otimes\Phi_y,
	\qquad
	a_y=\frac{\mathbf 1_{yK_1}}
	{\operatorname{vol}(\widetilde C_\lambda)},
	\qquad
	\Phi_y(\vec{w})=\mathbf 1_{\{\vec{w}\in\mathbb Z_\ell^m,                    \overline{\vec{w}}\text{ is cyclic for }\bar y\}}.
\end{equation}
Thus, for each $y$, the choice
$f_\ell^\circ=a_y$, $f_\ell=a_y^Z$ and
$\Phi_\ell=\Phi_y$ satisfies the local support
conditions at $\ell$ imposed in
Subsection~\ref{subsec:choice of test functions}.

\begin{lemma}[The cyclic-row restriction]
	\label{lem:ell-cyclic-sieve}
	Put $T=\chi_\ell(\ell)\ell^{-s}$. Then
	\begin{equation}\label{eq:sieve}
		B_s(\Psi_\lambda)
		=\prod_{i=1}^k(1-T^{d_i})\,B_s(a_\lambda,\Phi_0).
	\end{equation}
\end{lemma}

\begin{proof}
	For $d\in G_\ell$, let
	\[
	a^d(y)=a(d^{-1}yd),\qquad
	\Phi^d(\vec{w})=\Phi(\vec{w}d).
	\]
	Since Haar measure on $G_\ell$ is invariant under conjugation,
	\[
	(a^d)^Z=(a^Z)^d,
	\qquad
	\pi_\ell^G(a^d)=\pi_\ell(d)\pi_\ell^G(a)\pi_\ell(d)^{-1}.
	\]
	In the integral defining $Z_\ell(s;a^Z,\Phi)$ in
	\eqref{eq:local-period}, make the substitution $g=xd$.
	The quotient Haar measure on
	$N(\mathbb Q_\ell)\backslash G(\mathbb Q_\ell)$ is right-invariant.
	Also, for any smooth vector $u$,
	$W_u(xd)=W_{\pi_\ell(d)u}(x)$.
	Since $\pi_\ell(d)$ is unitary, an orthonormal basis
	$\mathscr B_\ell$ may be replaced by
	$\pi_\ell(d)\mathscr B_\ell$. More explicitly,
	\[
	\begin{aligned}
		Z_\ell(s;a^Z,\Phi)
		={}&\chi_\ell(\det d)|\det d|_\ell^s
		\int_{N(\mathbb Q_\ell)\backslash G(\mathbb Q_\ell)}
		\sum_{u\in\pi_\ell(d)\mathscr B_\ell}
		W_{\pi_\ell^G(a^d)u}(x)\overline{W_u(x)}
		\\
		&\hspace{35mm}\times
		\Phi(\vec e xd)\chi_\ell(\det x)|\det x|_\ell^s\,dx.
	\end{aligned}
	\]
	Dividing by the local $L$-factor gives
	\begin{equation}\label{eq:cov}
		B_s(a,\Phi)
		=\chi_\ell(\det d)|\det d|_\ell^s
		B_s(a^d,\Phi^d).
	\end{equation}
	The calculation is valid first for $\Re(s)$ sufficiently
	large, and the identity extends to all $s$ by holomorphic
	continuation.
	
	Label the distinct irreducible factors of the characteristic
	polynomial associated with $C_\lambda$ by $P_1,\ldots,P_k$,
	where $\deg P_i=d_i$.
	For each $\bar y\in C_\lambda$, its column space decomposes as
	\[
	\mathbb F_\ell^m=\bigoplus_{i=1}^k U_i(\bar y),
	\qquad U_i(\bar y)=\ker P_i(\bar y).
	\]
	These are simple $\mathbb F_\ell[\bar y]$-modules.
	A row vector $\overline{\vec{w}}$, regarded as a linear functional on the column
	space by matrix multiplication, is cyclic for $\bar y$ if and only if its restriction
	to each $U_i(\bar y)$ is nonzero. Indeed, the dual modules
	are again simple and have pairwise coprime minimal polynomials,
	so the module generated by $\overline{\vec{w}}$ is precisely the sum of
	the dual summands on which $\overline{\vec{w}}$ is nonzero.
	
	For $I\subseteq\{1,\ldots,k\}$, put
	\[
	U_I(\bar y)=\bigoplus_{i\in I}U_i(\bar y),
	\qquad r=r_I=\sum_{i\in I}d_i.
	\]
	By inclusion--exclusion it suffices to compute
	$B_s(\Psi_{\lambda,I})$, where
	\[
	\Psi_{\lambda,I}(y,\vec{w})
	=a_\lambda(y)\,
	\mathbf 1_{\{\vec{w}\in\mathbb Z_\ell^m,                     \overline{\vec{w}}|_{U_I(\bar y)}=0\}}.
	\]
	We claim that
	\begin{equation}\label{eq:ell-subset-period}
		B_s(\Psi_{\lambda,I})=T^r B_s(a_\lambda,\Phi_0).
	\end{equation}
	
Now we fix $I$.
Let $\operatorname{Gr}_r(\mathbb F_\ell^m)$
denote the Grassmannian, consisting of $r$-dimensional
subspaces of $\mathbb F_\ell^m$.
For each $U\in\operatorname{Gr}_r(\mathbb F_\ell^m)$, define
\[
C_{\lambda,I,U}
=
\{\bar y\in C_\lambda:U_I(\bar y)=U\}.
\]
Since $\dim U_I(\bar y)=r$ for every
$\bar y\in C_\lambda$, we have the disjoint
decomposition
\[
C_\lambda
=
\bigsqcup_{U\in\operatorname{Gr}_r(\mathbb F_\ell^m)} C_{\lambda,I,U}.
\]
Let $\widetilde C_{\lambda,I,U}$ be the inverse
image of $C_{\lambda,I,U}$ under the reduction map
$K\longrightarrow H$, and define
\[
a_U(y)
=
a_\lambda(y)
\mathbf 1_{\widetilde C_{\lambda,I,U}}(y),
\qquad
\Phi_U(\vec{w})
=
\mathbf 1_{\{\vec{w}\in\mathbb Z_\ell^m,\,
	\overline{\vec{w}}|_U=0\}}.
\]
In particular,
\[
a_\lambda=\sum_{U\in\operatorname{Gr}_r(\mathbb F_\ell^m)}a_U.
\]
For every $y\in\widetilde C_\lambda$, there is a
unique $U\in\operatorname{Gr}_r(\mathbb F_\ell^m)$ such that $a_U(y)\ne0$,
namely $U=U_I(\bar y)$. Consequently,
\[
\Psi_{\lambda,I}(y,\vec{w})
=
\sum_{U\in\operatorname{Gr}_r(\mathbb F_\ell^m)}a_U(y)\Phi_U(\vec{w}).
\]
Thus, by linearity,
\[
B_s(\Psi_{\lambda,I})
=
\sum_{U\in\operatorname{Gr}_r(\mathbb F_\ell^m)}B_s(a_U,\Phi_U).
\]

We next show that all the summands on the
right-hand side are equal.
For $k\in K$, we have
\[
U_I(\bar k\bar y\bar k^{-1})
=
\bar k U_I(\bar y),
\]
due to the fact
\[
P_i(\bar k\bar y\bar k^{-1})
=
\bar k P_i(\bar y)\bar k^{-1}.
\]
It follows that
\[
a_U^k=a_{\bar kU},
\qquad
\Phi_U^k=\Phi_{\bar kU}.
\]
Since $\chi_\ell$ is unramified and
$\det k\in\mathbb Z_\ell^\times$,
formula~\eqref{eq:cov} gives
\[
B_s(a_U,\Phi_U)
=
B_s(a_{\bar kU},\Phi_{\bar kU}).
\]
Moreover, the reduction map
\[
K\longrightarrow\GL_m(\mathbb F_\ell)
\]
is surjective, and $\GL_m(\mathbb F_\ell)$
acts transitively on $\operatorname{Gr}_r(\mathbb F_\ell^m)$.
Hence, writing $n_r=|\operatorname{Gr}_r(\mathbb F_\ell^m)|$, we obtain
\[
B_s(\Psi_{\lambda,I})
=
n_r B_s(a_U,\Phi_U)
\]
for any fixed $U\in\operatorname{Gr}_r(\mathbb F_\ell^m)$.

Our next strategy is to use the covariance identity to
replace $\Phi_U$ by the standard Schwartz function
$\Phi_0$, and then show that the conjugation average
of the resulting test function over $K$ is a scalar
multiple of $a_\lambda$.
Assume first that $0<r<m$, and take
\[
U=\mathbb F_\ell^r\oplus\{0\}
\subseteq\mathbb F_\ell^m.
\]
Set
\[
d=\operatorname{diag}(\ell I_r,I_{m-r}),
\]
then writing a row vector as $\vec{w}=(\vec{w}_1,\vec{w}_2)$, with
$\vec{w}_1\in\mathbb Q_\ell^r$ and
$\vec{w}_2\in\mathbb Q_\ell^{m-r}$, we have
\[
\Phi_U(\vec{w})
=
\mathbf 1_{\ell\mathbb Z_\ell^r
	\times\mathbb Z_\ell^{m-r}}(\vec{w}).
\]
Therefore
\[
\Phi_U^d(\vec{w})
=
\Phi_U(\vec{w}d)
=
\Phi_U(\ell \vec{w}_1,\vec{w}_2)
=
\Phi_0(\vec{w}).
\]
Applying~\eqref{eq:cov}, we obtain
\[
B_s(a_U,\Phi_U)
=
T^r B_s(a_U^d,\Phi_0).
\]

It remains to determine the contribution of $a_U^d$.
Since   $U_I(\bar y)=U$, every matrix in the
support of $a_U$ has the form
\[
y=
\begin{pmatrix}
	A&B\\
	\ell C&D
\end{pmatrix}
\in K,
\]
where the characteristic polynomials of $\bar A$
and $\bar D$ are respectively
\[
P_I=\prod_{i\in I}P_i,
\qquad
P_{I^c}=\prod_{i\notin I}P_i.
\]
Conversely, since $P_I$ and $P_{I^c}$ are
coprime and their product is squarefree,
every matrix satisfying these conditions belongs
to the support of $a_U$. So we have
\[
\operatorname{supp}(a_U)
=
\left\{
\begin{pmatrix}
	A&B\\
	\ell C&D
\end{pmatrix}\in K:
\begin{array}{l}
	\operatorname{charpoly}(\bar A)=P_I,\\
	\operatorname{charpoly}(\bar D)=P_{I^c}
\end{array}
\right\}.
\]
Conjugation by $d=\operatorname{diag}(\ell I_r,I_{m-r})$
therefore gives
\[
\operatorname{supp}(a_U^d)
=
\left\{
\begin{pmatrix}
	A&\ell B\\
	C&D
\end{pmatrix}\in K:
\begin{array}{l}
	\operatorname{charpoly}(\bar A)=P_I,\\
	\operatorname{charpoly}(\bar D)=P_{I^c}
\end{array}
\right\}.
\]
In particular, membership in $\operatorname{supp}(a_U^d)$
depends only on the reduction of $y$ modulo $\ell$.
Moreover, by the definition of $a_U$, the function
$a_U^d$ takes the constant value
$\operatorname{vol}(\widetilde C_\lambda)^{-1}$
on its support and vanishes elsewhere.
Since $\overline{yk_1}=\bar y$ for every $k_1\in K_1$,
we have
\[
a_U^d(yk_1)=a_U^d(y),
\qquad y\in K,\quad k_1\in K_1.
\]
Thus $a_U^d$ descends to a function on $H=K/K_1$.
Furthermore, for every $y\in\operatorname{supp}(a_U^d)$,
the characteristic polynomial of $\bar y$ is
\[
P_I P_{I^c}=\prod_{i=1}^k P_i.
\]
Since this polynomial is squarefree, we have
$\bar y\in C_\lambda$, and hence
\[
\operatorname{supp}(a_U^d)
\subseteq\widetilde C_\lambda.
\]

Consider the conjugation average
\[
\mathcal A_K(a_U^d)(y)
=
\int_K(a_U^d)^k(y)\,dk,
\]
where $K$ is given probability Haar measure.
Since $a_U^d$ factors through $H$,
its conjugation average is a class function on $H$
supported on the single conjugacy class $C_\lambda$.
It follows that
\[
\mathcal A_K(a_U^d)=c_Ua_\lambda
\]
for some constant $c_U$.

To determine this constant, recall that Haar
measure on $G_\ell$ is invariant under conjugation.
Moreover, the functions $a_U$ are conjugate
under $K$ and satisfy
\[
\sum_{U\in\operatorname{Gr}_r(\mathbb F_\ell^m)}a_U=a_\lambda,
\qquad
\int_{G_\ell}a_\lambda(y)\,dy=1.
\]
Hence
\[
\int_{G_\ell}a_U(y)\,dy=\frac{1}{n_r}.
\]
By conjugation invariance and Fubini's theorem,
\[
\begin{aligned}
	c_U
	=
	\int_{G_\ell}\mathcal A_K(a_U^d)(y)\,dy=
	\int_{G_\ell}a_U^d(y)\,dy=
	\int_{G_\ell}a_U(y)\,dy
	=\frac{1}{n_r}.
\end{aligned}
\]
Therefore
\[
\mathcal A_K(a_U^d)=\frac{1}{n_r}a_\lambda.
\]

Since $\Phi_0^k=\Phi_0$ for every $k\in K$,
formula~\eqref{eq:cov} also gives
\[
\begin{aligned}
	B_s(a_U^d,\Phi_0)
	=
	B_s(\mathcal A_K(a_U^d),\Phi_0)
	=
	\frac{1}{n_r}B_s(a_\lambda,\Phi_0).
\end{aligned}
\]
Combining the preceding identities, we obtain
\[
\begin{aligned}
	B_s(\Psi_{\lambda,I})
	=
	n_r B_s(a_U,\Phi_U)
	=
	n_r T^r B_s(a_U^d,\Phi_0)
	=
	T^r B_s(a_\lambda,\Phi_0).
\end{aligned}
\]

The case $r=0$ is immediate. For $r=m$, we take
$d=\ell I_m$ in~\eqref{eq:cov}.
This proves~\eqref{eq:ell-subset-period}.
	Finally, inclusion--exclusion gives
	\[
	B_s(\Psi_\lambda)
	=\sum_{I\subseteq\{1,\ldots,k\}}(-1)^{|I|}
	T^{\sum_{i\in I}d_i} B_s(a_\lambda,\Phi_0),
	\]
	which is \eqref{eq:sieve}.
\end{proof}

The remaining step is to recover the spherical projector by
averaging over the different factorization types.
We write $\lambda=(d_1,\ldots,d_k)\vdash m$ if $\lambda$
is a partition of $m$, that is,
\[
d_1\geq\cdots\geq d_k\geq1,
\qquad
\sum_{i=1}^k d_i=m.
\]

\begin{lemma}[The weighted local identity]
	\label{lem:cyclic}
	Let $p_\lambda$ denote the proportion of permutations in
	$S_m$ of cycle type $\lambda$. For $\Re(s)>0$, we have
	\begin{equation}\label{eq:cyclic}
		\sum_{\lambda=(d_1,\ldots,d_k)\vdash m}
		\frac{p_\lambda B_s(\Psi_\lambda)}
		{\prod_{i=1}^k(1-T^{d_i})}=1.
	\end{equation}
\end{lemma}

\begin{proof}
	By \eqref{eq:sieve} and \eqref{eq:ell-spherical-period},
	it suffices to prove the operator identity
	\begin{equation}\label{eq:projector}
		\sum_{\lambda\vdash m}
		p_\lambda\pi_\ell^G(a_\lambda)
		=
		\pi_\ell^G(\mathbf 1_K).
	\end{equation}
	Since all the test functions in \eqref{eq:projector}
	are bi-$K_1$-invariant, the corresponding operators
	preserve the finite-dimensional space
	$V=\pi_\ell^{K_1}$ and vanish on $V^\perp$.
	On $V$, the operator $\pi_\ell^G(a_\lambda)$ is the
	normalized class average over $C_\lambda$, namely,
	\[
	\pi_\ell^G(a_\lambda)v
	=
	\frac{1}{|C_\lambda|}
	\sum_{\bar y\in C_\lambda}\pi_\ell(y)v,
	\qquad v\in V,
	\]
	where $y\in K$ is any lift of $\bar y\in H$, whereas
	$\pi_\ell^G(\mathbf 1_K)$ is the orthogonal projection
	onto $V^H$.

Since $\pi_\ell$ is spherical and generic, it is an
irreducible unramified principal series of $G_\ell$;
see \cite[Proposition~7.1]{AS}.
By Iwasawa decomposition, restriction to $K$ gives
an isomorphism of $H$-representations
\[
V=\pi_\ell^{K_1}
\simeq
\operatorname{Ind}_{B(\mathbb F_\ell)}^H\mathbf 1,
\]
where $B(\mathbb F_\ell)$ denotes the upper triangular
Borel subgroup of $H$.
By \cite[Theorem~15.8]{DM}, the irreducible constituents
of this induced representation can be parametrized by
the irreducible characters of its Weyl group
$W\simeq S_m$.
For $\vartheta\in\operatorname{Irr}(S_m)$, denote
the corresponding unipotent character of $H$
by $\eta_\vartheta$.

Let $c_\lambda\in C_\lambda$ and let $w_\lambda\in S_m$
be a permutation of cycle type $\lambda$.
We claim that
\[
\eta_\vartheta(c_\lambda)
=
\vartheta(w_\lambda).
\]
Indeed, writing $T_w$ for a rational maximal torus
of type $w\in W$, we have, by
\cite[pp.~150--151, Theorem~15.8]{DM},
\[
\eta_\vartheta
=
\frac{1}{|W|}
\sum_{w\in W}
\vartheta(w)R_{T_w}^H(\mathbf 1),
\]
where $R_{T_w}^H(\mathbf 1)$ denotes the corresponding
Deligne--Lusztig character.
Since $c_\lambda$ is regular semisimple with
centralizer a rational maximal torus of type
$w_\lambda$, the Deligne--Lusztig character formula
\cite[Theorem~12.2]{DM} gives
\[
R_{T_w}^H(\mathbf 1)(c_\lambda)
=
\begin{cases}
	|C_W(w_\lambda)|,
	&\text{if }w\text{ is conjugate to }w_\lambda,\\
	0,&\text{otherwise}.
\end{cases}
\]
Here $C_W(w_\lambda)$ denotes the centralizer of
$w_\lambda$ in $W$. The claimed identity follows.

Consequently,
\[
\begin{aligned}
	\sum_{\lambda\vdash m}
	p_\lambda\eta_\vartheta(c_\lambda)
	=
	\sum_{\lambda\vdash m}
	p_\lambda\vartheta(w_\lambda)=
	\frac{1}{|S_m|}
	\sum_{w\in S_m}\vartheta(w)=
	\langle\vartheta,\mathbf 1\rangle_{S_m}.
\end{aligned}
\]
Since $\pi_\ell^G(a_\lambda)$ is the normalized
class average over $C_\lambda$, Schur's lemma
implies that it acts on the irreducible constituent
with character $\eta_\vartheta$ by the scalar
$
\frac{\eta_\vartheta(c_\lambda)}
{\eta_\vartheta(1)}.
$
Hence the operator
\[
\sum_{\lambda\vdash m}
p_\lambda\pi_\ell^G(a_\lambda)
\]
acts on the trivial constituents of $V$ as the
identity and on all other irreducible constituents
as zero. It therefore coincides with the orthogonal
projection onto $V^H$, namely
$\pi_\ell^G(\mathbf 1_K)$.
This proves \eqref{eq:projector}.
\end{proof}

We can now complete the construction of the local data.
Fix $\rho$ with $0<\Re(\rho)<1$.
By \eqref{eq:cyclic}, at least one $B_\rho(\Psi_\lambda)$
is nonzero. By the finite decomposition
\eqref{eq:ell-coset-decomposition}, there is a coset $yK_1$
such that $B_\rho(a_y,\Phi_y)\ne0$. Take
\[
f_{0,\ell}=a_y^Z,\qquad \Phi_\ell=\Phi_y.
\]
These functions satisfy the required support conditions and
$B_\ell(\rho;f_{0,\ell},\Phi_\ell)\ne0$.

It remains to verify the convolution condition in
Subsection~\ref{subsec:choice of test functions}.
Let
\[
e_{\ell,1}
=\left(\frac{\mathbf 1_{K_1}}{\operatorname{vol}(K_1)}\right)^Z.
\]
This is the self-adjoint idempotent modulo the centre associated
with $K_1$ and the unramified central character $\omega_\ell^{-1}$.
Equivalently, on $Z_\ell K_1$ it has value
$\omega_\ell(z)^{-1}/\operatorname{vol}(Z_\ell\backslash Z_\ell K_1)$
at $zk$, with $z\in Z_\ell$ and $k\in K_1$, and it vanishes
elsewhere. Since $a_y$ is right $K_1$-invariant, so is $f_{0,\ell}$.
Using convolution modulo the centre, we obtain
\[
f_{0,\ell}*e_{\ell,1}^*
=f_{0,\ell}*e_{\ell,1}
=\frac{1}{\operatorname{vol}(K_1)}
\int_{K_1}f_{0,\ell}(\,\cdot\, k^{-1})\,dk
=f_{0,\ell}.
\]
We may thus take $h_{1,\ell}=f_{0,\ell}$ and
$h_{2,\ell}=e_{\ell,1}$.
This proves Lemma~\ref{lem:local-nonvanishing} at $\ell$,
including the additional convolution requirement.

Together with Subsections~\ref{subsec:local-unconstrained}
and \ref{subsec:local-nonvanishing-q}, this completes the proof
of Lemma~\ref{lem:local-nonvanishing}. Indeed, we take the
tensor product of the chosen local data over $S$, and the
standard spherical data outside $S$. Expanding the finite
linear combination of left translates at $q$ gives the
convolution factorization required for admissibility.

\section{The spectral side: absolute convergence}\label{sec:spec}

In this section we prove
Lemma~\ref{lem:spectral-expansion-convergence}.
We first use the ramification of $\chi$ at $q$ to express
the trace integral as an integral of the generic Whittaker
projection of the automorphic kernel. The resulting integral
will then be treated by the   Plancherel formula
and the theory of Rankin--Selberg integrals.

Throughout this section, we retain the notation and the admissible
data of Subsection~\ref{subsec:choice of test functions}.
For a fixed $h\in\mathcal H^S$, write $f=f_h$.
By the convolution condition imposed there, $f_S$ is a finite
sum of functions of the form $h_{1,S}*h_{2,S}^*$.
Since $h*e^S=h$ in the spherical Hecke algebra outside $S$,
each such summand gives a factorization
\[
(h_{1,S}\otimes h)*(h_{2,S}\otimes e^S)^*
\]
of the corresponding summand of $f$. In particular, when we
use convolution factorization, we may by linearity write
$f=h_1*h_2^*$, where $h_{1,q}$ is a left translate of $e_q$
and $h_{2,q}=e_q$ by last section. 
The unfolding in the next subsection, however, only requires
the right $K_q$-invariance of $f_q$.

\subsection{Whittaker unfolding at the ramified prime}
\label{sec:rsunfold}\label{sec:unfold-ramified}

Let $K_f$ and $F_s=F_s(\,\cdot\,;\Phi,\chi)$ be as in
\eqref{eq:second-kernel}, and \eqref{eq:second-section-F}
and retain the compact averaging operator $\mathcal B_q$
in \eqref{eq:second-trace-integral}.
The local condition used in this subsection is
\begin{equation}\label{eq:rsunit}
	\chi_q|_{\mathbb Z_q^\times}\neq1.
\end{equation}
Let $\psi=\bigotimes_v\psi_v$ be the standard nontrivial
additive character of $\mathbb Q\backslash\mathbb A$, with
$\psi_\infty(t)=e^{-2\pi it}$ and $\psi_p$ of conductor
$\mathbb Z_p$ at every finite prime. We take the corresponding
self-dual additive Haar measures.
For a unipotent subgroup $U$ defined over $\mathbb Q$, put
$[U]=U(\mathbb Q)\backslash U(\mathbb A)$, with Haar measure
of total volume one.

Our aim is to express the trace integral in terms of
the generic Whittaker coefficient of the automorphic
kernel. For this purpose, we apply the mirabolic Fourier
expansion to the first variable of $K_f$.
For $1\leq j<m$, let $U_j$ denote the unipotent radical
of the standard maximal parabolic subgroup of type
$(j,m-j)$, and put
\[
N^{(j)}=\operatorname{diag}(I_j,N_{m-j}),
\]
where $N_{m-j}$ is the upper triangular maximal
unipotent subgroup of $\GL_{m-j}$. Define
\[
R_j=
\left\{
\begin{pmatrix}
	A&B\\
	0&v
\end{pmatrix}
:
A\in\GL_j,\ 
B\in M_{j\times(m-j)},\
v\in N_{m-j}
\right\}.
\]
In particular, $R_{m-1}=P^0$.
Let $\psi_N$ be the standard generic character of
$N(\mathbb A)$ given by
\[
\psi_N(n)=
\psi\left(\sum_{i=1}^{m-1}n_{i,i+1}\right).
\]
By the mirabolic Fourier expansion
\cite[Proposition~3.1 and the proof of Lemma~3.2]{Yang},
we have
\begin{equation}\label{eq:rs-mirabolic-expansion}
	\begin{aligned}
		K_f(x,y)
		={}&
		\sum_{\delta\in N(\mathbb Q)\backslash P^0(\mathbb Q)}
		\int_{[N]}
		K_f(n\delta x,y)\overline{\psi_N(n)}\,dn\\
		&+
		\sum_{j=1}^{m-1}
		\sum_{\delta\in R_j(\mathbb Q)\backslash P^0(\mathbb Q)}
		\int_{[N^{(j)}]}\int_{[U_j]}
		K_f(uv\delta x,y)
		\overline{\psi_N(v)}\,du\,dv.
	\end{aligned}
\end{equation}
For fixed $y$, the expansion converges absolutely
and locally uniformly in $x$.

Recall from \eqref{eq:second-trace-integral} that
the trace integral is defined by
\[
J(s;f,\Phi)
=
\int_{Z(\mathbb A)P^0(\mathbb Q)\backslash G(\mathbb A)}
\int_{K_q}K_f(xk,xk)F_s(xk)\,dk\,dx.
\]
Since by Section \ref{subsec:choice of test functions} $f_q$ is right $K_q$-invariant,
$K_f$ is right $K_q$-invariant in its second variable.
Consequently,
\[
\int_{K_q}K_f(xk,xk)F_s(xk)\,dk
=
\int_{K_q}K_f(xk,x)F_s(xk)\,dk.
\]
We may therefore apply
\eqref{eq:rs-mirabolic-expansion} to the first
variable of $K_f(xk,x)$.

The first term of \eqref{eq:rs-mirabolic-expansion}
is the generic Whittaker contribution.
The remaining terms arise from the zero frequencies
at the successive stages of the mirabolic Fourier
expansion. Writing
\[
(C_j^{(1)}K_f)(x,y)
=
\int_{[U_j]}K_f(ux,y)\,du
\]
for the constant term in the first variable along
$U_j$, the nongeneric contribution to the compact
average is given by
\[
\begin{aligned}
	&\sum_{j=1}^{m-1}
	\sum_{\delta\in R_j(\mathbb Q)\backslash P^0(\mathbb Q)}
	\int_{[N^{(j)}]}
	\overline{\psi_N(v)}
	\int_{K_q}F_s(xk)
	(C_j^{(1)}K_f)(v\delta xk,x)\,dk\,dv.
\end{aligned}
\]
Here the interchange of the summation and compact
integrations is justified by the locally uniform
absolute convergence of the Fourier expansion \eqref{eq:rs-mirabolic-expansion}. Since $F_s$ is left invariant under $N(\mathbb A)$
and $P^0(\mathbb Q)$, we have
\[
F_s(v\delta xk)=F_s(xk).
\]
Consequently, to eliminate the nongeneric contributions
to the compact average, it suffices to establish
the following vanishing lemma.

\begin{lemma}[Vanishing of the constant terms]
	\label{lem:rs-constant-term}
	Let $L(x,y)$ be a smooth kernel on
	$G(\mathbb A)\times G(\mathbb A)$ which is left
	$G(\mathbb Q)$-invariant in each variable.
	Assume that for some $a\in G(\mathbb Q_q)$,
	$L$ is right $aK_qa^{-1}$-invariant in the first
	variable and right $K_q$-invariant in the second
	variable.
	
	For $1\leq j<m$, put
	\[
	(C_j^{(1)}L)(x,y)
	=
	\int_{[U_j]}L(ux,y)\,du.
	\]
	Then, for all $x,y\in G(\mathbb A)$, we have
	\begin{equation}\label{eq:rs-constant-term-vanishing}
		\int_{K_q}
		F_s(xk)(C_j^{(1)}L)(xk,y)\,dk=0
	\end{equation}
	for $\Re(s)$ sufficiently large.
\end{lemma}

\begin{proof}
	By assumption, $C_j^{(1)}L$ is right
	$aK_qa^{-1}$-invariant in the first variable and
	right $K_q$-invariant in the second variable.
	Moreover, by the right invariance of Haar measure
	on $[U_j]$, the constant term $C_j^{(1)}L$ is
	left $U_j(\mathbb A)$-invariant in the first variable.
	
	Fix $x,y\in G(\mathbb A)$. By the Iwasawa decomposition
	relative to the parabolic subgroup of type $(j,m-j)$,
	write
	\[
	x_q=nbk_0,
	\]
	where $n\in U_j(\mathbb Q_q)$, $b$ belongs to the
	Levi subgroup, and $k_0\in K_q$.
	As before, we identify $\GL_j(\mathbb Q_q)$
	with the upper-left block subgroup of $G(\mathbb Q_q)$.
	For $u\in\GL_j(\mathbb Z_q)$, we have
	\[
	\vec e x_qk_0^{-1}uk_0k=\vec e x_qk,
	\qquad
	\det(x_qk_0^{-1}uk_0k)=\det(x_qk)\det u.
	\]
	Since $|\det u|_q=1$, it follows from
	\eqref{eq:second-section-F} that
	\[
	F_s(xk_0^{-1}uk_0k)
	=
	\chi_q(\det u)F_s(xk).
	\]
	We insert an additional average over
	$u\in\GL_j(\mathbb Z_q)$, with probability Haar
	measure. By left invariance of Haar measure on $K_q$,
	we obtain
	\[
	\begin{aligned}
		&\int_{K_q}
		F_s(xk)(C_j^{(1)}L)(xk,y)\,dk\\
		={}&
		\int_{K_q}F_s(xk)
		\int_{\GL_j(\mathbb Z_q)}
		\chi_q(\det u)
		(C_j^{(1)}L)(xk_0^{-1}uk_0k,y)
		\,du\,dk.
	\end{aligned}
	\]
	
	For each fixed $k\in K_q$ and any
	$u_0\in\GL_j(\mathbb Z_q)$, the right invariance
	of Haar measure gives
	\[
	\begin{aligned}
		&\int_{\GL_j(\mathbb Z_q)}
		\chi_q(\det u)
		(C_j^{(1)}L)(xk_0^{-1}uk_0k,y)\,du\\
		={}&
		\chi_q(\det u_0)
		\int_{\GL_j(\mathbb Z_q)}
		\chi_q(\det u)
		(C_j^{(1)}L)(xk_0^{-1}uu_0k_0k,y)\,du.
	\end{aligned}
	\]
	It therefore suffices to find an element
	$u_0\in\GL_j(\mathbb Z_q)$ such that
	$\chi_q(\det u_0)\neq 1$ and
	\[
	(C_j^{(1)}L)(xk_0^{-1}uu_0k_0k,y)
	=
	(C_j^{(1)}L)(xk_0^{-1}uk_0k,y)
	\]
	for all $u\in\GL_j(\mathbb Z_q)$.
	
	For fixed $k\in K_q$, by the Iwasawa decomposition,
	we may write
	\[
	k_0ka=n_1Ak_1,
	\qquad
	A=\operatorname{diag}(A',A''),
	\]
	where $n_1\in U_j(\mathbb Q_q)$, $k_1\in K_q$,
	and $A'\in\GL_j(\mathbb Q_q)$.
	Since the Levi subgroup normalizes $U_j$, we have
	\[
	x_qk_0^{-1}uk_0ka
	\in U_j(\mathbb Q_q)\,buAK_q.
	\]
	Similarly, if $u_0\in\GL_j(\mathbb Z_q)$ satisfies
	$A^{-1}u_0A\in K_q$, then
	\[
	\begin{aligned}
		x_qk_0^{-1}uu_0k_0ka
		\in U_j(\mathbb Q_q)\,buu_0AK_q=U_j(\mathbb Q_q)\,buA(A^{-1}u_0A)K_q=U_j(\mathbb Q_q)\,buAK_q.
	\end{aligned}
	\]
	Hence, by the left $U_j(\mathbb Q_q)$-invariance
	and right $aK_qa^{-1}$-invariance of
	$C_j^{(1)}L$ in the first variable, we obtain
	\[
	(C_j^{(1)}L)(xk_0^{-1}uu_0k_0k,y)
	=
	(C_j^{(1)}L)(xk_0^{-1}uk_0k,y).
	\]
	
	By the Cartan decomposition, write
	\[
	A'=k_2dk_3,
	\]
	where $d$ is diagonal and
	$k_2,k_3\in\GL_j(\mathbb Z_q)$.
	By \eqref{eq:rsunit}, choose $t\in\mathbb Z_q^\times$
	such that $\chi_q(t)\neq 1$.
	Put
	\[
	u_0=k_2\operatorname{diag}(t,1,\ldots,1)k_2^{-1}.
	\]
	Then
	\[
	\det u_0=t,
	\qquad
	A'^{-1}u_0A'
	=
	k_3^{-1}\operatorname{diag}(t,1,\ldots,1)k_3
	\in\GL_j(\mathbb Z_q).
	\]
	In particular, $A^{-1}u_0A\in K_q$.
	Thus $u_0$ satisfies both of the required conditions.
	The inner integral therefore vanishes for every
	$k\in K_q$, completing the proof.
\end{proof}

We now apply Lemma~\ref{lem:rs-constant-term} to $K_f$.
By Subsection~\ref{subsec:choice of test functions},
$f_q$ is a finite linear combination of left
translates of $e_q$. By linearity, we may assume that
\[
f_q=L_a e_q=e_q(a^{-1}\cdot)
\]
for some $a\in G(\mathbb Q_q)$.
Since $e_q$ is bi-$K_q$-invariant, $f_q$ is left
$aK_qa^{-1}$-invariant and right $K_q$-invariant.
It follows from \eqref{eq:second-kernel} that
$K_f$ satisfies the hypotheses of
Lemma~\ref{lem:rs-constant-term}.
Consequently, only the generic Whittaker term 
in \eqref{eq:rs-mirabolic-expansion} contributes after the compact averaging at $q$.

For a smooth kernel $L(x,y)$, define its Whittaker
coefficient in the first variable by
\[
(W^{(1)}L)(x,y)
=
\int_{[N]}L(nx,y)\overline{\psi_N(n)}\,dn.
\]
Similarly,
\[
(W^{(2)}L)(x,y)
=
\int_{[N]}L(x,ny)\psi_N(n)\,dn.
\]
Using the left $G(\mathbb Q)$-invariance and right
$K_q$-invariance of $K_f$ in its second variable,
together with the left $P^0(\mathbb Q)$-invariance
of $F_s$, we obtain
\begin{equation}\label{eq:rs-single-expansion}
	\begin{aligned}
		&\int_{K_q}K_f(xk,xk)F_s(xk)\,dk=
		\sum_{\delta\in N(\mathbb Q)\backslash P^0(\mathbb Q)}
		\int_{K_q}
		(W^{(1)}K_f)(\delta xk,\delta xk)
		F_s(\delta xk)\,dk.
	\end{aligned}
\end{equation}
To unfold the summation over $\delta$ in
\eqref{eq:rs-single-expansion}, we first establish
the required absolute convergence.

Put
\[
Y=Z(\mathbb A)N(\mathbb Q)\backslash G(\mathbb A),
\qquad
X_1=Z(\mathbb A)N(\mathbb A)\backslash G(\mathbb A).
\]
Similarly, define the Whittaker coefficient in the
second variable by
\[
(W^{(2)}L)(x,y)
=
\int_{[N]}L(x,ny)\psi_N(n)\,dn.
\]
For simplicity, let
\[
F_b^+(x)=F_b(x;|\Phi|,1)
\]
denote the nonnegative majorant of $|F_s(x)|$ for
$\Re(s)=b$, obtained from \eqref{eq:second-section-F}.

\begin{lemma}[Absolute convergence]
	\label{lem:rs-mixed-bound}
	Let $c_1,c_2$ be smooth, bi-$K_\infty$-finite test
	functions of compact support modulo the centre satisfying
	\[
	c_i(zg)=\omega(z)^{-1}c_i(g),
	\qquad i=1,2,
	\]
	for all $z\in Z(\mathbb A)$ and $g\in G(\mathbb A)$.
	For $b$ sufficiently large, we have
	\begin{equation}\label{eq:rs-mixed-bound}
		\begin{aligned}
			&\int_Y F_b^+(x)
			\sqrt{
				(W^{(1)}W^{(2)}K_{c_1*c_1^*})(x,x)
				K_{c_2*c_2^*}(x,x)
			}\,dx<\infty,\\
			&\int_{X_1}F_b^+(x)
			(W^{(1)}W^{(2)}K_{c_i*c_i^*})(x,x)\,dx<\infty
			\qquad(i=1,2).
		\end{aligned}
	\end{equation}
	In particular, for $f=h_1*h_2^*$ as above,
	\[
	\int_Y F_b^+(x)
	\left|(W^{(1)}K_f)(x,x)\right|\,dx<\infty.
	\]
\end{lemma}

\begin{proof}
	For convenience, write
	\[
	P_i(x)=(W^{(1)}W^{(2)}K_{c_i*c_i^*})(x,x),
	\qquad
	D_i(x)=K_{c_i*c_i^*}(x,x),
	\]
	for $i=1,2$. Put
	\[
	[G]_\omega
	=
	Z(\mathbb A)G(\mathbb Q)\backslash G(\mathbb A).
	\]
By the kernel composition formula,
\[
K_{c_1*c_2}(x,y)
=
\int_{[G]_\omega}
K_{c_1}(x,z)K_{c_2}(z,y)\,dz.
\]
Moreover, by the definition of the involution, $K_{c_2^*}(z,y)=\overline{K_{c_2}(y,z)}.$
Consequently,
\[
K_{c_1*c_2^*}(x,y)
=
\int_{[G]_\omega}
K_{c_1}(x,z)\overline{K_{c_2}(y,z)}\,dz.
\]

Taking the Whittaker coefficients in the first
variable and in both variables, respectively, we obtain
\begin{equation}\label{eq:rs-kernel-inner-product}
	\begin{aligned}
		(W^{(1)}K_{c_1*c_2^*})(x,x)=
		&\int_{[G]_\omega}
		(W^{(1)}K_{c_1})(x,z)
		\overline{K_{c_2}(x,z)}\,dz,\\
		(W^{(1)}W^{(2)}K_{c_1*c_2^*})(x,x)=
		&\int_{[G]_\omega}
		(W^{(1)}K_{c_1})(x,z)
		\overline{(W^{(1)}K_{c_2})(x,z)}\,dz.
	\end{aligned}
\end{equation}
The interchange of integrations is justified by
the compactness of $[N]$ and the compact support
of the kernels in the second variable on $[G]_\omega$.
In particular,
\[
\begin{aligned}
	P_i(x)
	=\int_{[G]_\omega}
	\left|(W^{(1)}K_{c_i})(x,z)\right|^2\,dz,\qquad
	D_i(x)
	=\int_{[G]_\omega}
	|K_{c_i}(x,z)|^2\,dz.
\end{aligned}
\]
Thus $P_i$ and $D_i$ are nonnegative.
By \eqref{eq:rs-kernel-inner-product} and the Cauchy--Schwarz inequality, we obtain
\[
\left|(W^{(1)}K_{c_1*c_2^*})(x,x)\right|
\leq \sqrt{P_1(x)D_2(x)}.
\]
Taking $c_i=h_i$, the last assertion of the lemma
therefore follows from \eqref{eq:rs-mixed-bound}.
It remains to prove \eqref{eq:rs-mixed-bound}.

	By the Iwasawa decomposition, for $x\in Y$, write
	\[
	x=ntk,
	\qquad
	t=\operatorname{diag}(t_1,\ldots,t_{m}),
	\]
	where $n$ ranges over a compact set of representatives
	of $[N]$ and $k\in K_\infty\prod_p K_p$.
	Put $t_m=1$ and
	\[
	d_j=t_j/t_{j+1},
	\qquad 1\leq j<m.
	\]
	Up to the compact integrations, the quotient measure
	is given by
	\[
	\prod_{j=1}^{m-1}
	|d_j|^{-j(m-j)}\,d^\times d_j.
	\]
Since $F_b^+$ is left $N(\mathbb A)$-invariant
and $\vec e t=\vec e$, we have
\[
F_b^+(ntk)
=
|\det t|^b
\int_{\mathbb A^\times}
|\Phi(r\vec e k)|\,|r|^{mb}\,d^\times r.
\]
The functions $r\mapsto\Phi(r\vec e k)$
admit a common Schwartz--Bruhat majorant on
$\mathbb A$, and the assertion follows from the
absolute convergence of the corresponding Tate
integral.
On the other hand, since $d_j=t_j/t_{j+1}$
and $t_m=1$, we have
\[
t_i=\prod_{j=i}^{m-1}d_j,
\qquad
\det t=\prod_{j=1}^{m-1}d_j^j.
\]
Consequently,
\begin{equation}\label{eq:rs-section-bound}
	F_b^+(x)\ll_{\Phi,b}
	\prod_{j=1}^{m-1}|d_j|^{jb},
\end{equation}
uniformly in $k$.
	
	The functions $P_i$ are precisely the diagonal
	Kuznetsov kernels considered in
	\cite[Proposition~6.2]{Yang} with $\varphi=c_i*c_i^*$.
	By the gauge estimate established there,
	$P_i(ntk)=P_i(tk)$ is bounded by a finite sum
	of functions of the form
	\[
	\Xi(d)\prod_{j=1}^{m-1}|d_j|^{-C},
	\qquad
	0\leq\Xi\in\mathcal S(\mathbb A^{m-1}),
	\]
	uniformly in $k$, since the compact conjugates
	of the test functions span a finite-dimensional space.
	Together with \eqref{eq:rs-section-bound}, this
	immediately gives the second assertion of
	\eqref{eq:rs-mixed-bound}.

For the first assertion, we use the standard polynomial
growth estimate for automorphic kernels
(cf. \cite[Lemma~5.6]{GoldfeldJacquet}) by noting that $D_2(x)=K_{c_2*c_2^*}(x,x)$,
which in Iwasawa coordinates gives
\[
D_2(ntk)
\ll
\prod_v\prod_{j=1}^{m-1}
\max\{1,|d_j|_v,|d_j|_v^{-1}\}^{C'}
\]
for some $C'>0$, uniformly for $n$ in a compact set of
representatives for $[N]$ and $k\in K$.
Combining this estimate with the gauge bound for $P_1$
and the above estimate for $F_b^+$, we obtain the first
assertion of 	\eqref{eq:rs-mixed-bound} for $b$ sufficiently large.
\end{proof}

Having established the required absolute convergence,
we may now unfold the summation in \eqref{eq:rs-single-expansion}.
A further integration along $[N]$ then converts the
remaining contribution into the double Whittaker
coefficient of the automorphic kernel.

\begin{lemma}[Whittaker unfolding]
	\label{lem:rsunfold}
	Let $L(x,y)$ satisfy the hypotheses of Lemma~7.1,
	and assume that it is right $K_q$-invariant in the
	second variable and has the same central transformation
	as $K_f$. Suppose that, for $b=\Re(s)$,
	\[
	\int_Y F_b^+(x)
	|(W^{(1)}L)(x,x)|\,dx<\infty.
	\]
	Then 
	\[
	\begin{aligned}
		\int_{Z(\mathbb A)P^0(\mathbb Q)
			\backslash G(\mathbb A)}
		\int_{K_q} F_s(xk)L(xk,xk)\,dk\,dx =
		\int_{X_1} F_s(x)
		(W^{(1)}W^{(2)}L)(x,x)\,dx.
	\end{aligned}
	\]
	In particular, for $\Re(s)$ sufficiently large,
	\begin{equation}
		\label{eq:rs-whittaker-identity}
		J(s;f,\Phi)
		=
		\int_{X_1} F_s(x)
		(W^{(1)}W^{(2)}K_f)(x,x)\,dx.
	\end{equation}
\end{lemma}

\begin{proof}
	By Lemma~\ref{lem:rs-constant-term} and the mirabolic
	Fourier expansion \eqref{eq:rs-mirabolic-expansion},
	the same argument leading to
	\eqref{eq:rs-single-expansion} gives
	\[
	\begin{aligned}
		&\int_{K_q} F_s(xk)L(xk,xk)\,dk  =
		\sum_{\delta\in N(\mathbb Q)\backslash P^0(\mathbb Q)}
		\int_{K_q} F_s(\delta xk)
		(W^{(1)}L)(\delta xk,\delta xk)\,dk.
	\end{aligned}
	\]
	By the assumed absolute convergence and the right
	invariance of the quotient measure on $Y$, we have
	\[
	\begin{aligned}
		&\int_{K_q}\int_Y F_b^+(xk)
		|(W^{(1)}L)(xk,xk)|\,dx\,dk=
		\int_Y F_b^+(x)
		|(W^{(1)}L)(x,x)|\,dx<\infty.
	\end{aligned}
	\]
	Hence,   we may integrate the
	summation over $\delta$ term by term and unfold it,
	obtaining
	\[
	\begin{aligned}
		&\int_{Z(\mathbb A)P^0(\mathbb Q)
			\backslash G(\mathbb A)}
		\int_{K_q} F_s(xk)L(xk,xk)\,dk\,dx\\
		&\quad =
		\int_Y\int_{K_q}
		F_s(xk)(W^{(1)}L)(xk,xk)\,dk\,dx\\
		&\quad =
		\int_Y F_s(x)(W^{(1)}L)(x,x)\,dx,
	\end{aligned}
	\]
	where the last equality follows from the right
	invariance of the quotient measure on $Y$ and the
	normalization $\operatorname{vol}(K_q)=1$.
	
	In particular, taking $L=K_f$, we obtain from
	\eqref{eq:second-trace-integral} that
	\[
	J(s;f,\Phi)
	=\int_Y F_s(x)(W^{(1)}K_f)(x,x)\,dx.
	\]
	Since $F_s$ is left $N(\mathbb A)$-invariant and
	\[
	(W^{(1)}L)(nx,y)
	=\psi_N(n)(W^{(1)}L)(x,y),
	\qquad n\in N(\mathbb A),
	\]
	integration along $[N]$ gives
	\[
	\begin{aligned}
		&\int_Y F_s(x)(W^{(1)}L)(x,x)\,dx\\
		&\quad =
		\int_{X_1} F_s(x)
		\int_{[N]}(W^{(1)}L)(nx,nx)\,dn\,dx\\
		&\quad =
		\int_{X_1} F_s(x)
		\int_{[N]}(W^{(1)}L)(x,nx)\psi_N(n)\,dn\,dx\\
		&\quad =
		\int_{X_1} F_s(x)
		(W^{(1)}W^{(2)}L)(x,x)\,dx.
	\end{aligned}
	\]
	The last assertion follows from
	Lemma~\ref{lem:rs-mixed-bound}.
\end{proof}

\subsection{The spectral expansion and Rankin--Selberg periods}
\label{subsec:generic-spectral-expansion}
\label{sec:generic-spectrum}

Starting from \eqref{eq:rs-whittaker-identity},
we now apply the automorphic Plancherel formula to
the double Whittaker coefficient of the kernel.
The convergence estimates established in
Lemma~\ref{lem:rs-mixed-bound} allow us to interchange
the resulting spectral expansion with integration over
$X_1$ and express the trace integral in terms of
individual Rankin--Selberg periods.

In this subsection, we establish
\eqref{eq:spectral-expansion-J} in a right half-plane
and study the holomorphic continuation of the
individual periods.
The normal convergence of the spectral expansion
will be established in the next subsection.

By linearity, we may assume that $f=h_1*h_2^*$.
Recall from \eqref{eq:rs-kernel-inner-product} that
\[
\begin{aligned}
	&(W^{(1)}W^{(2)}K_f)(x,x) =
	\int_{[G]_\omega}
	(W^{(1)}K_{h_1})(x,z)
	\overline{(W^{(1)}K_{h_2})(x,z)}\,dz.
\end{aligned}
\]
For fixed $x$, the functions
$\overline{(W^{(1)}K_{h_i})(x,\cdot)}$ have central
character $\omega$ and compact support modulo the centre
on the automorphic quotient, as observed in the proof of
Lemma~\ref{lem:rs-mixed-bound}.
So they belong to $L^2_\omega$. We may therefore apply the 
Plancherel formula recalled in
Subsection~\ref{subsec:second-spectral}.

For an automorphic representation $\tau$, let
$\mathcal B_\tau$ be a smooth orthonormal basis
of its representation space.
We identify each vector $\varphi$ with its corresponding
automorphic function, given by the associated Eisenstein
series in the continuous spectrum.
Define the Whittaker coefficient of $\varphi$ by
\[
W_\varphi(x)
=
\int_{[N]}
\varphi(nx)\overline{\psi_N(n)}\,dn.
\]
Write $\xi=(\tau,\varphi)$, where
$\varphi\in\mathcal B_\tau$, and let $d\nu(\xi)$
denote the measure combining the automorphic Plancherel
measure $d\mu_\tau$ with counting measure on
$\mathcal B_\tau$.

Since right convolution is compatible with the action
of $\tau$, we have
\[
\begin{aligned}
	&\int_{[G]_\omega}
	(W^{(1)}K_{h_i})(x,z)\varphi(z)\,dz  =
	\int_{[N]}
	(\tau(h_i)\varphi)(nx)
	\overline{\psi_N(n)}\,dn =
	W_{\tau(h_i)\varphi}(x).
\end{aligned}
\]
Hence the Plancherel formula gives
\begin{equation}\label{eq:rs-whittaker-plancherel}
	(W^{(1)}W^{(2)}K_f)(x,x)
	=
	\int W_{\tau(h_1)\varphi}(x)
	\overline{W_{\tau(h_2)\varphi}(x)}\,d\nu(\xi).
\end{equation}
Taking $h_1=h_2=h_i$ in
\eqref{eq:rs-whittaker-plancherel}, we obtain
\begin{equation}\label{eq:rspl}
	\begin{aligned}
		(W^{(1)}W^{(2)}K_{h_i*h_i^*})(x,x)
		&=\int |W_{\tau(h_i)\varphi}(x)|^2\,d\nu(\xi),\\
		K_{h_i*h_i^*}(x,x)
		&=\int |(\tau(h_i)\varphi)(x)|^2\,d\nu(\xi).
	\end{aligned}
\end{equation}
The second identity follows by applying the Plancherel
formula to the kernel composition formula
\[
K_{h_i*h_i^*}(x,x)
=
\int_{[G]_\omega}|K_{h_i}(x,z)|^2\,dz,
\]
together with the identity
\[
\int_{[G]_\omega}K_{h_i}(x,z)\varphi(z)\,dz
=(\tau(h_i)\varphi)(x).
\]

By the Cauchy--Schwarz inequality,
\eqref{eq:rspl}, and Lemma~\ref{lem:rs-mixed-bound},
we have
\[
\begin{aligned}
	&\int\int_{X_1}
	F_b^+(x)
	|W_{\tau(h_1)\varphi}(x)
	W_{\tau(h_2)\varphi}(x)|\,dx\,d\nu(\xi)\\
	\leq &
	\prod_{i=1}^2
	\left(
	\int_{X_1}F_b^+(x)
	(W^{(1)}W^{(2)}K_{h_i*h_i^*})(x,x)\,dx
	\right)^{1/2}<\infty
\end{aligned}
\]
for $b$ sufficiently large.

Consequently, by \eqref{eq:rs-whittaker-identity},
\eqref{eq:rs-whittaker-plancherel}, and Fubini's theorem,
we obtain
\begin{equation}\label{eq:rs-integrated-spectrum}
	J(s;f,\Phi)=\int Z_\xi(s)\,d\nu(\xi),
\end{equation}
where
\begin{equation}\label{eq:rs-individual-integrals}
	Z_\xi(s)
	=
	\int_{X_1}
	W_{\tau(h_1)\varphi}(x)
	\overline{W_{\tau(h_2)\varphi}(x)}
	F_s(x)\,dx
\end{equation}
for $\Re(s)$ sufficiently large. Inserting the definition of $F_s$, as in
\eqref{eq:global-rankin-selberg-period}, we obtain the
global Rankin--Selberg integral
\begin{equation}\label{eq:rs-global-whittaker-integral}
	\begin{aligned}
		Z_\xi(s)
		={}&\int_{N(\mathbb A)\backslash G(\mathbb A)}
		W_{\tau(h_1)\varphi}(g)
		\overline{W_{\tau(h_2)\varphi}(g)}\Phi(\vec e g)
		\chi(\det g)|\det g|^s\,dg.
	\end{aligned}
\end{equation}

Only the generic automorphic spectrum contributes to
\eqref{eq:rs-integrated-spectrum}, since the Whittaker
coefficients of the residual spectrum and of Eisenstein
series induced from nongeneric discrete data vanish.
Thus the remaining spectral terms correspond to
cuspidal automorphic representations and unitary
parabolic inductions from cuspidal representations
of Levi subgroups. Moreover, since the components of $h_2$ outside $S$
are spherical projectors, only spectral data unramified
outside $S$ contribute to \eqref{eq:rs-integrated-spectrum}.

We next identify the periods obtained above with
$Z_\tau(s)$ defined in
\eqref{eq:discrete-spectral-Z} and
\eqref{eq:continuous-spectral-Z-sum}.
First take $h=e^S$ and consider a single convolution
summand $f_0=h_1*h_2^*$.
For $\tau\in\mathscr X^S$, let
\[
K_{f_0,\tau}(x,y)
=
\sum_{\varphi\in\mathcal B_\tau^S}
(\tau(f_0)\varphi)(x)\overline{\varphi(y)}
\]
denote the contribution of $\tau$ to the automorphic
kernel $K_{f_0}$.
Since $\tau(f_0)=\tau(h_1)\tau(h_2)^*$, we may
also write
\[
K_{f_0,\tau}(x,y)
=
\sum_{\varphi\in\mathcal B_\tau^S}
(\tau(h_1)\varphi)(x)
\overline{(\tau(h_2)\varphi)(y)}.
\]
\
By the convolution factorization, we have
\[
(W^{(1)}K_{f_0,\tau})(x,x)
=
\sum_{\varphi\in\mathcal B_\tau^S}
W_{\tau(h_1)\varphi}(x)
\overline{(\tau(h_2)\varphi)(x)}.
\]
By the triangle inequality, the Cauchy--Schwarz
inequality, and \eqref{eq:rspl}, we obtain
\[
\begin{aligned}
	&\int_{\mathscr X^S}
	|(W^{(1)}K_{f_0,\tau})(x,x)|\,d\mu_\tau
	\leq
	\int_{\mathscr X^S}
	\sum_{\varphi\in\mathcal B_\tau^S}
	|W_{\tau(h_1)\varphi}(x)|
	|(\tau(h_2)\varphi)(x)|\,d\mu_\tau\\
	\leq&
	\left(
	\int_{\mathscr X^S}
	\sum_{\varphi\in\mathcal B_\tau^S}
	|W_{\tau(h_1)\varphi}(x)|^2\,d\mu_\tau
	\right)^{1/2}\times
	\left(
	\int_{\mathscr X^S}
	\sum_{\varphi\in\mathcal B_\tau^S}
	|(\tau(h_2)\varphi)(x)|^2\,d\mu_\tau
	\right)^{1/2}\\
	\leq&
	\sqrt{
		(W^{(1)}W^{(2)}K_{h_1*h_1^*})(x,x)
		K_{h_2*h_2^*}(x,x)
	}.
\end{aligned}
\]
It follows from Lemma~\ref{lem:rs-mixed-bound} that
\[
\int_{\mathscr X^S}\int_Y
F_b^+(x)|(W^{(1)}K_{f_0,\tau})(x,x)|
\,dx\,d\mu_\tau<\infty
\]
for $b$ sufficiently large.
Hence, by Tonelli's theorem, the absolute convergence
condition in Lemma~\ref{lem:rsunfold} is satisfied for
almost every $\tau\in\mathscr X^S$.

Moreover, $K_{f_0,\tau}$ satisfies the required
invariance properties at $q$.
Applying Lemma~\ref{lem:rsunfold} to $K_{f_0,\tau}$,
we obtain
\begin{equation}\label{eq:rs-grouped-spectral-period}
	\begin{aligned}
		Z_\tau(s)
		&=\int_{X_1}F_s(x)
		(W^{(1)}W^{(2)}K_{f_0,\tau})(x,x)\,dx=\sum_{\varphi\in\mathcal B_\tau^S}
		Z_{(\tau,\varphi)}(s)
	\end{aligned}
\end{equation}
for $\Re(s)$ sufficiently large.
Summing over the convolution summands of $f_0$ and
using the Hecke action described in
\eqref{eq:hecke-action-discrete} and
\eqref{eq:hecke-action-continuous}, we obtain
\eqref{eq:spectral-expansion-J}.
The absolute convergence follows from
\eqref{eq:rs-integrated-spectrum} and the bound
$|\lambda_\tau(h)|\leq\|h\|_1$.

We now study the analytic properties of the
individual periods.
Write the generic representation $\tau$ as an
isobaric sum
\[
\tau=\boxplus_{i=1}^{r}
\sigma_i|\det|^{\mathrm{i}t_i}.
\]
where $\sigma_i$ is a unitary cuspidal automorphic
representation of $\GL_{m_i}(\mathbb A)$,
$t_i\in\mathbb R$, and $\sum_{i=1}^{r}m_i=m$.
The case $r=1$ includes the cuspidal spectrum.

By the uniqueness of local Whittaker models,
the global Whittaker functional factors, up to a
scalar, into local Whittaker functionals.
Since the vectors $\tau(h_i)\varphi$ are finite
linear combinations of pure tensors, the global
Rankin--Selberg integral
\eqref{eq:rs-global-whittaker-integral} is a finite sum
of products of local Rankin--Selberg integrals.
By the unramified calculation and local
Rankin--Selberg theory, we obtain
\begin{equation}\label{eq:rsfactor}
	\begin{aligned}
		Z_\xi(s)
		&=R_\xi(s)
		\Lambda(s,(\tau\otimes\chi)\times\widetilde\tau)\\
		&=R_\xi(s)
		\prod_{i,j=1}^{r}
		\Lambda\bigl(
		s+\mathrm{i}(t_i-t_j),
		(\sigma_i\otimes\chi)\times\widetilde\sigma_j
		\bigr),
	\end{aligned}
\end{equation}
initially for $\Re(s)$ sufficiently large.
Here $R_\xi(s)$ is a finite sum of products of
normalized local Rankin--Selberg integrals, and is
entire by \cite[Theorem~2.7]{JPSS} and
\cite[Theorem~2.1(ii)]{Jac}.

We finally observe that a nonzero spectral contribution
requires $\tau_q^{K_q}\neq 0$, since $h_{2,q}=e_q$.
By the Iwasawa decomposition, this implies that each
inducing representation $\sigma_{i,q}$ is unramified.
Since $\chi_q$ is ramified by \eqref{eq:rsunit},
$\sigma_{i,q}\otimes\chi_q$ is ramified, whereas
$\sigma_{j,q}$ is unramified.
Hence $\sigma_i\otimes\chi$ cannot be a norm twist
of $\sigma_j$. Consequently, all the completed
$L$-functions occurring in \eqref{eq:rsfactor}
are  entire by  \cite{JPSS,JS1}.
Together with the entireness of $R_\xi(s)$, this
shows that $Z_\xi(s)$, and hence $Z_\tau(s)$ for
almost every $\tau\in\mathscr X^S$, admits an
entire continuation.

Moreover, the finite-place Laurent polynomial
description of the normalized local integrals,
the archimedean estimates of \cite{Jac},
and Stirling's formula, together with the
finite-order property of the completed cuspidal
Rankin--Selberg $L$-functions, imply that $Z_\xi(s)$
is of finite order in every vertical strip.

\subsection{Normal convergence of the spectral expansion}
\label{subsec:normal-convergence}

It remains to establish
\eqref{eq:spectral-normal-convergence} in
Lemma~\ref{lem:spectral-expansion-convergence}.
For this purpose, we use the functional
equation of  Rankin--Selberg $L$-functions and the Phragm\'en--Lindel\"of principle.
As in the preceding subsection, we first take $h=e^S$
and work with a single convolution summand
$f_0=h_1*h_2^*$.

Let $w_m$ be the  longest Weyl element of $G$,
and define the involution
\[
\iota:G(\mathbb A)\longrightarrow G(\mathbb A),
\qquad
\iota(x)=w_m\,(x^{-1})^{t}.
\]
The dual Rankin--Selberg integral is defined by
\begin{equation}\label{eq:rs-dual-integral}
	\begin{aligned}
		Z_\xi^\vee(s)
		={}&\int_{N(\mathbb A)\backslash G(\mathbb A)}
		W_{\tau(h_1)\varphi}(\iota g)
		\overline{W_{\tau(h_2)\varphi}(\iota g)} 
		\widehat\Phi(\vec e g)
		\overline{\chi}(\det g)|\det g|^s\,dg.
	\end{aligned}
\end{equation}
Similarly, $Z_\xi^\vee(s)$ admits an entire continuation.
The local Rankin--Selberg functional equations
\cite[Theorem~2.7]{JPSS} and
\cite[Theorem~2.1(iii)]{Jac}, together with the global
functional equation of the corresponding completed
$L$-function, give
\begin{equation}\label{eq:rs-functional-equation}
	Z_\xi(s)=Z_\xi^\vee(1-s).
\end{equation}
Here the additional central character factors in the
local functional equations disappear upon taking the
product over all places.

Absorbing the central integration as before and
changing variables by $\iota$, we may rewrite
\eqref{eq:rs-dual-integral} as
\begin{equation}\label{eq:rs-dual-section}
	\begin{aligned}
		Z_\xi^\vee(s)
		={}&\int_{X_1}
		W_{\tau(h_1)\varphi}(x)
		\overline{W_{\tau(h_2)\varphi}(x)}
		F_s(\iota x;\widehat\Phi,\overline\chi)\,dx.
	\end{aligned}
\end{equation}

For $b$ sufficiently large, put
\[
M_b(x)
=
F_b^+(x)+F_b(\iota x;|\widehat\Phi|,1).
\]
We claim that
\begin{equation}\label{eq:rs-positive-majorants}
	\int_{X_1}
	M_b(x)
	(W^{(1)}W^{(2)}K_{h_i*h_i^*})(x,x)\,dx
	<\infty,
	\qquad i=1,2.
\end{equation}
The contribution of the first term of $M_b$ is
covered by Lemma~\ref{lem:rs-mixed-bound}.
For the second term, observe that $\iota$ reverses
the simple-root coordinates.
Thus, by \eqref{eq:rs-section-bound},
\[
F_b(\iota x;|\widehat\Phi|,1)
\ll_{\Phi,b}
\prod_{j=1}^{m-1}|d_j|^{(m-j)b}.
\]
Since $m-j>0$, the same gauge
estimate used in the proof of
Lemma~\ref{lem:rs-mixed-bound} gives the desired
convergence.

Now put
\[
H_\xi(b)
=
\int_{X_1}M_b(x)
|W_{\tau(h_1)\varphi}(x)
W_{\tau(h_2)\varphi}(x)|\,dx.
\]
By Tonelli's theorem, the Cauchy--Schwarz inequality,
and \eqref{eq:rspl}, we obtain
\begin{equation}\label{eq:rsmajor}
	\begin{aligned}
		\int H_\xi(b)\,d\nu(\xi)
		&\leq
		\prod_{i=1}^2
		\left(
		\int_{X_1}M_b(x)
		(W^{(1)}W^{(2)}K_{h_i*h_i^*})(x,x)\,dx
		\right)^{1/2} <\infty.
	\end{aligned}
\end{equation}
In particular, $H_\xi(b)<\infty$ for almost every
$\xi$. Since
\[
|F_s(\iota x;\widehat\Phi,\overline\chi)|
\leq M_b(x),
\qquad \Re(s)=b,
\]
the dual integral \eqref{eq:rs-dual-section}
converges absolutely for almost every $\xi$.

Choose an integer $b_0>1$ sufficiently large for
\eqref{eq:rsmajor} to hold for every $b\geq b_0$.
Taking a countable intersection over integer values
of $b\geq b_0$, we may assume that
$H_\xi(b)<\infty$ for all such $b$ on a common set of
full measure.
Using the endpoint majorant $M_{b_0}+M_b$ on the strip
$b_0\leq\Re(s)\leq b$, the integrals defining
$Z_\xi(s)$ and $Z_\xi^\vee(s)$ converge locally
uniformly in a common right half-plane.

By \eqref{eq:rs-individual-integrals} and
\eqref{eq:rs-dual-section}, we have
\[
|Z_\xi(b+\mathrm{i}t)|\leq H_\xi(b),
\qquad
|Z_\xi^\vee(b+\mathrm{i}t)|\leq H_\xi(b)
\]
for all $t\in\mathbb R$.
Consequently, the functional equation
\eqref{eq:rs-functional-equation} gives
\[
|Z_\xi(1-b+\mathrm{i}t)|
=
|Z_\xi^\vee(b-\mathrm{i}t)|
\leq H_\xi(b).
\]
Since $Z_\xi(s)$ is entire and of finite order in
vertical strips, the Phragm\'en--Lindel\"of principle
implies that
\begin{equation}\label{eq:rs-strip-majorant}
	|Z_\xi(s)|\leq H_\xi(b),
	\qquad 1-b\leq\Re(s)\leq b.
\end{equation}
The measurability of the continued periods follows
from their Taylor expansions about a point in the
common right half-plane. Furthermore, the supremum
over a compact set is measurable by taking a
countable dense subset.

Let $\mathcal C$ be a compact subset of the
critical strip. By \eqref{eq:rs-strip-majorant}
and \eqref{eq:rsmajor}, we have
\[
\int\sup_{s\in\mathcal C}|Z_\xi(s)|\,d\nu(\xi)
\leq
\int H_\xi(b)\,d\nu(\xi)<\infty.
\]
Hence, by \eqref{eq:rs-grouped-spectral-period}
and the triangle inequality,
\[
\int_{\mathscr X^S}
\sup_{s\in\mathcal C}|Z_\tau(s)|\,d\mu_\tau
<\infty.
\]
The same conclusion holds after summing over the
finitely many convolution summands of $f_0$.
Finally, since $|\lambda_\tau(h)|\leq\|h\|_1$,
the spectral integral
\[
\int_{\mathscr X^S}
\lambda_\tau(h)Z_\tau(s)\,d\mu_\tau
\]
converges normally on the critical strip and defines
a holomorphic function there.
By \eqref{eq:spectral-expansion-J}, it gives the
holomorphic continuation of $J(s;h)$.
This completes the proof of
Lemma~\ref{lem:spectral-expansion-convergence}.

\end{document}